\documentclass[reqno]{amsart}
\usepackage{latexsym}
\usepackage{amsmath}
\usepackage{amsthm}
\usepackage{amssymb}
\usepackage{color}
\usepackage{enumitem}
\usepackage{verbatim}
\usepackage{mathrsfs}
\usepackage{mathtools}
\usepackage[unicode,hidelinks,bookmarksnumbered=true,bookmarksdepth=2]{hyperref}
\hypersetup{pdfauthor={Chenguang Liu},pdftitle={Quantitative propagation of chaos for Kac's approximation
of the Boltzmann equation with soft potentials}}
\newcommand{\vip}{\vskip0.1cm}

\newcommand{\indiq}{1\!\! 1}

\newcommand{\ip}[1]{\langle #1 \rangle}
\newcommand{\E}{{\mathbb{E}}}
\newcommand{\R}{{\mathbb{R}}}

\newcommand{\be}{{\bf e}}
\newcommand{\bv}{{\bf v}}
\newcommand{\bV}{{\bf V}}

\newcommand{\bW}{{\bf W}}

\newcommand{\cH}{{{\mathcal H}}}
\newcommand{\cF}{{{\mathcal F}}}
\newcommand{\cW}{{{\mathcal W}}}
\newcommand{\cB}{{{\mathcal B}}}
\newcommand{\cL}{{{\mathcal L}}}

\newcommand{\cP}{{{\mathcal P}}}

\newcommand{\ud}{{{\mathrm{d}}}}

\newcommand{\Sp}{{\mathbb{S}}}
\newcommand{\bbP}{{\mathbb{P}}}
\newcommand{\rd}{{\mathbb{R}^3}}

\newcommand{\tQ}{{\tilde Q}}

\newcommand{\sm}{{s-}}

\newcommand{\beqn}{\begin{equation}}
\newcommand{\eeqn}{\end{equation}}
\newcommand{\bear}{\begin{eqnarray}}
\newcommand{\eear}{\end{eqnarray}}
\newcommand{\bean}{\begin{eqnarray*}}
\newcommand{\eean}{\end{eqnarray*}}

\newcommand{\beq}{\begin{equation}}
\newcommand{\eeq}{\end{equation}}
\newcommand{\benu}{\begin{enumerate}}
\newcommand{\eenu}{\end{enumerate}}
\newcommand{\blem}{\begin{lem}}
\newcommand{\elem}{\end{lem}}

\newcommand{\ca}{\mathcal}

 \makeatletter
\@namedef{subjclassname@2020}{ \textup{2020} Mathematics Subject Classification}
\makeatother

\newtheorem{theo}{\indent Theorem}[section]
\newtheorem{prop}[theo]{\indent Proposition}
\newtheorem{rem}[theo]{\indent Remark}
\newtheorem{lem}[theo]{\indent Lemma}

\newcommand{\firststep}[1]{\textit{#1.}\enspace\ignorespaces}
\newcommand{\step}[1]{\par\addvspace{.5\baselineskip}\noindent\textit{#1.}\enspace\ignorespaces}
\numberwithin{equation}{section}
\allowdisplaybreaks[2]
\begin{document}

\title[Quantitative propagation of chaos for Kac's approximation]
{Quantitative propagation of chaos for Kac's approximation
of the Boltzmann equation with soft potentials}
\author[C. Liu]{Chenguang Liu}
\address{Delft Institute of Applied Mathematics, EEMCS, TU Delft, 2628 Delft, The Netherlands}
\email{liucg92@gmail.com}
\subjclass[2020]{82C40, 60K35, 35Q20, 82C22}

\keywords{Boltzmann equation, Kac particle systems, propagation of chaos,  soft potentials, uniform-in-time estimates}
\date{21, December 2026}

\begin{abstract}
We establish quantitative propagation of chaos for the conservative
Kac particle system associated with the spatially homogeneous
Boltzmann equation in dimension three, covering the full range of
soft potentials $-3<\gamma<0$ and a class of non-cutoff collision
kernels.
We first prove existence and uniqueness in law for the particle
system with independent initial velocities  having finite  Fisher information.
Assuming in addition a Gaussian upper bound on $f_0$, we establish
the propagation of Gaussian moments uniformly in time and in the
number of particles. We obtain a convergence rate of order
$N^{-2/(11-\gamma)}$ for the expected squared Wasserstein distance
between the empirical measure and the solution of the Boltzmann
equation, with a constant growing at most exponentially in time.

Combining this estimate with the convergence to equilibrium of
the Boltzmann equation, we obtain a uniform-in-time convergence
rate of order $\exp[-c(\log N)^{2/(4-\gamma)}]$.
Under an additional Gaussian lower bound on $f_0$, the same rate
holds for the relative entropy per particle of the joint law
with respect to the tensorized solution of the Boltzmann equation.
\end{abstract}

\maketitle
\tableofcontents
\clearpage

\section{Introduction}\label{sec:intro}

\subsection{The Boltzmann equation}
We begin with the Boltzmann equation, introduced by Boltzmann in 1872 \cite{boltzmann} to describe the statistical behavior of a dilute gas out of equilibrium. 

Let $f_t$ be the velocity distribution of a spatially homogeneous
gas in $\rd$. We use the same symbol for its density and write
$\ip{f,\phi}=\int\phi\,\ud f$. The Boltzmann equation reads
\begin{equation}\label{Bol}
 \partial_t f_t(v)=Q(f_t,f_t)(v).
\end{equation}
For velocities $v,v_*\in\R^3$ and a scattering direction
$\sigma\in\Sp^2$, write $r=|v-v_*|$, $\ell=(v-v_*)/r$ for $r>0$,
and $\theta=\arccos(\ell\cdot\sigma)$. The post-collisional velocities are
\begin{equation}\label{Bol1}
 v'=\frac{v+v_*}{2}+\frac r2\sigma,\qquad
 v_*'=\frac{v+v_*}{2}-\frac r2\sigma.
\end{equation}
In particular $v'-v=-(v_*'-v_*)$ and
$|v'|^2+|v_*'|^2=|v|^2+|v_*|^2$. At $r=0$ the increments vanish.
For smooth rapidly decreasing densities we use the convention
\begin{equation}\label{eq: collision Q}
 Q(f,g)(v)=\int_{\R^3}\int_{\Sp^2}
 [f(v')g(v_*')-f(v)g(v_*)]B(r,\ell\cdot\sigma)\,\ud\sigma\,\ud v_* .
\end{equation}
The azimuthal integral is taken first. At fixed midpoint and speed,
interchanging the incoming and outgoing directions preserves
$\ud\ell\,\ud\sigma$ and their scalar product. For an angular cutoff
this gives the weak form by symmetry in $v,v_*$. Removing the cutoff
after azimuthal averaging gives the formulation we use for rough
densities. For each test
function $\phi\in\ca C_b^2(\rd)$ we require the integrated form
of the identity
\begin{equation}\label{eq:boltzmann}
\begin{aligned}
 \frac{\ud}{\ud t}\ip{f_t,\phi}
 &=\frac12\iint_{\R^3\times\R^3}\int_{\Sp^2}
   [\phi(v')+\phi(v_*')-\phi(v)-\phi(v_*)]\\
 &\hspace{35mm}{}\times B(r,\ell\cdot\sigma)\,\ud\sigma\,
             f_t(\ud v)f_t(\ud v_*).
\end{aligned}
\end{equation}

\subsection{Assumptions on the collision kernel}\label{ass: kernel}
For $2<s<5$ we set
\begin{equation}\label{eq:exponents}
 \gamma=\frac{s-5}{s-1}\in(-3,0),\qquad
 \nu=\frac{2}{s-1}=\frac{1-\gamma}{2}\in(1/2,2).
\end{equation}
Write $P_h=e^{h\Delta_{\Sp^2}}$ and denote by $\ca K_h$ its heat
kernel with respect to surface measure, normalized to have integral
one. We consider collision kernels of the form
\begin{equation}\label{eq:kernel}
 B(r,\ell\cdot\sigma)=r^\gamma b(\ell\cdot\sigma),\qquad
 b(\ell\cdot\sigma)=\int_0^\infty\ca K_h(\ell\cdot\sigma)\omega(h)\,\ud h .
\end{equation}
The relation between $\gamma$ and $\nu$ is that of inverse power laws. 

We assume that $\omega:(0,\infty)\to[0,\infty)$ is measurable and,
for some $0<c_0\le C_0<\infty$ and $0<h_0\le1$,
\begin{equation*}\tag{H}\label{ass:omega}
 \Omega(t):=\int_t^\infty\omega(h)\,\ud h,\qquad
 c_0t^{-\nu/2}\le\Omega(t)\le C_0t^{-\nu/2}
 \quad(0<t\le h_0).
\end{equation*}

\subsection{Notation}
Write $\ca P(\R^n)$ for the probability measures on $\R^n$ and
$\ca C_b^2(\R^n)$ for the bounded functions with bounded continuous
derivatives of orders one and two. A probability measure and its
density are denoted by the same letter. The subscript $\mathrm{sym}$
indicates invariance under permutations of the particle labels.
For $q>0$ set $m_q(f)=\int |v|^q\,f(\ud v)$ and let
$\cP_q(\R^n)$ denote the probability measures with finite $q$th moment.
We write $\ip{v}=(1+|v|^2)^{1/2}$ and
$M_q(f)=\int\ip{v}^q\,f(\ud v)$. The norm $\|\cdot\|_p$ is the
$L^p$ norm on the indicated space. We also use the weighted norm $\|g\|_{L^1_2}=\int_{\rd}\ip{v}^2|g(v)|\,\ud v.$
For $f,g\in\cP_2(\rd)$, write
\[
 \cW_2^2(f,g)=\inf_\pi\int_{\rd\times\rd}|v-w|^2\,\pi(\ud v,\ud w),
\]
where the infimum runs over their couplings.
For a density $F^N$ on $\R^{3N}$, we write $F^{N:k}$ for the
$k$-particle marginal on the first $k$ velocities. 

\subsection{Singularity shift}
For $0<\theta\le\pi$ we write $\beta(\theta)=b(\cos\theta)\sin\theta$ and
\begin{equation}\label{nota}
 H(\theta)=\int_\theta^\pi\beta(x)\,\ud x,\qquad G(z)=H^{-1}(z).
\end{equation}
By \eqref{ass:omega} and Lemma~\ref{lem:fold}, $\beta>0$ on $(0,\pi)$ and
\begin{equation}\label{cond: ineq: beta}
 \beta(\theta)\asymp\theta^{-1-\nu}\quad(0<\theta\le\pi/2),\qquad
 0\le\beta(\theta)\le C\quad(\pi/2\le\theta\le\pi).
\end{equation}
Thus $H(0+)=\infty$, $H(\pi)=0$, $H'=-\beta$ and
\begin{equation}\label{con1}
 c_2(1+z)^{-1/\nu}\le G(z)\le c_3(1+z)^{-1/\nu},\qquad z\ge0.
\end{equation}
The change of variables $z=r^\gamma H(\theta)$ moves the singularity
at $\theta=0$ to $z=\infty$. For $r>0$ and any nonnegative measurable
function $\phi$,
\[
 r^\gamma\int_0^\pi\phi(\theta)\beta(\theta)\,\ud\theta
 =\int_0^\infty\phi\big(G(z/r^\gamma)\big)\,\ud z .
\]

\subsection{Spherical parameterization}\label{sec: sph par}
For $u=v-v_*\ne0$, choose measurably a vector $I(u)\in u^\perp$
of length $r=|u|$ with $I(-u)=I(u)$. For instance, project the third
coordinate vector onto $u^\perp$ and rescale it, using the first
coordinate vector when the projection vanishes. With $\ell=u/r$,
set $J(u)=\ell\wedge I(u)$, where $\wedge$ denotes the vector
product here. Following \cite{MR1885616}, put
\begin{equation}\label{z}
 \begin{aligned}
 \Gamma(u,\varphi)&=(\cos\varphi)I(u)+(\sin\varphi)J(u),\\
 v'(v,v_*,\theta,\varphi)&=v-\tfrac12(1-\cos\theta)u
             +\tfrac12\sin\theta\,\Gamma(u,\varphi),\\
 a(v,v_*,\theta,\varphi)&=v'(v,v_*,\theta,\varphi)-v .
 \end{aligned}
\end{equation}
With $\sigma=\ell\cos\theta+r^{-1}\Gamma(u,\varphi)\sin\theta$ this
agrees with \eqref{Bol1}. Orthogonality gives
\begin{equation}\label{num}
 |a(v,v_*,\theta,\varphi)|=\sqrt{(1-\cos\theta)/2}\,|v-v_*|.
\end{equation}
We define
\begin{equation}\label{atc}
 c(v,v_*,z,\varphi)=a\big(v,v_*,G(z/|v-v_*|^\gamma),\varphi\big).
\end{equation}
In particular, $|c|=r\sin(\theta/2)$. We set $\Gamma(0,\varphi)=0$
and $c(v,v,z,\varphi)=0$. Since $\Gamma(-u,\pi-\varphi)=-\Gamma(u,\varphi)$,
\[
 c(v_*,v,z,\pi-\varphi)=-c(v,v_*,z,\varphi).
\]
Azimuths are understood modulo $2\pi$.

\subsection{The Kac particle system and its probabilistic representation}
For a configuration $\bv=(v_1,\ldots,v_N)$ in $(\rd)^N$, write
\[
 \mu_{\bv}=\frac1N\sum_{i=1}^N\delta_{v_i},\qquad
 \ell_{ij}=\frac{v_i-v_j}{|v_i-v_j|}\quad(v_i\ne v_j).
\]
The Kac process $\bV_t=(V_t^1,\ldots,V_t^N)$ replaces $v_i,v_j$
by the velocities in \eqref{Bol1}, leaving all other velocities
unchanged. Denote the resulting configuration by $\bv^{ij,\sigma}$.
We start with independent velocities $V_0^1,\dots,V_0^N$ of common
law $f_0$, so $F_0^N=f_0^{\otimes N}$.

Let $(O_{ij})_{1\le i\le j\le N}$ be independent Poisson random
measures on a filtered probability space, with
\begin{equation}\label{mea: oij}
 O_{ji}=O_{ij},\qquad
 \E O_{ij}(\ud s,\ud z,\ud\varphi)=\frac1N\,\ud s\,\ud z\,\ud\varphi,
 \qquad (s,z,\varphi)\in\R_+^2\times[0,2\pi).
\end{equation}
We take $\bV_0$ to be $\cF_0$-measurable. The measures are adapted
to $(\cF_t)_{t\ge0}$ and their joint increments after $t$ are
independent of $\cF_t$. We use the usual augmentation of the filtration.
Take $\varphi_{ij}=\varphi$ for $i\le j$ and $\varphi_{ij}=\pi-\varphi$
for $i>j$.

With $\widetilde O_{ij}=O_{ij}-\E O_{ij}$, the Kac system reads
\begin{equation}\label{mainsde}
\begin{aligned}
 V_t^i=V_0^i
 &+\sum_{j=1}^N\int_0^t\!\int_0^\infty\!\int_0^{2\pi}
    c(V^i_{\sm},V^j_{\sm},z,\varphi_{ij})\,\widetilde O_{ij}(\ud s,\ud z,\ud\varphi)\\
 &+\frac1N\sum_{j=1}^N\int_0^t\!\int_0^\infty
  \left(\int_0^{2\pi}c(V^i_{\sm},V^j_{\sm},z,\varphi_{ij})\,\ud\varphi\right)\ud z\,\ud s .
\end{aligned}
\end{equation}
For $i<j$, a mark $(s,z,\varphi)$ of $O_{ij}$ gives
\[
 \Delta V_s^i=-\Delta V_s^j=c(V_{\sm}^i,V_{\sm}^j,z,\varphi),
 \qquad \Delta V_s^k=0\quad(k\ne i,j).
\]
The diagonal measures $O_{ii}$ give zero increments in \eqref{mainsde}.

For $\nu\ge1$ the integral of $|c|$ over all marks is infinite at
positive relative speed. The compensated form \eqref{mainsde} specifies
the limit of the integrals with $z$ bounded, with the drift integrated
first in $\varphi$. For $\nu<1$ the ordinary Poisson integral agrees
with this representation, since $\int_0^\pi\theta\beta(\theta)\,\ud\theta$
is finite. 

\subsection{Master equation formulation}
Let $\be_i$ denote insertion into the $i$th velocity block. For
$\phi\in\ca C_b^2(\R^{3N})$, $i\ne j$, and $v_i\ne v_j$ set
\begin{equation}\label{operator}
 \cL_N^{ij}\phi(\bv)=\int_{\Sp^2}[\phi(\bv^{ij,\sigma})-\phi(\bv)]
 B(|v_i-v_j|,\ell_{ij}\cdot\sigma)\,\ud\sigma .
\end{equation}
The operator is zero when $i=j$ or $v_i=v_j$. By \eqref{z} and
\eqref{atc}, writing $\Phi_{ij}(y)=\phi(\bv+y(\be_i-\be_j))-\phi(\bv)$,
we have
\begin{equation}\label{eq: para}
 \begin{aligned}
 \cL_N^{ij}\phi(\bv)
 &=|v_i-v_j|^\gamma\int_0^\pi\beta(\theta)\int_0^{2\pi}
       \Phi_{ij}(a(v_i,v_j,\theta,\varphi))\,\ud\varphi\,\ud\theta\\
 &=\int_0^\infty\int_0^{2\pi}
       \Phi_{ij}(c(v_i,v_j,z,\varphi))\,\ud\varphi\,\ud z .
 \end{aligned}
\end{equation}
Here the angular integral is over the full sphere. A reduction to a
hemisphere for symmetric tests is given in Lemma~\ref{lem:fold}.
Since $\cL_N^{ij}=\cL_N^{ji}$, the generator can be written as
\begin{equation}\label{eq:generator}
 \cL_N\phi(\bv)=\frac1{2N}\sum_{i,j=1}^N\cL_N^{ij}\phi(\bv)
              =\frac1N\sum_{i<j}\cL_N^{ij}\phi(\bv).
\end{equation}
At fixed midpoint, relative speed and remaining velocities, the
angular operator acting on $\ell_{ij}$ is
\begin{equation}\label{eq:angular-generator}
 \begin{aligned}
 \cB&=\int_0^\infty(P_h-\mathrm{Id})\omega(h)\,\ud h
      =-\Psi(-\Delta_{\Sp^2}),\\
 \Psi(\lambda)&=\int_0^\infty(1-e^{-\lambda h})\omega(h)\,\ud h,
                    \qquad \lambda\ge0 .
 \end{aligned}
\end{equation}
Indeed, \eqref{ass:omega} gives
$\int_0^\infty(1\wedge h)\omega(h)\,\ud h=\int_0^1\Omega(t)\,\ud t<\infty$.
For a $C^2$ test the azimuthally averaged increment is
$O(1-\cos\theta)$. Its absolute value is integrable after this
average since $\int_{\Sp^2}(1-\ell\cdot\sigma)\ca K_h(\ell\cdot\sigma)
\,\ud\sigma=1-e^{-2h}$ by the degree-one harmonics. This justifies
exchanging the heat and polar integrals. Acting on spherical harmonics
then gives \eqref{eq:angular-generator}.
Writing $\cB^{ij}$ for this operator on the relative direction, we
have $\cL_N^{ij}=|v_i-v_j|^\gamma\cB^{ij}$ for $v_i\ne v_j$.
The law $F_t^N$ of $\bV_t$ satisfies the weak master equation
\begin{equation}\label{eq:  wmaster}
 \frac{\ud}{\ud t}\ip{F_t^N,\phi}
 =\int_{\R^{3N}}\cL_N\phi(\bv)\,F_t^N(\ud\bv)
 =\frac1{2N}\sum_{i,j=1}^N\ip{F_t^N,\cL_N^{ij}\phi}.
\end{equation}
The angular operator is self-adjoint at fixed midpoint and relative
speed. Consequently the density satisfies, in the distributional sense,
\begin{equation}\label{eq: master}
 \partial_t F_t^N=\cL_N F_t^N=\frac1{2N}\sum_{i,j=1}^N\cL_N^{ij}F_t^N .
\end{equation}

\subsection{Main results}
For $g\in\ca P_{\mathrm{sym}}(\R^{3N})$, we use the total Fisher
information
\[
 I_N(g)=\int_{\{g>0\}}\frac{|\nabla g|^2}{g}\,\ud\bv
       =4\int_{\R^{3N}}|\nabla\sqrt g|^2\,\ud\bv
\]
when $g$ has a density with $\sqrt g\in H^1(\R^{3N})$.
Otherwise we put $I_N(g)=+\infty$.

\begin{theo}[Conservative particle dynamics]\label{kpst}
Assume \eqref{eq:exponents}, \eqref{eq:kernel} and \eqref{ass:omega}.
Let $f_0\in L^1(\R^3)\cap\ca P_2(\R^3)$ with $I_1(f_0)<\infty$.
For every $N\ge2$ there exist independent initial velocities of common
law $f_0$ and an independent family of Poisson random measures
as in \eqref{mea: oij} for which equation \eqref{mainsde}
has a weak solution, unique in law on $D([0,T],\R^{3N})$ for each
$T<\infty$. The process is exchangeable and Markov with extended
generator \eqref{eq:generator} in the martingale sense. For
$\Phi\in\ca{C}_b^2(\R^{3N})$,
\begin{equation}\label{eq:fisher}
\begin{aligned}
 \sum_i(V_t^i,|V_t^i|^2)&=\sum_i(V_0^i,|V_0^i|^2)
      &&\text{a.s.\ for all }t\ge0,\\
 \ip{F_t^N,\Phi}-\ip{f_0^{\otimes N},\Phi}
 &=\int_0^t\ip{F_u^N,\cL_N\Phi}\,\ud u ,\\
 I_N(F_t^N)&\le I_N(f_0^{\otimes N})=N I_1(f_0).
\end{aligned}
\end{equation}
\end{theo}

For the convergence estimate we assume a Gaussian upper bound and
normalize the momentum and energy. More precisely, suppose that
\begin{equation}\label{eq:data}
 \begin{gathered}
 0\le f_0(v)\le C e^{-|v|^2/C}\quad\text{for a.e. }v,\qquad I_1(f_0)<\infty,\\
 \int_{\R^3}(1,v,|v|^2)f_0(v)\,\ud v=(1,0,3),\qquad F_0^N=f_0^{\otimes N}.
 \end{gathered}
\end{equation}
Let $(f_t)_{t\ge0}$ be the weakly continuous conservative solution
of \eqref{eq:boltzmann} with locally bounded Fisher information and,
when $\gamma\le-2$, $f\in L^1_{\rm loc}([0,\infty),L^\infty(\rd))$.
Existence and uniqueness in this class follow from
\cite[Corollary~1.5(i), (1.23)]{MR2398952}.
In particular
\begin{equation}\label{eq: inv3}
 \begin{gathered}
 \int_{\rd}(1,v,|v|^2)f_t(v)\,\ud v=(1,0,3),\\
 \int_{\rd} f_t\log f_t\,\ud v\le\int_{\rd} f_0\log f_0\,\ud v,
 \qquad t\ge0 .
 \end{gathered}
\end{equation}

\begin{theo}[Quantitative propagation of chaos]\label{thm:local-weighted-kac}
Suppose that $B$ satisfies \eqref{eq:exponents}, \eqref{eq:kernel}
and \eqref{ass:omega}, and that $f_0$ satisfies \eqref{eq:data}.
Let $\bV$ be the process of Theorem~\ref{kpst}. There is a constant
$C=C(B,f_0)$ such that for every $N\ge2$ and $T\ge0$,
\begin{equation}\label{eq:weighted-rate}
 \sup_{0\le t\le T}\E[\cW_2^2(\mu_{\bV_t},f_t)]
 \le C e^{CT} N^{-1/(5+\nu)} .
\end{equation}
\end{theo}
\begin{rem}
In terms of the kinetic exponent $\gamma$, the convergence rate
in Theorem~\ref{thm:local-weighted-kac} is $N^{-2/(11-\gamma)}$. We do not expect this rate to be optimal. In particular, for
$\gamma>-1/4$, a sharper rate of $N^{-1/3}$ was obtained
in \cite{LXZ}. One advantage of our approach is its relative
simplicity and its applicability to the full range $-3<\gamma<0$.
Indeed, apart from the proofs of uniqueness in
Theorem~\ref{kpst} and uniform-in-time propagation of chaos in
Theorem~\ref{thm:uniform-kac}, the argument occupies approximately
24 pages.

We also emphasize that, within our approach, improving the power
of $N^{-1}$ in \eqref{eq:weighted-rate} alone would only affect
the constants in \eqref{u:mainrate}. Indeed, owing to the
exponential growth of the finite-time estimate, the transition
time remains of order $\log N$, and the exponent $\kappa$ in
\eqref{u:mainrate} is determined by the rate of convergence to
equilibrium for the Boltzmann equation.
\end{rem}

For probability measures $P,Q$ on the same space, we write
\[
 \cH(P\mid Q)=
 \begin{cases}
 \displaystyle\int\log\left(\frac{\ud P}{\ud Q}\right)\ud P,& P\ll Q,\\
 +\infty,&\text{otherwise}.
 \end{cases}
\]

\begin{theo}[Uniform-in-time propagation of chaos]\label{thm:uniform-kac}
Assume \eqref{eq:exponents}, \eqref{eq:kernel}, \eqref{ass:omega}
and \eqref{eq:data}. Assume in addition that for some $a_0\in(0,1]$,
\begin{equation}\label{u:initial-low}
 f_0(v)\ge a_0e^{-|v|^2/a_0}\qquad\text{for a.e.\ }v\in\rd .
\end{equation}
Let $\bV$ and $f$ be as in Theorem~\ref{thm:local-weighted-kac}.
For $\kappa=2/(4-\gamma)$ there exist $c,C>0$ depending only on
$B,f_0,a_0$ such that, for every $N\ge2$,
\begin{equation}\label{u:mainrate}
 \sup_{t\ge0}\left[
 \frac1N\cH(F_t^N\mid f_t^{\otimes N})
 +\E[\cW_2^2(\mu_{\bV_t},f_t)]\right]
 \le C\exp[-c(\log N)^\kappa].
\end{equation}
Without \eqref{u:initial-low}, the estimate for
$\E[\cW_2^2(\mu_{\bV_t},f_t)]$ holds for all $t\ge0$.
\end{theo}

A key ingredient in the proofs of Theorems~\ref{thm:local-weighted-kac}
and~\ref{thm:uniform-kac} is the following uniform Gaussian moment
estimate. It implies uniform bounds on all polynomial moments of the
particle system and, by weak convergence, the propagation of Gaussian
moments for $f_t$. Since the proof is lengthy and largely independent
of the main argument, we defer it to the appendix. 

\begin{prop}[Uniform Gaussian moment]\label{wt:mq}\label{u:gauss}
Under \eqref{eq:exponents}, \eqref{eq:kernel}, \eqref{ass:omega}
and $\eqref{eq:data}$, there exist $\alpha>0$ and $C<\infty$ depending
only on $B$ and $f_0$ such that
\begin{equation}\label{u:exp}
 \sup_{N\ge2}\sup_{t\ge0}\E[e^{\alpha|V_t^1|^2}]\le C.
\end{equation}
Moreover, since $F_t^{N:1}\rightharpoonup f_t,$ we immediately have
\begin{align}
    \int_{\R^3}e^{\alpha |v|^2} f_t \ud v \le C.
\end{align}
\end{prop}
Since $2(\gamma+\nu)=2-2\nu\in(-2,1)$,
Cauchy--Schwarz and Lemmas~\ref{lem:bounds} and Proposition \ref{wt:mq}  give
\begin{equation}\label{wt:wmom}
 \sup_{N\ge2}\sup_{t\ge0}\E[(1+|V_t^i|^2+|V_t^j|^2)^4|V_t^i-V_t^j|^{\gamma+\nu}]\le C .
\end{equation}

\subsection{Related work}

Kac \cite{MR84985} initiated the program of deriving the spatially
homogeneous Boltzmann equation from an $N$-particle system undergoing
random binary collisions and proved propagation of chaos for a
one-dimensional model of Maxwell molecules. Since then, Kac's program
has been extensively developed, particularly for Maxwell molecules
and hard potentials. The first quantitative results were obtained
in \cite{MR334788,MR224348} for bounded collision kernels and in
\cite{MR753814} for the unbounded collision kernel associated with
hard spheres. Using Tanaka's coupling method, Graham and M\'el\'eard
\cite{MR1428502} obtained one of the first quantitative estimates
of propagation of chaos for the Boltzmann equation with angular
cutoff in the Maxwellian case.

A major advance was made by Mischler and Mouhot \cite{MR3069113},
who developed an abstract analytical approach to establish
quantitative propagation of chaos uniformly in time. They obtained
a rate of order $N^{-1/(6+\delta)}$ for every $\delta>0$ for
Maxwell molecules and of order $(\log N)^{-r}$ for some $r>0$
for hard spheres. For Maxwell molecules, Cortez and Fontbona
\cite{MR3769742} subsequently improved the rate to $N^{-1/3}$.
More recently, using a Fourier method, the author \cite{Liu26}
obtained the optimal rate of order $N^{-1/2}$ under stronger
assumptions on the initial data. For hard potentials, Heydecker
\cite{MR4419606} obtained a rate of order $(\log N)^{1-1/\nu}$,
while Xu, Zhang and the author \cite{lxz} established a rate of
order $N^{-1/3}$ under stronger assumptions on the initial data.

\vip

For soft potentials, propagation of chaos has long remained a
challenging problem for both the Boltzmann and Landau equations.
The main difficulties arise from the singularity of the collision
kernel at small relative velocities and the limited regularity of
the solutions. For the Boltzmann equation without angular cutoff,
one must also deal with the singularity at grazing collisions.

A breakthrough in the regularity theory of these equations was
made by Guillen and Silvestre \cite{GS25}, who established the
monotonicity of the Fisher information along solutions of the
Landau equation. Shortly afterwards, Imbert, Silvestre and Villani
\cite{IMBERT24} established the corresponding result for the
Boltzmann equation. We also refer to \cite{villani24} for further
developments. Building on these Fisher information estimates,
Fournier and Mischler \cite{FMsoft} proved propagation of chaos
for moderately soft potentials, $\gamma\in(-2,0)$, by a martingale
method. Tabary \cite{Tabary26} extended their result to very soft
potentials, $\gamma\in(-3,-2]$, by deriving new estimates on the
dissipation of the Fisher information. On the quantitative side,
Xu, Zhang and the author \cite{LXZ} recently obtained a convergence
rate for $\gamma\in(-1,0)$ by a coupling method. In the present
work, we establish quantitative propagation of chaos for the full
range of soft potentials $\gamma\in(-3,0)$, both on finite time
intervals and uniformly in time, under the assumptions of
Theorems~\ref{thm:local-weighted-kac} and~\ref{thm:uniform-kac},
respectively.

\vip

Another closely related stochastic approximation of the Boltzmann
equation is the Nanbu particle system \cite{Nanbu83}, in which only
one of the two particles is updated at each collision. Propagation
of chaos for this system was established by Fournier and Mischler
\cite{MR3456347} for $\gamma\in[0,1]$, by Xu \cite{MR3784497}
for $\gamma\in(-1,0)$ and by Salem \cite{Salem19} for more singular
but nonphysical collision kernels.

\vip

We finally mention several related results on propagation of chaos
for the Landau equation. Using a coupling method, Fournier and
Guillin \cite{MR3621429} obtained quantitative estimates for Maxwell
molecules and hard potentials. Fournier and Hauray \cite{MR3572320}
treated the case of singular soft potentials. For Maxwell molecules,
estimates on the relative entropy of the joint law of the particle
system with respect to the tensorized solution of the Landau
equation were obtained in \cite{Carrillo}. More recently, Feng,
Wang and the author \cite{FLW26} established quantitative
propagation of chaos in relative entropy uniformly in time.

For the Kac particle system associated with the Landau equation,
Carrillo and Guo \cite{guo25} established the monotonicity of the
Fisher information at the particle level. Propagation of chaos
in the very soft potential and Coulomb regimes was subsequently
established by Tabary \cite{Tabary25} and Feng and Wang
\cite{fengwang25}. More recently, Feng and Wang \cite{FW26}
obtained quantitative estimates in relative entropy for the
Coulomb case, both on finite time intervals and uniformly in time.
Using a microcanonical binary-collision approximation, Du
\cite{Du26} obtained a finite-time convergence rate of order
$N^{-1}$ in relative entropy per particle for the Landau diffusion
with very soft potentials, including the Coulomb case.
\subsection{The weighted comparison and the proof idea}
Our approach is related in spirit to the modulated energy
method of Serfaty \cite{Serfaty20} and to the estimates
for regularized empirical measures developed in
\cite{ORT23,CHJ26}. Indeed, by the semigroup property
of the Gaussian kernel,
\begin{align*}
 \|\mu^\varepsilon_{\bv}-f*\psi_\varepsilon\|_2^2
 =\iint_{\rd\times\rd}\psi_{2\varepsilon}(v-w)
 (\mu_{\bv}-f)(\ud v)(\mu_{\bv}-f)(\ud w).
\end{align*}
In the present work, we consider a weighted approximation of
the positive part of $f_t-\mu^\varepsilon_{\bV_t}$.
More precisely, we choose a smooth approximation
$A_{\delta(v)}$ of the positive part such that
$ 0\le A'_{\delta(v)}
  (f_t(v)-\mu^\varepsilon_{\bv}(v))
  \le\indiq_{\{\mu^\varepsilon_{\bv}(v)<f_t(v)\}},$ which implies
  $ A'_{\delta(v)}(f_t(v)-\mu^\varepsilon_{\bv}(v))
  \mu^\varepsilon_{\bv}(v)
  \le\min\{\mu^\varepsilon_{\bv}(v),f_t(v)\}.$

The main advantage of this choice is that the corresponding
test function vanishes on
$\{\mu^\varepsilon_{\bV_t}\ge f_t\}$.
This property plays an essential role in controlling the
contribution of particles with small relative velocities.
Indeed, for $\gamma<0$, a direct estimate gives
\[
  \sup_{v_*\in\rd}\int_{\rd}|v-v_*|^\gamma
  \mu^\varepsilon_{\bv}(v)\,\ud v
  \le C\varepsilon^{\gamma/2}.
\]

On the other hand, by H\"older's inequality,
\begin{align*}
 &\int_{|v-v_*|\le1}|v-v_*|^\gamma
 A'_{\delta(v)}(f_t(v)-\mu^\varepsilon_{\bv}(v))
 \mu^\varepsilon_{\bv}(v)\,\ud v\\
 &\qquad\le
 \int_{|v-v_*|\le1}|v-v_*|^\gamma f_t(v)\,\ud v
 \le C\|f_t\|_p,
\end{align*}
provided that $\gamma p'>-3$.
Thus the contribution of particles with small relative
velocities can be controlled by the regularity of the
Boltzmann solution, uniformly in $N$ and $\varepsilon$.

\subsection{Plan of the paper}
Section~\ref{sec:angles} collects some estimates on the
angular kernel. In Section~\ref{sec:uniqueness}, we recall
several estimates on collision increments from
\cite{MR2398952,LXZ} and prove Theorem~\ref{kpst}.
Section~\ref{sec:inputs} is devoted to the regularity
and moment estimates used later.
In Sections~\ref{sec:weighted} and~\ref{comm}, we establish
the weighted $L^1$ estimates and complete the proof of
Theorem~\ref{thm:local-weighted-kac}.
Section~\ref{sec:uniform} is devoted to the proof of
Theorem~\ref{thm:uniform-kac}. Finally, in Appendix~A,
we prove the uniform propagation of Gaussian moments
stated in Proposition~\ref{wt:mq}.

\section{Angular estimates }\label{sec:angles}

\subsection{Heat mixtures and the angular kernel}

By monotonicity of $\Omega$, the upper bound in \eqref{ass:omega}
extends to $0<t\le1$ with a larger constant. Tonelli's theorem gives,
for $x>0$,
\begin{equation}\label{eq:omega-inc}
 \int_0^\infty\min\{1,x(h\wedge1)\}\omega(h)\,\ud h
 =x\int_0^{\min(1,1/x)}\Omega(t)\,\ud t
 \le C\min\{x,x^{\nu/2}\}.
\end{equation}
In particular the first moment of $\omega$ at infinity may be infinite,
as for $h^{-1-\nu/2}\indiq_{\{h<1\}}+h^{-2}\indiq_{\{h\ge1\}}$.
By \eqref{eq:angular-generator},
\begin{equation}\label{eq:omega-symbol}
 \Psi(\lambda)=\lambda\int_0^\infty e^{-\lambda t}\Omega(t)\,\ud t
 \quad(\lambda>0),\qquad \Psi(\lambda)\asymp\lambda^{\nu/2}
 \quad(\lambda\ge1).
\end{equation}
For $\lambda\ge1$ use \eqref{eq:omega-inc} for the upper bound and
$\Psi(\lambda)\ge(1-e^{-h_0})\Omega(h_0/\lambda)$ for the lower bound.
In particular
$\int_{\Sp^2}(1-\ell\cdot\sigma)b(\ell\cdot\sigma)\,\ud\sigma=\Psi(2)$.

We use the full sphere for labelled collisions. For symmetric tests
the two hemispheres contribute as follows.

\begin{lem}[Folded polar density]\label{lem:fold}
Under \eqref{eq:exponents}, \eqref{eq:kernel} and \eqref{ass:omega},
$\beta$ satisfies \eqref{cond: ineq: beta} and
$\beta(\pi-\theta)\asymp\theta$ for $0<\theta\le\pi/2$. We denote
\begin{equation}\label{eq:fold}
 \beta_{\rm sym}(\theta)=2\pi[\beta(\theta)+\beta(\pi-\theta)]
 \asymp\theta^{-1-\nu},\qquad 0<\theta\le\pi/2 .
\end{equation}
For $\Phi(v,v_*)=\Phi(v_*,v)$ write
$\Delta\Phi=\Phi(v',v_*')-\Phi(v,v_*)$. For $k=1,2$,
\[
 \int_{\Sp^2}(\Delta\Phi)^k b(\ell\cdot\sigma)\,\ud\sigma
 =\int_0^{\pi/2}\beta_{\rm sym}(\theta)
        \operatorname{av}_\varphi[(\Delta\Phi)^k]\,\ud\theta ,
\]
where $\operatorname{av}_\varphi=(2\pi)^{-1}\int_0^{2\pi}\ud\varphi$
and the integrals are understood after azimuthal averaging whenever
they exist.
\end{lem}

\begin{proof}
For $0<h\le1$, \cite[Theorem~1]{NSS} gives
\[
 c h^{-1}e^{-C\theta^2/h}\le\ca K_h(\cos\theta)
 \le C h^{-1}e^{-c\theta^2/h}.
\]
On $\theta\ge\pi/2$ the additional factor in the sharp upper bound
is at most $Ch^{-1/2}$ and is absorbed by reducing $c$.
For $h\ge1$ the semigroup property gives a uniform bound.
Choose $A>1$ with $C_0 A^{-\nu/2}\le c_0/2$. When $A\theta^2\le h_0$,
integration over $[\theta^2,A\theta^2]$ gives
\[
 b(\cos\theta)\ge c_A\theta^{-2}
 [\Omega(\theta^2)-\Omega(A\theta^2)]\ge c\theta^{-2-\nu}.
\]
The part $h\ge\theta^2$ is at most $C\theta^{-2}\Omega(\theta^2)$.
On $2^{-j-1}\theta^2<h\le2^{-j}\theta^2$, $j\ge0$, the contribution
is bounded by
\[
 C2^j\theta^{-2} e^{-c2^j}\Omega(2^{-j-1}\theta^2)
 \le C\theta^{-2-\nu}2^{j(1+\nu/2)}e^{-c2^j}.
\]
Thus $b(\cos\theta)\asymp\theta^{-2-\nu}$ near zero.
Away from zero the heat kernel is bounded by $C_\delta(1\wedge h)$
for $\delta\le\theta\le\pi$. Dominated convergence and positivity
give continuity and strict positivity of $b(\cos\theta)$ on $(0,\pi]$.
Multiplication by $\sin\theta$ gives the bounds on $\beta$.
Finally $(\theta,\varphi)\mapsto(\pi-\theta,\varphi+\pi)$ replaces
$\sigma$ by $-\sigma$, interchanging $v'$ and $v_*'$. This proves
the integral identity.
\end{proof}

\subsection{Estimates on the collision increments}

To compare two collisions we use Tanaka's change of azimuth,
as in \cite[Lemma~2.3]{MR3456347}. For $u,w\ne0$, let $\ca U(u,w)$
be the rotation of smallest angle sending $u/|u|$ to $w/|w|$.
For antipodal directions take a half-turn about $I(u)$.
The oriented angle from $I(w)$ to
$\ca U(u,w)I(u)$ around $w$ gives a measurable $\varphi_0(u,w)$ with
\begin{equation}\label{eq:tanaka}
 \Gamma(w,\varphi+\varphi_0(u,w))
 =\frac{|w|}{|u|}\ca U(u,w)\Gamma(u,\varphi).
\end{equation}
Set $\varphi_0=0$ if either vector vanishes. Since a rotation through
$\alpha$ moves a unit vector through an angle at most $\alpha$,
\[
 |\Gamma(u,\varphi)-\Gamma(w,\varphi+\varphi_0)|\le|u-w|.
\]
For $u=v-v_*$ and $w=\tilde v-\tilde v_*$ write
\begin{equation}\label{eq:marked-short}
 \begin{aligned}
 c(u)&=c(v,v_*,z,\varphi),&
 \int_{\rm ang}&=\int_0^\infty\!\int_0^{2\pi}\ud\varphi\,\ud z,\\
 c(w)&=c(\tilde v,\tilde v_*,z,\varphi+\varphi_0(u,w)).
 \end{aligned}
\end{equation}

\section{Uniqueness in law for the Kac particle system}\label{sec:uniqueness}

Assume the hypotheses of Theorem~\ref{kpst}. Fix $N\ge2$ and $T>0$.
Let $\bV$ be any weak solution of \eqref{mainsde} with initial law
$F_0^N=f_0^{\otimes N}$. Following Fournier and Mischler
\cite[proof of Proposition~1.2(ii), Step~3]{MR3456347}, we retain the
marks $z\le K$ and use the change of azimuth \eqref{eq:tanaka}.

For $K\ge1$ and $i<j$, we simply write
\[
 \varphi_{s,i,j}^K
 =\varphi_0\big(V^i_{s-}-V^j_{s-},
             \widehat V^{i,K}_{s-}-\widehat V^{j,K}_{s-}\big).
\]
On the same probability space, consider the system
\begin{equation}\label{eq:uni-cutoff}
\begin{aligned}
 \widehat{\bV}_t^K
 &=\bV_0+\sum_{i<j}(\be_i-\be_j)
   \int_0^t\!\int_0^K\!\int_0^{2\pi}
   c\big(\widehat V^{i,K}_{s-},\widehat V^{j,K}_{s-},
               z,\varphi+\varphi_{s,i,j}^K\big)
           \,O_{ij}(\ud s,\ud z,\ud\varphi).
\end{aligned}
\end{equation}

\begin{lem}[Law of the cutoff process]\label{lem:uni-law}
Equation \eqref{eq:uni-cutoff} has a unique adapted c\`adl\`ag
solution. The law of $\widehat{\bV}^K$ is independent of the choice of
$\bV$. Its generator is
\begin{equation}\label{eq:uni-generator}
 \cL_N^K\Phi(\bv)=\frac1N\sum_{i<j}\int_0^K\!\int_0^{2\pi}
 \Big[\Phi\big(\bv+(\be_i-\be_j)c(v_i,v_j,z,\varphi)\big)
                   -\Phi(\bv)\Big]\,\ud\varphi\,\ud z .
\end{equation}
Almost surely, for all $0\le t\le T$,
\[
 \sum_{i=1}^N\big(\widehat V_t^{i,K},|\widehat V_t^{i,K}|^2\big)
 =\sum_{i=1}^N\big(V_0^i,|V_0^i|^2\big).
\]
For every centered Maxwellian $M$, $\pi=M^{\otimes N}$ is reversible
for $\cL_N^K$.
\end{lem}

\begin{proof}
By \eqref{mea: oij},
\[
 \E\left[\sum_{i<j}O_{ij}\big((0,T]\times[0,K]\times[0,2\pi)\big)\right]
 =\binom N2\frac{2\pi KT}{N}=\pi KT(N-1).
\]
Almost surely there are finitely many such marks and their times are
distinct. At such a mark of $O_{ij}$, only particles $i,j$ are updated, with
\[
 \Delta\widehat V_s^{i,K}=-\Delta\widehat V_s^{j,K}
 =c\big(\widehat V^{i,K}_{s-},\widehat V^{j,K}_{s-},
               z,\varphi+\varphi_{s,i,j}^K\big).
\]
Recursion over the marks gives existence and uniqueness, and
\eqref{Bol1} gives both conservation laws.

The shift $\varphi_{s,i,j}^K$ is predictable. For every bounded
measurable $2\pi$-periodic function $h$,
\[
 \frac1{2\pi}\int_0^{2\pi}h(\varphi+\varphi_{s,i,j}^K)\,\ud\varphi
 =\frac1{2\pi}\int_0^{2\pi}h(\varphi)\,\ud\varphi .
\]
Each pair has rate $2\pi K/N$. Given the past and the pair $i,j$,
the conditional law of $(z,\varphi+\varphi_{s,i,j}^K)$ at a
retained mark is
\[
  \frac{\indiq_{\{0\le z\le K\}}}{2\pi K}\,\ud z\,\ud\varphi
  \qquad(0\le\varphi<2\pi).
\]
This gives \eqref{eq:uni-generator}. Iterating the transition law at
successive marks determines the path law from $F_0^N$.

To prove reversibility, use \eqref{eq: para} and
$z=|v_i-v_j|^\gamma H(\theta)$. For $v_i\ne v_j$ the angular kernel is
\[
 |v_i-v_j|^\gamma b(\ell_{ij}\cdot\sigma)
 \indiq_{\{|v_i-v_j|^\gamma H(\arccos(\ell_{ij}\cdot\sigma))\le K\}} .
\]
In polar coordinates,
\begin{align*}
 \ud v_i\,\ud v_j
 &=\tfrac18 |v_i-v_j|^2\,\ud(v_i+v_j)\,\ud|v_i-v_j|\,\ud\ell_{ij},\\
 |v_i|^2+|v_j|^2
 &=\tfrac12\big(|v_i+v_j|^2+|v_i-v_j|^2\big).
\end{align*}
Thus at fixed $v_i+v_j$ and $|v_i-v_j|$ the density $M(v_i)M(v_j)$
is constant in $\ell_{ij}$. Interchanging $\ell_{ij}$ and $\sigma$
gives, for bounded measurable $\Phi,\Psi$,
\[
 \int\Phi\,\cL_N^K\Psi\,\ud\pi=\int\Psi\,\cL_N^K\Phi\,\ud\pi,
 \qquad \int\cL_N^K\Phi\,\ud\pi=0 .
\]
Since $\cL_N^K$ is bounded on bounded measurable functions, the same
symmetry holds for $\exp(t\cL_N^K)$.
\end{proof}

\begin{lem}[Truncation of the collision integrals]\label{lem:uni-marks}
For $v\ne v_*$ and $K\ge1$,
\begin{align}
 \int_0^K\!\int_0^{2\pi}|c(v,v_*,z,\varphi)|^2\,\ud\varphi\,\ud z
 &\le C_2|v-v_*|^{2+\gamma},\label{eq:uni-moment}\\
 \left|\int_0^K\!\int_0^{2\pi}c(v,v_*,z,\varphi)\,\ud\varphi\,\ud z\right|
 &\le C_2|v-v_*|^{1+\gamma}.\label{eq:uni-mean}
\end{align}
Moreover, for $0<\delta<R$ and $\delta\le |v-v_*|\le R$,
\begin{equation}\label{eq:uni-tail}
\begin{aligned}
 &\int_K^\infty\left(\int_0^{2\pi}|c(v,v_*,z,\varphi)|^2\,\ud\varphi
 +\left|\int_0^{2\pi}c(v,v_*,z,\varphi)\,\ud\varphi\right|\right)\ud z\\
 &\hspace{35mm}\le C_{\delta,R}K^{1-2/\nu}.
\end{aligned}
\end{equation}
\end{lem}

\begin{proof}
For $\theta=G(z/|v-v_*|^\gamma)$, \eqref{z} and \eqref{num} give
\begin{align*}
 \int_0^{2\pi}|c(v,v_*,z,\varphi)|^2\,\ud\varphi
 &=2\pi |v-v_*|^2\sin^2(\theta/2),\\
 \int_0^{2\pi}c(v,v_*,z,\varphi)\,\ud\varphi
 &=-2\pi(v-v_*)\sin^2(\theta/2).
\end{align*}
Changing variables by $z=|v-v_*|^\gamma H(\theta)$ gives
\begin{align*}
 2\pi\int_0^K\sin^2\left(\tfrac12G(z/|v-v_*|^\gamma)\right)\ud z
 &=2\pi|v-v_*|^\gamma
   \int_{G(K/|v-v_*|^\gamma)}^\pi\sin^2(\theta/2)\beta(\theta)\,\ud\theta\\
 &\le C_2|v-v_*|^\gamma ,
\end{align*}
where $C_2=2\pi\int_0^\pi\sin^2(\theta/2)\beta(\theta)\,\ud\theta<\infty$. This proves
\eqref{eq:uni-moment} and \eqref{eq:uni-mean}. For the remaining marks,
\eqref{con1} and $\nu<2$ yield
\begin{align*}
 \int_K^\infty\sin^2\left(\tfrac12G(z/|v-v_*|^\gamma)\right)\ud z
 &\le \frac{c_3^2}4 |v-v_*|^{2\gamma/\nu}
                 \int_K^\infty z^{-2/\nu}\,\ud z\\
 &=\frac{c_3^2\nu}{4(2-\nu)}
       |v-v_*|^{2\gamma/\nu}K^{1-2/\nu}.
\end{align*}
Multiplication by $2\pi(|v-v_*|^2+|v-v_*|)$ gives \eqref{eq:uni-tail}.
\end{proof}
\begin{lem}\label{lem:uni-lipschitz}
Under \eqref{eq:exponents}, \eqref{eq:kernel} and \eqref{ass:omega},
for $K\ge1$, we write
\[
 \Delta_{c_K}:=c(v,v_*,z,\varphi)-\indiq_{\{z\le K\}}
 c(\tilde v,\tilde v_*,z,\varphi+\varphi_0(v-v_*,\tilde v-\tilde v_*)).
\]
Then, for every $0<\delta<R$, there exists a constant $C_{\delta,R}>0$
independent of $K$ such that, for any $v,v_*,\tilde v,\tilde v_*\in\rd$
with $\delta\le |v-v_*|,|\tilde v-\tilde v_*|\le R$,
\begin{align}
 \Big|\int_0^\infty\!\int_0^{2\pi}\Delta_{c_K}\,\ud\varphi\,\ud z\Big|
 &\le C_{\delta,R}\Big(|(v-v_*)-(\tilde v-\tilde v_*)|+K^{1-2/\nu}\Big),
 \label{ineq: KKp22cut11}\\
 \int_0^\infty\!\int_0^{2\pi}|\Delta_{c_K}|^2\,\ud\varphi\,\ud z
 &\le C_{\delta,R}\Big(|(v-v_*)-(\tilde v-\tilde v_*)|^2+K^{1-2/\nu}\Big).
 \label{ineq: KKp22cut2}
\end{align}
\end{lem}

\begin{proof}
We use the notation \eqref{eq:marked-short} with $u=v-v_*$ and
$w=\tilde v-\tilde v_*$.

\smallskip
\noindent{\bf Step 1.}
Recall that $\theta=G(z/|u|^\gamma)$ and
$c(u)=-\frac{1-\cos\theta}{2}u+\frac{\sin\theta}{2}\Gamma(u,\varphi)$.
Since $\int_0^{2\pi}\Gamma(u,\varphi)\,\ud\varphi=0$, we obtain
\begin{align*}
 \int_{\rm ang}c(u)
 &=-2\pi u\int_0^\infty\frac{1-\cos G(z/|u|^\gamma)}2\,\ud z\\
 &=-2\pi u|u|^\gamma\int_0^\infty\frac{1-\cos G(z)}2\,\ud z
 =-C_2u|u|^\gamma,
\end{align*}
where $C_2=2\pi\int_0^\pi\sin^2(\theta/2)\beta(\theta)\,\ud\theta<\infty$.
Similarly, $\int_{\rm ang}c(w)=-C_2w|w|^\gamma$. Hence,
\begin{align*}
 \Big|\int_{\rm ang}(c(u)-c(w))\Big|
 &\le C\big|u|u|^\gamma-w|w|^\gamma\big|\\
 &\le C|u|^\gamma|u-w|+C|w|\big||u|^\gamma-|w|^\gamma\big|
 \le C_{\delta,R}|u-w|.
\end{align*}
Moreover, by \eqref{con1} and $\nu<2$,
\begin{align*}
 \Big|\int_K^\infty\!\int_0^{2\pi}c(w)\,\ud\varphi\,\ud z\Big|
 &=2\pi|w|\int_K^\infty\frac{1-\cos G(z/|w|^\gamma)}2\,\ud z\\
 &\le C|w|^{1+2\gamma/\nu}\int_K^\infty z^{-2/\nu}\,\ud z
 \le C_{\delta,R}K^{1-2/\nu}.
\end{align*}
Since $\Delta_{c_K}=c(u)-c(w)+\indiq_{\{z>K\}}c(w)$,
we immediately obtain \eqref{ineq: KKp22cut11}.

\smallskip
\noindent{\bf Step 2.}
We next prove \eqref{ineq: KKp22cut2}. Writing
$\tilde\theta=G(z/|w|^\gamma)$ and $\varphi_0=\varphi_0(u,w)$, we have
\begin{align*}
 c(u)-c(w)
 &=-\frac{1-\cos\theta}{2}(u-w)
   +\frac{\cos\theta-\cos\tilde\theta}{2}w\\
 &\quad+\frac{\sin\theta}{2}
 \big[\Gamma(u,\varphi)-\Gamma(w,\varphi+\varphi_0)\big]
 +\frac{\sin\theta-\sin\tilde\theta}{2}\Gamma(w,\varphi+\varphi_0).
\end{align*}
By \eqref{eq:tanaka}, $|\Gamma(u,\varphi)-\Gamma(w,\varphi+\varphi_0)|
\le|u-w|$ and $|\Gamma(w,\varphi+\varphi_0)|=|w|$, whence
\begin{align*}
 |c(u)-c(w)|^2
 &\le C|u-w|^2\theta^2+C|w|^2|\theta-\tilde\theta|^2\\
 &=C|u-w|^2G^2(z/|u|^\gamma)
 +C|w|^2\big|G(z/|u|^\gamma)-G(z/|w|^\gamma)\big|^2.
\end{align*}
By \eqref{con1},
\[
 \int_0^\infty G^2(z/|u|^\gamma)\,\ud z
 =|u|^\gamma\int_0^\infty G^2(z)\,\ud z
 \le C\delta^\gamma\int_0^\infty(1+z)^{-2/\nu}\,\ud z
 \le C\delta^\gamma.
\]
Furthermore, by \cite[Lemma~1.1(i)]{MR2398952} and the mean value theorem,
\begin{align*}
 \int_0^\infty\big|G(z/|u|^\gamma)-G(z/|w|^\gamma)\big|^2\,\ud z
 &\le C\frac{(|u|^\gamma-|w|^\gamma)^2}{|u|^\gamma+|w|^\gamma}\\
 &\le C\frac{\delta^{2\gamma-2}}{R^\gamma}
       \big||u|-|w|\big|^2
 \le C_{\delta,R}|u-w|^2.
\end{align*}
Consequently,
\[
 \int_{\rm ang}|c(u)-c(w)|^2\le C_{\delta,R}|u-w|^2.
\]

\smallskip
\noindent{\bf Step 3.}
Finally, by Step~2 and \eqref{eq:uni-tail},
\begin{align*}
 \int_{\rm ang}|\Delta_{c_K}|^2
 &\le2\int_{\rm ang}|c(u)-c(w)|^2
 +2\int_K^\infty\!\int_0^{2\pi}|c(w)|^2\,\ud\varphi\,\ud z\\
 &\le C_{\delta,R}|u-w|^2
 +4\pi|w|^2\int_K^\infty\sin^2\left(\frac12G(z/|w|^\gamma)\right)\ud z\\
 &\le C_{\delta,R}\big(|u-w|^2+K^{1-2/\nu}\big).
\end{align*}
This finishes the proof.
\end{proof}
\begin{lem}[Uniform separation]\label{lem:uni-separation}
For any initial density $F_0^N$ on $\R^{3N}$,
\begin{equation}\label{eq:cutoff-separation}
 \lim_{\varepsilon\downarrow0}\sup_{K\ge1}
 \bbP\left(\inf_{0\le t\le T}\min_{i<j}
    |\widehat V_t^{i,K}-\widehat V_t^{j,K}|\le\varepsilon\right)=0 .
\end{equation}
More precisely, for $\pi=M^{\otimes N}$ and $0<\varepsilon<1$,
\begin{equation}\label{eq:uni-maxwell}
 \sup_{K\ge1}\bbP_\pi\left(\inf_{0\le t\le T}\min_{i<j}
    |\widehat V_t^{i,K}-\widehat V_t^{j,K}|\le\varepsilon\right)
 \le C_{N,M}(\varepsilon^3+T\varepsilon),
\end{equation}
where $\bbP_\pi$ denotes the law of the cutoff process started from $\pi$.
\end{lem}

\begin{proof}
Fix $i<j$. Take a radial function $\eta\in C_c^\infty(\rd)$ with
$\indiq_{\{|x|\le1\}}\le\eta(x)\le\indiq_{\{|x|\le2\}}$ and put
\[
 \Phi_\varepsilon(\bv)=\eta\left(\frac{v_i-v_j}{\varepsilon}\right),
 \qquad
 \tau_\varepsilon=T\wedge\inf\{t\ge0:
      |\widehat V_t^{i,K}-\widehat V_t^{j,K}|\le\varepsilon\}.
\]
The cutoff process has finitely many jumps on $[0,T]$. Thus
\[
 \indiq_{\{\inf_{0\le t\le T}|\widehat V_t^{i,K}
             -\widehat V_t^{j,K}|\le\varepsilon\}}
 \le\Phi_\varepsilon(\widehat{\bV}_{\tau_\varepsilon}^K).
\]
By the stopped martingale identity and Lemma~\ref{lem:uni-law},
\begin{align}
 \E_\pi[\Phi_\varepsilon(\widehat{\bV}_{\tau_\varepsilon}^K)]
 &=\int\Phi_\varepsilon\,\ud\pi+
   \E_\pi\Big[\int_0^{\tau_\varepsilon}
     \cL_N^K\Phi_\varepsilon(\widehat{\bV}_s^K)\,\ud s\Big]\notag\\
 &\le\int\Phi_\varepsilon\,\ud\pi+
      T\int(\cL_N^K\Phi_\varepsilon)_+\,\ud\pi\notag\\
 &=\int\Phi_\varepsilon\,\ud\pi+
      T\int(\cL_N^K\Phi_\varepsilon)_-\,\ud\pi .\label{eq:uni-stop}
\end{align}
The last equality follows from $\int\cL_N^K\Phi_\varepsilon\,\ud\pi=0$.
Since $\Phi_\varepsilon\ge0$, \eqref{eq:uni-generator} gives
\[
 (\cL_N^K\Phi_\varepsilon)_-
 \le\indiq_{\{|v_i-v_j|\le2\varepsilon\}}
                     |\cL_N^K\Phi_\varepsilon|.
\]

A collision of $i,j$ preserves $|v_i-v_j|$, and a collision involving
neither index leaves $v_i-v_j$ unchanged. The identity
$c(v_p,v_i,z,\pi-\varphi)=-c(v_i,v_p,z,\varphi)$ allows us to put
$i$ first in the pair $i,p$. For $p\ne i,j$, Taylor's formula gives
\begin{align*}
 &\left|\int_0^K\!\int_0^{2\pi}
 \left[\eta\left(\frac{v_i-v_j+c(v_i,v_p,z,\varphi)}{\varepsilon}\right)
                 -\eta\left(\frac{v_i-v_j}{\varepsilon}\right)\right]
       \ud\varphi\,\ud z\right|\\
 &\quad\le\frac{\|\nabla\eta\|_\infty}{\varepsilon}
        \left|\int_0^K\!\int_0^{2\pi}
                 c(v_i,v_p,z,\varphi)\,\ud\varphi\,\ud z\right|\\
 &\qquad\quad+\frac{\|D^2\eta\|_\infty}{2\varepsilon^2}
       \int_0^K\!\int_0^{2\pi}|c(v_i,v_p,z,\varphi)|^2\,\ud\varphi\,\ud z\\
 &\quad\le C\left(\frac{|v_i-v_p|^{1+\gamma}}{\varepsilon}
            +\frac{|v_i-v_p|^{2+\gamma}}{\varepsilon^2}\right)
\end{align*}
by \eqref{eq:uni-moment} and \eqref{eq:uni-mean}. For the pair $j,p$,
the increment of $v_i-v_j$ is $-c(v_j,v_p,z,\varphi)$ after a change
of azimuth. Hence, for $\pi$-almost every $\bv$,
\[
 |\cL_N^K\Phi_\varepsilon(\bv)|
 \le\frac C N\sum_{p\ne i,j}\sum_{l\in\{i,j\}}
 \left(\frac{|v_l-v_p|^{1+\gamma}}{\varepsilon}
       +\frac{|v_l-v_p|^{2+\gamma}}{\varepsilon^2}\right).
\]

For $q\in\{1+\gamma,2+\gamma\}\subset(-3,2)$, splitting at
$|v-v_*|=1$ yields
\begin{align*}
 \int_{\rd}|v-v_*|^q M(v_*)\,\ud v_*
 &\le \frac{4\pi\|M\|_\infty}{q+3}
   +\int_{\rd}(1+2|v|^2+2|v_*|^2)M(v_*)\,\ud v_*\\
 &\le C_M(1+|v|^2).
\end{align*}
Integrating first in $v_p$ and using $\varepsilon<1$, we obtain
\begin{align*}
 \int(\cL_N^K\Phi_\varepsilon)_-\,\ud\pi
 &\le\frac{C_M}{\varepsilon^2}
      \int_{\{|v_i-v_j|\le2\varepsilon\}}
                (1+|v_i|^2+|v_j|^2)\,\ud\pi\\
 &\le\frac{2C_M}{\varepsilon^2}
       \int_{\rd}(1+|v|^2)M(v)
         \left(\int_{|v-v_*|\le2\varepsilon}M(v_*)\,\ud v_*\right)\ud v
 \le C_M\varepsilon .
\end{align*}
Moreover, $\int\Phi_\varepsilon\,\ud\pi\le
\|M\|_\infty |B(0,2\varepsilon)|\le C_M\varepsilon^3$.
Inserting these two estimates into \eqref{eq:uni-stop} and summing
over $i<j$ proves \eqref{eq:uni-maxwell}.

Finally, let $g=\ud F_0^N/\ud\pi$. For every event $A$ on the cutoff
path space and every $L>0$, Lemma~\ref{lem:uni-law} gives
\[
 \bbP(\widehat{\bV}^K\in A)
 =\E_\pi\left[g(\widehat{\bV}_0^K)\indiq_{\{\widehat{\bV}^K\in A\}}\right]
 \le\int_{\{g>L\}}g\,\ud\pi+L\,\bbP_\pi(\widehat{\bV}^K\in A).
\]
Thus
\begin{align*}
 &\sup_{K\ge1}\bbP\left(\inf_{0\le t\le T}\min_{i<j}
        |\widehat V_t^{i,K}-\widehat V_t^{j,K}|\le\varepsilon\right)
 \le\int_{\{g>L\}}g\,\ud\pi+LC_{N,M}(\varepsilon^3+T\varepsilon).
\end{align*}
First let $\varepsilon\downarrow0$ and then $L\uparrow\infty$.
Since $\int g\,\ud\pi=1$, this proves \eqref{eq:cutoff-separation}.
\end{proof}

\begin{lem}[Stopped comparison]\label{lem:uni-comparison}
Let $0<\delta<1$ and $R>1$. Define the stopping time
\begin{equation}\label{eq:uni-time}
 \tau=T\wedge\inf\left\{t\ge0:
 \begin{array}{l}
  \displaystyle\min_{i<j}|\widehat V_t^{i,K}-\widehat V_t^{j,K}|<4\delta\\
  \text{or }\ |\widehat{\bV}_t^K|>R
  \quad\text{or }\ |\bV_t-\widehat{\bV}_t^K|>\delta
 \end{array}\right\}.
\end{equation}
There exists $C_{T,\delta,R}$ independent of $N$ and $K$ such that
\begin{equation}\label{eq:uni-stopped}
 \frac1N\E\left[\sup_{0\le t\le T}
   |\bV_{t\wedge\tau}-\widehat{\bV}_{t\wedge\tau}^K|^2\right]
 \le C_{T,\delta,R}K^{1-2/\nu}.
\end{equation}
\end{lem}

\begin{proof}
For $0<s\le\tau$ and $i<j$, the left limits satisfy
\begin{align*}
 |V^i_{s-}-V^j_{s-}|
 &\ge|\widehat V^{i,K}_{s-}-\widehat V^{j,K}_{s-}|
                  -2|\bV_{s-}-\widehat{\bV}_{s-}^K|
 \ge4\delta-2\delta=2\delta,\\
 |V^i_{s-}-V^j_{s-}|
 &\le2|\bV_{s-}|\le2(R+\delta),\qquad
 4\delta\le|\widehat V^{i,K}_{s-}-\widehat V^{j,K}_{s-}|\le2R .
\end{align*}
In particular the bounds hold for the states just before a jump at
$\tau$. For $i<j$ write the difference of the two increments as
\begin{align*}
 \Delta_{ij}^K(s,z,\varphi)
 & =c(V^i_{s-},V^j_{s-},z,\varphi)
   -\indiq_{\{z\le K\}}
       c(\widehat V^{i,K}_{s-},\widehat V^{j,K}_{s-},
                        z,\varphi+\varphi_{s,i,j}^K)\\
 & =\Big[c(V^i_{s-},V^j_{s-},z,\varphi)
       -c(\widehat V^{i,K}_{s-},\widehat V^{j,K}_{s-},
                        z,\varphi+\varphi_{s,i,j}^K)\Big]\\
 &\quad+\indiq_{\{z>K\}}
       c(\widehat V^{i,K}_{s-},\widehat V^{j,K}_{s-},
                        z,\varphi+\varphi_{s,i,j}^K).
\end{align*}
We use $\int_{\rm ang}$ as in \eqref{eq:marked-short}, always integrating
first in $\varphi$. Apply Lemma \ref{lem:uni-lipschitz}, we obtain
\begin{align*}
 \int_{\rm ang}|\Delta_{ij}^K|^2
 &\le C_{\delta,R}\Big(
  |(V^i_{s-}-V^j_{s-})-(\widehat V^{i,K}_{s-}-\widehat V^{j,K}_{s-})|^2
      +K^{1-2/\nu}\Big),\\
 \left|\int_{\rm ang}\Delta_{ij}^K\right|^2
 &\le C_{\delta,R}\Big(
  |(V^i_{s-}-V^j_{s-})-(\widehat V^{i,K}_{s-}-\widehat V^{j,K}_{s-})|^2
      +K^{2-4/\nu}\Big).
\end{align*}
Since $K\ge1$ and $\nu<2$, $K^{2-4/\nu}\le K^{1-2/\nu}$. Using
\[
 \sum_{i<j}|v_i-v_j|^2
   =N\sum_{i=1}^N|v_i|^2-\left|\sum_{i=1}^Nv_i\right|^2
   \le N|\bv|^2 ,
\]
we conclude that for $0<s\le\tau$,
\begin{equation}\label{eq:uni-pairs}
 \frac1{N^2}\sum_{i<j}\left(
   \int_{\rm ang}|\Delta_{ij}^K|^2+
   \left|\int_{\rm ang}\Delta_{ij}^K\right|^2\right)
 \le C_{\delta,R}\left(
    \frac{|\bV_{s-}-\widehat{\bV}_{s-}^K|^2}{N}
        +K^{1-2/\nu}\right).
\end{equation}

Compensating the integrals in \eqref{eq:uni-cutoff} and subtracting
from \eqref{mainsde}, we obtain
\begin{equation}\label{eq:uni-difference}
\begin{aligned}
 \bV_{t\wedge\tau}-\widehat{\bV}_{t\wedge\tau}^K
 &=\sum_{i<j}(\be_i-\be_j)
   \int_0^{t\wedge\tau}\!\int_0^\infty\!\int_0^{2\pi}
     \Delta_{ij}^K(s,z,\varphi)\,
        \widetilde O_{ij}(\ud s,\ud z,\ud\varphi)\\
 &\quad+\frac1N\int_0^{t\wedge\tau}\sum_{i<j}(\be_i-\be_j)
        \left(\int_{\rm ang}\Delta_{ij}^K(s,z,\varphi)\right)\ud s .
\end{aligned}
\end{equation}
The integrals in the first term are square integrable by
\eqref{eq:uni-pairs} and orthogonal for distinct pairs. For $x\in\rd$
we have $|(\be_i-\be_j)x|^2=2|x|^2$. By Doob's inequality and the
Poisson isometry with intensity \eqref{mea: oij},
\begin{align*}
 &\frac1N\E\left[\sup_{0\le r\le t}
 \left|\sum_{i<j}(\be_i-\be_j)
   \int_0^{r\wedge\tau}\!\int_0^\infty\!\int_0^{2\pi}
     \Delta_{ij}^K(s,z,\varphi)\,
           \widetilde O_{ij}(\ud s,\ud z,\ud\varphi)\right|^2\right]\\
 &\qquad\le\frac4{N^2}\sum_{i<j}
    \E\int_0^{t\wedge\tau}\int_{\rm ang}
       |(\be_i-\be_j)\Delta_{ij}^K|^2\,\ud s\\
 &\qquad=\frac8{N^2}\sum_{i<j}
    \E\int_0^{t\wedge\tau}\int_{\rm ang}|\Delta_{ij}^K|^2\,\ud s .
\end{align*}
For the drift we use the following consequence of Cauchy--Schwarz.
For any $x_{ij}\in\rd$, $i<j$,
\begin{align*}
 \left|\sum_{i<j}(\be_i-\be_j)x_{ij}\right|^2
 &=\sup_{|\bv|=1}
       \left|\sum_{i<j}(v_i-v_j)\cdot x_{ij}\right|^2\\
 &\le\sup_{|\bv|=1}\sum_{i<j}|v_i-v_j|^2\sum_{i<j}|x_{ij}|^2
 \le N\sum_{i<j}|x_{ij}|^2 .
\end{align*}
A further application of Cauchy--Schwarz in time gives
\begin{align*}
 &\frac1N\E\left[\sup_{0\le r\le t}
   \left|\frac1N\int_0^{r\wedge\tau}
     \sum_{i<j}(\be_i-\be_j)\left(\int_{\rm ang}\Delta_{ij}^K\right)
               \ud s\right|^2\right]\\
 &\qquad\le\frac{T}{N^3}\E\int_0^{t\wedge\tau}
     \left|\sum_{i<j}(\be_i-\be_j)
             \left(\int_{\rm ang}\Delta_{ij}^K\right)\right|^2\ud s\\
 &\qquad\le\frac{T}{N^2}\sum_{i<j}\E\int_0^{t\wedge\tau}
      \left|\int_{\rm ang}\Delta_{ij}^K\right|^2\,\ud s .
\end{align*}
By \eqref{eq:uni-difference}, $|x+y|^2\le2|x|^2+2|y|^2$ and
\eqref{eq:uni-pairs}, for $0\le t\le T$ we get
\begin{align*}
 &\frac1N\E\left[\sup_{0\le r\le t}
       |\bV_{r\wedge\tau}-\widehat{\bV}_{r\wedge\tau}^K|^2\right]\\
 &\quad\le\frac{16+2T}{N^2}\sum_{i<j}
 \E\int_0^{t\wedge\tau}\left(\int_{\rm ang}|\Delta_{ij}^K|^2
            +\left|\int_{\rm ang}\Delta_{ij}^K\right|^2\right)\ud s\\
 &\quad\le C_{T,\delta,R}\left(
   \int_0^t\frac1N\E\left[\sup_{0\le r\le s}
       |\bV_{r\wedge\tau}-\widehat{\bV}_{r\wedge\tau}^K|^2\right]\ud s
             +K^{1-2/\nu}\right).
\end{align*}
Gronwall's lemma gives \eqref{eq:uni-stopped}.
\end{proof}

\begin{proof}[Proof of  Theorem~\ref{kpst}]
For the existence of weak solutions to \eqref{mainsde}, we rely on
the results of Fournier and Mischler \cite{FMsoft} and Tabary
\cite{Tabary26}. It remains to prove uniqueness in law. 
Fix $a>0$, $0<\delta<\min\{1,a\}$ and $R>1$. Let $\tau$ be given
by \eqref{eq:uni-time}. By Lemma~\ref{lem:uni-law},
$\sup_{0\le t\le T}|\widehat{\bV}_t^K|=|\bV_0|$ almost surely.
Right continuity therefore gives
\begin{align*}
 \left\{\sup_{0\le t\le T}|\bV_t-\widehat{\bV}_t^K|>a\right\}
 &\subset\{|\bV_0|>R\}\\
 &\quad\cup\left\{\inf_{0\le t\le T}\min_{i<j}
           |\widehat V_t^{i,K}-\widehat V_t^{j,K}|\le4\delta\right\}\\
 &\quad\cup\left\{\sup_{0\le t\le T}
    |\bV_{t\wedge\tau}-\widehat{\bV}_{t\wedge\tau}^K|\ge\delta\right\}.
\end{align*}
Indeed, on the event on the left and outside the first two events
on the right,
\[
 \tau=\inf\{t\in[0,T]:|\bV_t-\widehat{\bV}_t^K|>\delta\},
 \qquad
 |\bV_\tau-\widehat{\bV}_\tau^K|\ge\delta .
\]

By Chebyshev's inequality and Lemma~\ref{lem:uni-comparison},
\begin{align*}
 &\bbP\left(\sup_{0\le t\le T}|\bV_t-\widehat{\bV}_t^K|>a\right)\\
 &\quad\le\bbP(|\bV_0|>R)
   +\sup_{L\ge1}\bbP\left(\inf_{0\le t\le T}\min_{i<j}
     |\widehat V_t^{i,L}-\widehat V_t^{j,L}|\le4\delta\right)
   +\frac{C_{T,\delta,R}N}{\delta^2}K^{1-2/\nu}.
\end{align*}
For fixed $N,\delta,R$, the last term tends to zero as $K\to\infty$.
Letting $\delta\downarrow0$ by Lemma~\ref{lem:uni-separation} and then
$R\uparrow\infty$, we obtain
\[
 \lim_{K\to\infty}
 \bbP\left(\sup_{0\le t\le T}|\bV_t-\widehat{\bV}_t^K|>a\right)=0
 \qquad\text{for every }a>0.
\]
Consequently, for every bounded continuous functional $\Phi$ on
$D([0,T],\R^{3N})$ endowed with the Skorokhod topology,
\[
 \E\big[\Phi((\bV_t)_{0\le t\le T})\big]
 =\lim_{K\to\infty}\E\big[\Phi((\widehat{\bV}_t^K)_{0\le t\le T})\big].
\]
By Lemma~\ref{lem:uni-law} the right-hand side is the same for every
weak solution with initial law $F_0^N$. This proves uniqueness in law.
In particular, for $f_0=M$, the stationarity of $\widehat{\bV}^K$
passes to $\bV$.
\end{proof}

\section{The Boltzmann equation and its regularity}\label{sec:inputs}

\subsection{Angular regularity of the particle and product laws}
For $i\ne j$, we write
\[
 m=\frac{v_i+v_j}{2},\qquad r=|v_i-v_j|,\qquad
 \ell_{ij}=\frac{v_i-v_j}{|v_i-v_j|}.
\]
Denoting by $Z_{ij}=(m,r,(v_k)_{k\ne i,j})$, we have
\[
 \ud\bv=\ud Z_{ij}\,\ud\ell_{ij},\qquad
 \ud Z_{ij}=r^2\,\ud m\,\ud r
             \prod_{k\ne i,j}\ud v_k.
\]

For a density $F$ define
\[
 \ca D_{ij}(F)=\int r^{\gamma-2}
     \|\sqrt F\|_{\dot H^{1+\nu/2}(\Sp^2_{\ell_{ij}})}^2\,\ud Z_{ij}.
\]
For $F=f\otimes f$ we use this definition with $N=2$.

\begin{lem}\label{lem: L12N FNt}
Under \eqref{eq:exponents}, \eqref{eq:kernel}, \eqref{ass:omega} and \eqref{eq:data},
there exists a weakly continuous conservative solution $f$ of
\eqref{eq:boltzmann} satisfying \eqref{eq: inv3}. For all $T\ge0$,
$N\ge2$ and $i<j$,
\begin{align}
 \sup_{0\le t\le T}\max\{N^{-1}I_N(F_t^N),I_1(f_t)\}
 &\le I_1(f_0),\label{inputsEq}\\
 \int_0^T\big[\ca D_{ij}(F_t^N)+\ca D_{12}(f_t\otimes f_t)\big]\,\ud t
 &\le C I_1(f_0).\label{eq:L12-angular-sobolev}
\end{align}
Here $C$ depends only on the collision kernel.
\end{lem}
The inequality \eqref{inputsEq} is a direct corollary of Fisher information decay, which can be found in \cite{FMsoft,Tabary26}.

    The inequality \eqref{eq:L12-angular-sobolev}
follows directly from
\cite[Propositions~2.6, 4.11 and 4.12,
inequalities~(75) and~(77)]{Tabary26},
taking $s=\nu/2$ in his notation. Although \cite{Tabary26} is restricted to \((-3,-2]\), the case $(-2,0)$ is exactly the same.

\subsection{Uniform bounds and propagation of moments}
\begin{lem}\label{lem:bounds}
Under \eqref{eq:exponents}, \eqref{eq:kernel}, \eqref{ass:omega} and \eqref{eq:data},
for every $q>0$ and $i\ne l$,
\begin{align*}
 \sup_{t\ge0}\left(I_1(f_t)+\|f_t\|_3+
 \sup_{y\in\rd}\int |v-y|^{-2}f_t(\ud v)+M_q(f_t)\right)&\le C_q,\\
 \sup_{N\ge2}\sup_{t\ge0}\E[|V_t^i-V_t^l|^{-2}]&\le C .
\end{align*}
\end{lem}

\begin{proof}
By \cite[Lemma~4.4]{Tabary26} and the Hardy and Sobolev inequalities,
\[
 \E|V_t^i-V_t^l|^{-2}\le\frac{I_N(F_t^N)}N,\quad
 \sup_y\int\frac{f_t(\ud v)}{|v-y|^2}\le I_1(f_t),\quad
 \|f_t\|_3\le C I_1(f_t).
\]
These bounds are uniform by \eqref{inputsEq}.
For the moments, recall from the proof of Lemma~\ref{lem: L12N FNt}
that $F_t^{N:1}\rightharpoonup f_t$ for each $t\ge0$.  By lower semicontinuity,
\[
 M_q(f_t)\le\liminf_{N\to\infty}\E\big[\ip{V_t^1}^q\big]\le C_q
 \qquad(t\ge0).\qedhere
\]
\end{proof}

\subsection{Regularity  of the Boltzmann solution}
We first convert the angular bound of Lemma~\ref{lem: L12N FNt}
into an estimate in the velocity variable. The time interval in this
estimate can start at any $\tau\ge0$.

\begin{lem}\label{wt:cap}
For $d=1+\nu/2$, $0<b_*<d$ and any $k\ge0$, we have
\[
 \sup_{\tau\ge0}\int_\tau^{\tau+1}
 \|\ip{v}^k\sqrt{f_t}\|_{H^{b_*}(\rd)}^2
 \,\ud t\le C_{k,b_*}.
\]
\end{lem}

\begin{proof}

It suffices to consider $1/2<b_*<d$.
Fix $I=[\tau,\tau+1]$ and denote
\[
 u_t(v)=\ip{v}^k\sqrt{f_t(v)},\qquad
 U_t=u_t\otimes u_t,\qquad
 G_t=\sqrt{f_t\otimes f_t}.
\]

The proof relies on the lifting method developed in
\cite{GS25,IMBERT24}. More precisely, we first establish the
following uniform angular regularity estimate for $U_t=u_t\otimes u_t$,
\[
 \sup_{\tau\ge0}\int_\tau^{\tau+1}\int
 \|U_t\|_{H^{b_*}(\Sp^2_\ell)}^2
 \,\ud Z_{12}\,\ud t\le C_{k,b_*}.
\]
We then use the Fourier transform to transfer this angular
regularity to the velocity variable and show that, for a.e.\ $t\ge0$,
\[
 \|u_t\|_{H^{b_*}(\rd)}^2
 \le C_{k,b_*}\left(
 1+\int\|U_t\|_{H^{b_*}(\Sp^2_\ell)}^2\,\ud Z_{12}
 \right).
\]
Combining these two estimates yields the desired result.

{\bf Angular regularity}
Let $W=1+|v|^2+|v_*|^2$ and $\alpha=b_*/d$.
Since $W$ is invariant under collisions and
\[
 \|\ip{v}^k\ip{v_*}^k\|_{C^2(\Sp^2)}
 \le C_k W^{k+1},
\]
interpolation and Young's inequality give
\begin{align*}
 \|U_t\|_{H^{b_*}(\Sp^2)}^2
 &\le C_k W^{2k+2}\|G_t\|_{H^{b_*}(\Sp^2)}^2\\
 &\le C_k W^{2k+2}
 \|G_t\|_{H^d(\Sp^2)}^{2\alpha}
 \|G_t\|_{L^2(\Sp^2)}^{2(1-\alpha)}\\
 &\le C_k W^{-3}\|G_t\|_{H^d(\Sp^2)}^2
 +C_{k,b_*}W^M\|G_t\|_{L^2(\Sp^2)}^2,
\end{align*}
where $M=(2k+2+3\alpha)/(1-\alpha)$.
Since $W^{-3}\le C|v-v_*|^{\gamma-2}$, we deduce that
\begin{align*}
 \int\|U_t\|_{H^{b_*}(\Sp^2)}^2\,\ud Z_{12}
 &\le C_{k,b_*}\left[
 \ca D_{12}(f_t\otimes f_t)+M_{2M}(f_t)+1
 \right].
\end{align*}
Consequently, by \eqref{eq:L12-angular-sobolev}
and Lemma~\ref{lem:bounds},
\begin{equation}\label{wt:cap-angular}
 \int_\tau^{\tau+1}\int\|U_t\|_{H^{b_*}(\Sp^2)}^2
 \,\ud Z_{12}\,\ud t\le C_{k,b_*}.
\end{equation}

{\bf Fourier transform}

We omit the time variable and use the unitary Fourier transform.
Since $U=u\otimes u$, we have
\[
 \widehat U(\xi,\eta)=\widehat u(\xi)\widehat u(\eta).
\]
Writing $n=(\xi-\eta)/|\xi-\eta|$, we have
\[
 \ud\xi\,\ud\eta
 =\frac18|\xi-\eta|^2
   \,\ud|\xi-\eta|\,\ud(\xi+\eta)\,\ud n.
\]

Since $v\cdot\xi+v_*\cdot\eta
 =\frac12(v+v_*)\cdot(\xi+\eta)
  +\frac12(v-v_*)\cdot(\xi-\eta),$
the Fourier transform intertwines rotations of $v-v_*$
and $\xi-\eta$, and hence commutes with the corresponding
angular spectral projections. By Plancherel's identity,
\begin{equation}\label{wt:cap-fourier}
 \frac18\int_{\rd}\int_0^\infty
 \|\widehat U\|_{H^{b_*}(\Sp^2_n)}^2
 |\xi-\eta|^2\,\ud|\xi-\eta|\,\ud(\xi+\eta)
 =\int\|U\|_{H^{b_*}(\Sp^2_\ell)}^2\,\ud Z_{12}.
\end{equation}

On the other hand, by Lemma~\ref{lem:bounds}
and Sobolev's inequality,
\[
 1=\|\sqrt f\|_2
 \le\|\sqrt f\|_1^{2/5}\|\sqrt f\|_6^{3/5}
 \le C\|\sqrt f\|_1^{2/5}.
\]
Moreover, by Cauchy--Schwarz,
\begin{align*}
 \|u\|_2^2
 &=M_{2k}(f)\le C_k,\\
 \int_{\rd}\ip{v}u(v)\,\ud v
 &\le\left(\int_{\rd}\ip{v}^{-4}\,\ud v\right)^{1/2}
      M_{2k+6}(f)^{1/2}
 \le C_k.
\end{align*}
Consequently,
\begin{align*}
 \widehat u(0)
 &=(2\pi)^{-3/2}\int_{\rd}\ip{v}^k\sqrt{f(v)}\,\ud v
 \ge c>0,\\
 |\widehat u(\eta)-\widehat u(0)|
 &\le C\int_{\rd}|e^{-iv\cdot\eta}-1|u(v)\,\ud v\\
 &\le C|\eta|\int_{\rd}|v|u(v)\,\ud v
 \le C_k|\eta|.
\end{align*}
We may therefore choose $A>0$, independent of $t$, such that
\begin{equation}\label{wt:cap-mass}
 \int_{|\eta|\le A}|\widehat u(\eta)|^2\,\ud\eta
 \ge c_k>0.
\end{equation}
Indeed, choosing \(A=c/(2C_k)\), for every \(|\eta|\le A\),
\[
|\widehat u(\eta)|
\ge \widehat u(0)-|\widehat u(\eta)-\widehat u(0)|
\ge c-C_kA=\frac c2.
\]
{\bf Velocity regularity}
For every $J\ge1$, by \eqref{wt:cap-mass} and $|\xi|\wedge J\le|\xi-\eta|\wedge J+|\eta|,$
we obtain
\begin{equation}\label{wt:cap-XJ}
\begin{aligned}
 &c_k\int_{\rd}(|\xi|\wedge J)^{2b_*}
                  |\widehat u(\xi)|^2\,\ud\xi\\
 &\quad\le\iint_{|\eta|\le A}
       (|\xi|\wedge J)^{2b_*}
       |\widehat u(\xi)|^2|\widehat u(\eta)|^2
       \,\ud\xi\,\ud\eta\\
 &\quad\le C_k+C\iint_{|\eta|\le A}
       (|\xi-\eta|\wedge J)^{2b_*}
       |\widehat U(\xi,\eta)|^2\,\ud\xi\,\ud\eta.
\end{aligned}
\end{equation}

For fixed $\xi+\eta$ and $|\xi-\eta|>0$, the condition
$|\eta|\le A$ is equivalent to
\[
 |\xi+\eta-|\xi-\eta|n|\le2A.
\]
It defines a spherical cap whose surface measure satisfies
\[
 \int_{\Sp^2}\indiq_{\{|\eta|\le A\}}\,\ud n
 \le C\min\left\{1,\frac{A^2}{|\xi-\eta|^2}\right\}.
\]
Since $0<b_*<1+\nu/2<2$, by H\"older's inequality,
the Sobolev embedding
\[
 H^{b_*/2}(\Sp^2)\hookrightarrow L^{4/(2-b_*)}(\Sp^2)
\]
and interpolation, we deduce that
\begin{align*}
 \int_{\Sp^2}\indiq_{\{|\eta|\le A\}}
          |\widehat U|^2\,\ud n
 &\le\left(\int_{\Sp^2}
       \indiq_{\{|\eta|\le A\}}\,\ud n\right)^{b_*/2}
       \|\widehat U\|_{L^{4/(2-b_*)}(\Sp^2_n)}^2\\
 &\le\frac{C_{A,b_*}}{|\xi-\eta|^{b_*}}
       \|\widehat U\|_{H^{b_*/2}(\Sp^2_n)}^2\\
 &\le\frac{C_{A,b_*}}{|\xi-\eta|^{b_*}}
       \|\widehat U\|_{L^2(\Sp^2_n)}
       \|\widehat U\|_{H^{b_*}(\Sp^2_n)}.
\end{align*}
Consequently, for every $\varepsilon>0$, by Young's inequality,
\begin{align*}
 &(|\xi-\eta|\wedge J)^{2b_*}
   \int_{\Sp^2}\indiq_{\{|\eta|\le A\}}
                  |\widehat U|^2\,\ud n\\
 &\quad\le C_{A,b_*}(|\xi-\eta|\wedge J)^{b_*}
       \|\widehat U\|_{L^2(\Sp^2_n)}
       \|\widehat U\|_{H^{b_*}(\Sp^2_n)}\\
 &\quad\le\varepsilon(|\xi-\eta|\wedge J)^{2b_*}
       \|\widehat U\|_{L^2(\Sp^2_n)}^2
       +C_{A,b_*,\varepsilon}
       \|\widehat U\|_{H^{b_*}(\Sp^2_n)}^2.
\end{align*}
Integrating against
$\frac18|\xi-\eta|^2\,\ud|\xi-\eta|\,\ud(\xi+\eta)$
and using \eqref{wt:cap-fourier}, we obtain
\begin{align*}
 &\iint_{|\eta|\le A}(|\xi-\eta|\wedge J)^{2b_*}
                 |\widehat U(\xi,\eta)|^2\,\ud\xi\,\ud\eta\\
 &\quad\le\varepsilon\iint_{\rd\times\rd}
       (|\xi-\eta|\wedge J)^{2b_*}
       |\widehat U(\xi,\eta)|^2\,\ud\xi\,\ud\eta\\
 &\qquad+C_{A,b_*,\varepsilon}
       \int\|U\|_{H^{b_*}(\Sp^2_\ell)}^2\,\ud Z_{12}.
\end{align*}

Moreover, since $|\xi-\eta|\wedge J
 \le(|\xi|\wedge J)+(|\eta|\wedge J),$ by symmetry and Plancherel's identity,
\begin{align*}
 &\iint_{\rd\times\rd}(|\xi-\eta|\wedge J)^{2b_*}
       |\widehat U(\xi,\eta)|^2\,\ud\xi\,\ud\eta\\
 &\quad\le C\iint_{\rd\times\rd}
       (|\xi|\wedge J)^{2b_*}
       |\widehat u(\xi)|^2|\widehat u(\eta)|^2
       \,\ud\xi\,\ud\eta\\
 &\quad=C\|u\|_2^2\int_{\rd}
       (|\xi|\wedge J)^{2b_*}|\widehat u(\xi)|^2\,\ud\xi\\
 &\quad\le C_k\int_{\rd}
       (|\xi|\wedge J)^{2b_*}|\widehat u(\xi)|^2\,\ud\xi.
\end{align*}
Substituting the last two estimates into \eqref{wt:cap-XJ}
yields
\begin{align*}
 &(c_k-C_k\varepsilon)\int_{\rd}
       (|\xi|\wedge J)^{2b_*}|\widehat u(\xi)|^2\,\ud\xi\le C_k+C_{k,b_*,\varepsilon}
       \int\|U\|_{H^{b_*}(\Sp^2_\ell)}^2\,\ud Z_{12}.
\end{align*}
Choosing $\varepsilon>0$ sufficiently small and letting
$J\uparrow\infty$ by monotone convergence, we conclude that
\[
 \|u_t\|_{H^{b_*}(\rd)}^2
 \le C_{k,b_*}\left(
  1+\int\|U_t\|_{H^{b_*}(\Sp^2_\ell)}^2\,\ud Z_{12}
 \right).
\]
Integrating over $I=[\tau,\tau+1]$ and applying
\eqref{wt:cap-angular}, we finally obtain
\[
 \sup_{\tau\ge0}\int_\tau^{\tau+1}
 \|\ip{v}^k\sqrt{f_t}\|_{H^{b_*}(\rd)}^2\,\ud t
 \le C_{k,b_*}.
\]
This completes the proof.
\end{proof}

\section{The weighted comparison}\label{sec:weighted}

Assume \eqref{eq:exponents}, \eqref{eq:kernel}, \eqref{ass:omega}
and \eqref{eq:data} throughout the remaining sections.

We first establish the regularity estimates needed in
the comparison. We then apply It\^o's formula to a smooth approximation
of the positive part. The resulting terms are estimated here and in
Section~\ref{comm}. The constants in these estimates are
independent of $N,T,\varepsilon,\delta$.
\subsection{Angular estimates and particle moments}

\begin{lem}[Angular estimate]\label{lem:angular-product}
Under \eqref{eq:kernel} and \eqref{ass:omega}, let $F\ge0$
with $g=\sqrt F\in H^{1+\nu/2}(\Sp^2)$. Then
\begin{equation}\label{wt:product}
 \begin{aligned}
 \cB F&=2g\cB g+\ca R_\nu(g),\\
 \ca R_\nu(g)(\ell)
 &=\int_{\Sp^2}(g(\sigma)-g(\ell))^2
             b(\ell\cdot\sigma)\,\ud\sigma .
 \end{aligned}
\end{equation}
Moreover,
\begin{equation}\label{wt:absB}
 \|\cB F\|_1
 \le4\|g\|_2\|\cB g\|_2
 \le C\|g\|_2\|g\|_{\dot H^{1+\nu/2}(\Sp^2)}.
\end{equation}
\end{lem}

\begin{proof}
For smooth $g$, \eqref{wt:product} follows directly from
the carr\'e du champ identity in
\cite[Section~4.1, (4.2)]{IMBERT24}.
Since $\cB1=0$ and $\cB$ is self-adjoint,
\[
 \|\ca R_\nu(g)\|_1
 =-2\int_{\Sp^2}g\cB g\,\ud\ell
 \le2\|g\|_2\|\cB g\|_2.
\]
By \eqref{eq:angular-generator}, \eqref{eq:omega-symbol}
and Parseval's identity,
\[
 \|\cB g\|_2
 \asymp\|g\|_{\dot H^\nu(\Sp^2)}
 \le C\|g\|_{\dot H^{1+\nu/2}(\Sp^2)}.
\]
To see this, for $q\in H^{1+\nu/2}(\Sp^2)$
the spectral expansion and \eqref{eq:omega-symbol} give $\|\cB q\|_2\le C\|q\|_{\dot H^{1+\nu/2}}$.
Indeed, let $\lambda_l=l(l+1)$, $l\ge0$, be the eigenvalues
of $-\Delta_{\Sp^2}$ and denote by $q_{l,m}$ the spherical
harmonic coefficients of $q$. Since $\Psi(0)=0$ and
$\lambda_l\ge2$ for $l\ge1$, it follows from
\eqref{eq:angular-generator}, \eqref{eq:omega-symbol} and
Parseval's identity that
\[
 \|\cB q\|_2^2
 =\sum_{l\ge1}\sum_{m=-l}^l
   \Psi(\lambda_l)^2|q_{l,m}|^2
 \asymp\|q\|_{\dot H^\nu(\Sp^2)}^2
 \le C\|q\|_{\dot H^{1+\nu/2}(\Sp^2)}^2,
\]
where we used $\nu<1+\nu/2$.

Combining these estimates gives \eqref{wt:absB}. Finally, by Cauchy--Schwarz,
\[
 \|\ca R_\nu(g)-\ca R_\nu(h)\|_1
 \le\|\ca R_\nu(g-h)\|_1^{1/2}
     \|\ca R_\nu(g+h)\|_1^{1/2}.
\]
\end{proof}

\subsection{A weighted estimate for the collision operator}

For $0<\theta<\pi/2$, define $\tQ_\theta$ by
\[
 \int_{\rd}\phi(v)\tQ_\theta(f,g)(v)\,\ud v
 =\iint_{\R^6}f(v)g(v_*)|v-v_*|^\gamma
   \int_0^{2\pi}[\phi(v')-\phi(v)]\,\ud\varphi\,\ud v_*\,\ud v .
\]
With the folded angular density from \eqref{eq:fold}, let
\[
 \tQ(f,g)=\int_0^{\pi/2}\tQ_\theta(f,g)\widetilde\beta(\theta)\,\ud\theta,
 \qquad
 \widetilde\beta(\theta)=\beta(\theta)+\beta(\pi-\theta)
 \le C\theta^{-1-\nu}.
\]
Since $\sigma\mapsto-\sigma$ interchanges $v'$ and $v_*'$, symmetry
in $v,v_*$ gives $\tQ(f,f)=Q(f,f)$ whenever the integrals converge.

We fix
\[
 \nu<a<\min\{1+\nu/2,\nu+1/2,1/2-\gamma\},\qquad
 p=\begin{cases}
     \infty,&\nu>1,\\
     3,&\nu\le1.
   \end{cases}
\]
Since $\gamma=1-2\nu$ and $1/2<\nu<2$, we have $-1<\gamma+a<1/2,\qquad p>\frac{3}{3+\gamma}.$

For any measurable function $f$ on $\rd$, we denote
\[
 \widetilde M_f
 =1+\|\ip{v}^4f\|_{H^a}
   +\|\ip{v}^2f\|_1+\|\ip{v}^2f\|_p .
\]

\begin{lem}\label{lem:weighted-regularity}
There exists a constant $C=C(B,f_0,a)$ such that
for all $T\ge0$,
\begin{equation}\label{wt:coef}
 \sup_{\tau\ge0}\int_\tau^{\tau+1}
 \widetilde M_{f_t}\,\ud t\le C,\qquad
 \int_0^T(1+\widetilde M_{f_t})\,\ud t
 \le C(1+T).
\end{equation}
In particular, if $-3<\gamma<-1$, then
\[
 \int_0^T\|f_t\|_\infty\,\ud t\le C(1+T).
\]
\end{lem}

\begin{proof}
Since $a<\min\{1+\nu/2,\nu+1/2\}$, we may choose
\[
 \max\{1,a,3/4+a/2\}<b_*<1+\nu/2,
\]
with $b_*>3/2$ if $\nu>1$. By the Sobolev embedding theorem,
\[
 H^{b_*}(\rd)\hookrightarrow
 \begin{cases}
 L^\infty(\rd),&\nu>1,\quad b_*>3/2,\\
 L^6(\rd),&\nu\le1,\quad b_*>1.
 \end{cases}
\] In particular,
\[
 b_*>a,\qquad 2b_*-a>3/2,\qquad
 H^{b_*}(\rd)\subset L^{2p}(\rd).
\]

Since $b_*>a$ and $2b_*-a>3/2$, by the Sobolev
multiplication theorem \cite[Theorem~5.1]{BehzadanHolst21},
\[
 \|\ip{v}^4f_t\|_{H^a}
 =\|(\ip{v}^2\sqrt{f_t})^2\|_{H^a}
 \le C\|\ip{v}^2\sqrt{f_t}\|_{H^{b_*}}^2.
\]

Consequently, 
\begin{align*}
 \|\ip{v}^2f_t\|_1&=4, \textit{and }
 \|\ip{v}^2f_t\|_p
 =\|\ip{v}\sqrt{f_t}\|_{2p}^2
 \le\|\ip{v}^2\sqrt{f_t}\|_{2p}^2
 \le C\|\ip{v}^2\sqrt{f_t}\|_{H^{b_*}}^2.
\end{align*}
Applying Lemma~\ref{wt:cap} with $k=2$, we obtain
\begin{align*}
 \sup_{\tau\ge0}\int_\tau^{\tau+1}
 \widetilde M_{f_t}\,\ud t
 &\le C+C\sup_{\tau\ge0}\int_\tau^{\tau+1}
 \|\ip{v}^2\sqrt{f_t}\|_{H^{b_*}}^2\,\ud t\le C.
\end{align*}
It follows that
\[
 \int_0^T(1+\widetilde M_{f_t})\,\ud t
 \le\sum_{j=0}^{\lfloor T\rfloor}
 \int_j^{j+1}(1+\widetilde M_{f_t})\,\ud t
 \le C(1+T).
\]
Finally, if $\gamma<-1$, then $\nu>1$ and $p=\infty$.
Hence
\[
 \int_0^T\|f_t\|_\infty\,\ud t
 \le\int_0^T\widetilde M_{f_t}\,\ud t
 \le C(1+T).\qedhere
\]
\end{proof}

\begin{lem}\label{lem:weighted-response}
Let $\widetilde M_f<\infty$ and let $g\in L^1_2$ be signed. Then
\begin{align*}
 \|\tQ_\theta(f,g)\|_{L^1_2}
 &\le C(\theta^2+\theta^a)\widetilde M_f\|g\|_{L^1_2},\\
 \|\tQ(f,g)\|_{L^1_2}
 &\le\int_0^{\pi/2}\|\tQ_\theta(f,g)\|_{L^1_2}
                         \widetilde\beta(\theta)\,\ud\theta
 \le C\widetilde M_f\|g\|_{L^1_2}.
\end{align*}
\end{lem}
\begin{proof}
For $p>3/(3+\gamma)$, H\"older's inequality on $|v-v_*|<1$ and
$|v-v_*|^\gamma\le1$ on $|v-v_*|\ge1$ give
\[
 \sup_{v_*\in\rd}\int_{\rd}\ip{v}^2|v-v_*|^\gamma|f(v)|\,\ud v
 \le C\|\ip{v}^2f\|_p+\|\ip{v}^2f\|_1
 \le C\widetilde M_f .
\]
As $\ip{v'}^2+\ip{v}^2\le C\ip{v}^2\ip{v_*}^2$, the weak formula
for $\tQ_\theta$ holds for measurable $\phi$ with $|\phi(v)|\le\ip{v}^2$.
The second inequality follows from the first since  $\int_0^{\pi/2}(\theta^2+\theta^a)
\widetilde\beta(\theta)\,\mathrm d\theta<\infty.$

{\bf Case 1: $\theta\ip{v_*}>1$}

By \eqref{num}, $|v'-v|\le\theta|v-v_*|/2$, whence
\[
 \ip{v'}^2+\ip{v}^2
 \le C(\ip{v}^2+\theta^2\ip{v_*}^2)
 \le C\theta^2\ip{v}^2\ip{v_*}^2 .
\]
Estimating the gain and loss separately yields
\begin{align*}
 &\|\tQ_\theta(f,g\indiq_{\{\theta\ip{\cdot}>1\}})\|_{L^1_2}\\
 &\quad\le\int_{\theta\ip{v_*}>1}|g(v_*)|\int_{\rd}|v-v_*|^\gamma|f(v)|
    \int_0^{2\pi}(\ip{v'}^2+\ip{v}^2)\,\ud\varphi\,\ud v\,\ud v_*\\
 &\quad\le C\theta^2\int_{\rd}\ip{v_*}^2|g(v_*)|
             \int_{\rd}\ip{v}^2|v-v_*|^\gamma|f(v)|\,\ud v\,\ud v_*\\
 &\quad\le C\theta^2\widetilde M_f\|g\|_{L^1_2}.
\end{align*}

{\bf Change of variables}

For incoming velocity $x$ and outgoing velocity $v$, \eqref{Bol1} gives
\[
 x=v_*+|x-v_*|\ell,\qquad
 v=v_*+|x-v_*|\cos(\theta/2)n,\qquad
 n=\frac{\ell+\sigma}{|\ell+\sigma|}.
\]
The measure on $(\ell,n)$ induced by $\ud\ell\,\ud\varphi$ is invariant
under interchange of the two directions, since it is rotation invariant
and $\ell\cdot n=\cos(\theta/2)$. Thus in polar coordinates about $v_*$
the radial substitution $|x-v_*|=|v-v_*|/\cos(\theta/2)$ gives
\[
 |x-v_*|^{2+\gamma}\,\ud|x-v_*|
 =\frac{|v-v_*|^{2+\gamma}\,\ud|v-v_*|}{\cos^{3+\gamma}(\theta/2)},
 \qquad x=v+\tan(\theta/2)\Gamma(v-v_*,\varphi).
\]
Here $\varphi$ is the azimuth about $n$. As in \cite[Cancellation Lemma]{MR1765272}, we can rewrite
\begin{align*}
     \tQ_\theta(f,g)(v)=2\pi\int_{\rd}|v-v_*|^\gamma g(v_*)
 \left[\frac{\operatorname{av}_\varphi f(v+h)}{\cos^{3+\gamma}(\theta/2)}
                  -f(v)\right]\ud v_*\\
                  = 2\pi\int_{\rd}|v-v_*|^\gamma g(v_*)
 \left[\frac{\operatorname{av}_\varphi [f(v+h)-f(v)]}{\cos^{3+\gamma}(\theta/2)}
                  +(\frac{1}{\cos^{3+\gamma}(\theta/2)}-1)f(v)\right]\ud v_*,
\end{align*}

where $h=\tan(\theta/2)\Gamma(v-v_*,\varphi)$.

{\bf Case 2: $\theta\ip{v_*}\le1$}

Fix $v_*$ and put $D_\theta f(v)=\operatorname{av}_\varphi[f(v+h)-f(v)]$.
Since $0\le\cos^{-3-\gamma}(\theta/2)-1\le C\theta^2$,
\begin{align*}
 &\|\tQ_\theta(f,g\indiq_{\{\theta\ip{\cdot}\le1\}})\|_{L^1_2}\\
 &\quad\le C\theta^2\widetilde M_f\|g\|_{L^1_2}
 +C\int_{\theta\ip{v_*}\le1}|g(v_*)|\int_{\rd}
   \ip{v}^2|v-v_*|^\gamma|D_\theta f(v)|\,\ud v\,\ud v_* .
\end{align*}
Here $\theta\le1$, so for $0\le\tau\le1$,
\[
 |h|\le\theta\tan(1/2)(|v|+|v_*|)\le\tan(1/2)(|v|+1),
 \qquad \ip{v}\le C\ip{v+\tau h}.
\]
Since $h\perp(v-v_*)$,
\[
 |v+\tau h-v_*|^2=(1+\tau^2\tan^2(\theta/2))|v-v_*|^2 .
\]
Rotation invariance of the azimuthal average and polar integration
about $v_*$ therefore give, for every nonnegative measurable $F$,
\[
 \int_{\rd}\operatorname{av}_\varphi F(v+\tau h)\,\ud v
 =(1+\tau^2\tan^2(\theta/2))^{-3/2}\int_{\rd} F(v)\,\ud v .
\]
By $\langle v\rangle\le C\langle v+h\rangle$ on the region $\theta\ip{v_*}\le1$, we have
 $\|\ip{v}^4D_\theta f\|_2\le C\|\ip{v}^4f\|_2$.
For smooth $f$, $\operatorname{av}_\varphi h=0$ gives
\[
 D_\theta f(v)=\int_0^1(1-\tau)\operatorname{av}_\varphi
       [h^\top D^2 f(v+\tau h)h]\,\ud\tau .
\]
Using $|h|\le C\theta|v-v_*|$ and the same change of variables, we get
\[
 \big\|\ip{v}^4|v-v_*|^{-2}D_\theta f\big\|_2
 \le C\theta^2\|\ip{v}^4D^2f\|_2
 \le C\theta^2\|\ip{v}^4f\|_{H^2}.
\]
By complex interpolation
\cite[Theorem~5.5.3 and Corollary~5.5.4]{BerghLofstrom},
using
\[
 [L^2,H^2]_{a/2}=H^a,\qquad
 [L^2,L^2(|v-v_*|^{-4}\,\ud v)]_{a/2}
 =L^2(|v-v_*|^{-2a}\,\ud v),
\]
we obtain
\[
 \|\ip{v}^4|v-v_*|^{-a}D_\theta f\|_2
 \le C\theta^a\|\ip{v}^4f\|_{H^a}.
\]

Since $-1<\gamma+a<1/2$ and $|v-v_*|\le2\ip{v}\ip{v_*}$,
\begin{align*}
 \int_{\rd}\ip{v}^{-4}|v-v_*|^{2(\gamma+a)}\,\ud v
 &\le\int_{|z|<1}|z|^{2(\gamma+a)}\,\ud z
 + C\ip{v_*}^{2(\gamma+a)_+}
    \int_{\rd}\ip{v}^{-4+2(\gamma+a)_+}\,\ud v\\
 &\le C\ip{v_*}^{2(\gamma+a)_+}.
\end{align*}
It follows by Cauchy--Schwarz that
\begin{align*}
 \int_{\rd}\ip{v}^2 |v-v_*|^\gamma |D_\theta f(v)|\,\ud v
 &\le\big\|\ip{v}^{-2}|v-v_*|^{\gamma+a}\big\|_2
       \big\|\ip{v}^4|v-v_*|^{-a}D_\theta f\big\|_2\\
 &\le C\theta^a\ip{v_*}^{(\gamma+a)_+}\|\ip{v}^4 f\|_{H^a}.
\end{align*}
Integrating against $|g(v_*)|\,\ud v_*$ and using
$\ip{v_*}^{(\gamma+a)_+}\le\ip{v_*}^2$ proves the first assertion.

 Since $\nu<a<2$,
\[
 \int_0^{\pi/2}\|\tQ_\theta(f,g)\|_{L^1_2}\widetilde\beta(\theta)\,\ud\theta
 \le C\widetilde M_f\|g\|_{L^1_2}
       \int_0^{\pi/2}(\theta^{1-\nu}+\theta^{a-1-\nu})\,\ud\theta
 \le C\widetilde M_f\|g\|_{L^1_2}.
\]
We finish the proof.
\end{proof}

By \eqref{eq: inv3}, \eqref{wt:coef} and Lemma~\ref{lem:weighted-response},
\[
 \int_0^T\|Q(f_t,f_t)\|_{L^1_2}\,\ud t
 \le C\int_0^T\widetilde M_{f_t}\|f_t\|_{L^1_2}\,\ud t
 \le C(1+T).
\]

\subsection{Approximation of the empirical measure}
For $N\ge2$ and $\varepsilon>0$, we define
\begin{equation}\label{nota:psi}
 \psi_\varepsilon(v)=(2\pi\varepsilon)^{-3/2}e^{-|v|^2/(2\varepsilon)},\qquad
 \mu^\varepsilon_{\bv}(v)=(\mu_{\bv}*\psi_\varepsilon)(v)
 =\frac1N\sum_{i=1}^N\psi_\varepsilon(v-v_i).
\end{equation}
Here $\varepsilon$ is the variance in each coordinate. In this part, we will estimate $\|f_t-\mu^\varepsilon_{\bV_t}\|_{L^1_2}.$

Fix $0<\varepsilon,\delta\le1$. Define
\[
 A_\delta(x)=\int_0^1 6u(1-u)(x-\delta u)_+\,\ud u,\qquad
 \delta(v)=\delta\ip{v}^{-6}.
\]
Then $A_\delta\in C^2(\R)$ and
\begin{align*}
 0\le x_+-A_\delta(x)&\le\delta\int_0^1 6u^2(1-u)\,\ud u=\delta/2,\\
 A'_\delta(x)&=\int_0^1 6u(1-u)\indiq_{\{x>\delta u\}}\,\ud u
 \le\indiq_{\{x>0\}},\\
 0\le A''_\delta(x)&=\frac{6x(\delta-x)}{\delta^3}
              \indiq_{\{0<x<\delta\}}\le\frac{3}{2\delta}.
\end{align*}
We denote
\begin{align*}
 \Phi_t(v,\bv)=A'_{\delta(v)}(f_t(v)-\mu^\varepsilon_{\bv}(v)),\ 
 Z_t^N=\cL_N\mu^\varepsilon_{\bV_t}
        -Q(\mu^\varepsilon_{\bV_t},\mu^\varepsilon_{\bV_t}).
\end{align*}
By \eqref{nota:psi}, conservation of energy and \eqref{eq: inv3},
\[
 \int_{\rd}\ip{v}^2\mu^\varepsilon_{\bV_t}(v)\,\ud v
 =1+\frac1N\sum_{i=1}^N |V_0^i|^2+3\varepsilon,\qquad
 \E\big[\|\mu^\varepsilon_{\bV_t}\|_{L^1_2}\big]=4+3\varepsilon .
\]
Since $|x|=2x_+-x$ and $\int_{\rd}\ip{v}^2\delta(v)\,\ud v
=\delta\int_{\rd}\ip{v}^{-4}\,\ud v$, we obtain
\begin{equation}\label{wt:positive}
 \begin{aligned}
 &\E\big[\|f_t-\mu^\varepsilon_{\bV_t}\|_{L^1_2}\big]-3\varepsilon\\
 &\quad=2\E\Big[\int_{\rd}\ip{v}^2(f_t(v)-\mu^\varepsilon_{\bV_t}(v))_+\,\ud v\Big]\\
 &\quad\le2\E\Big[\int_{\rd}\ip{v}^2
       A_{\delta(v)}(f_t(v)-\mu^\varepsilon_{\bV_t}(v))\,\ud v\Big]+C\delta .
 \end{aligned}
\end{equation}

\begin{lem}[It\^o's formula for the regularized positive part]\label{lem:positive-ito}
For every $t\ge0$, we have the following decomposition
\begin{align}
 &\E\Big[\int_{\rd}\ip{v}^2
 A_{\delta(v)}(f_t(v)-\mu^\varepsilon_{\bV_t}(v))\,\ud v\Big]-\E\Big[\int_{\rd}\ip{v}^2
 A_{\delta(v)}(f_0(v)-\mu^\varepsilon_{\bV_0}(v))\,\ud v\Big]
 \nonumber\\
 &\quad=\int_0^t\E\int_{\rd}\ip{v}^2\Phi_s(v,\bV_s)
  \big[Q(f_s,f_s)(v)-Q(\mu^\varepsilon_{\bV_s},\mu^\varepsilon_{\bV_s})(v)\big]
       \,\ud v\,\ud s \nonumber\\
 &\qquad-\int_0^t\E\int_{\rd}\ip{v}^2\Phi_s(v,\bV_s)Z_s^N(v)
                          \,\ud v\,\ud s+\E[J_t].\label{ineq: ito Adelta}
\end{align}
The sum $J_t$ of the jump remainders satisfies
\begin{equation}\label{ineq: Jt}
 0\le \E[J_t]\le\frac{Ct}{N\delta\varepsilon^{(3+\nu)/2}} .
\end{equation}
\end{lem}

\begin{proof}
\firststep{Quadratic variation}
Applying It\^o's formula to $\bv\mapsto\mu^\varepsilon_{\bv}(v)$ in
\eqref{mainsde} gives the purely discontinuous martingale
\[
 M_t(v)=\mu^\varepsilon_{\bV_t}(v)-\mu^\varepsilon_{\bV_0}(v)
         -\int_0^t\cL_N\mu^\varepsilon_{\bV_s}(v)\,\ud s .
\]
At a mark $(s,z,\varphi)$ of $O_{ij}$, $i<j$, we simply write
$\bv=\bV_{s-}$ and $c_{ij}=c(v_i,v_j,z,\varphi)$. By \eqref{mainsde},
\begin{align*}
 \Delta M_s(v)=\frac1N\big[&
 \psi_\varepsilon(v-v_i-c_{ij})-\psi_\varepsilon(v-v_i)\\
 &+\psi_\varepsilon(v-v_j+c_{ij})-\psi_\varepsilon(v-v_j)\big].
\end{align*}
For $l=0,1$, Gaussian scaling gives for any $x\in \R^3,$
\[
 \int_{\rd}\ip{v}^8|D^l\psi_\varepsilon(v-x)|^2\,\ud v
 =\varepsilon^{-3/2-l}\int_{\rd}
       \ip{x+\sqrt\varepsilon y}^8|D^l\psi_1(y)|^2\,\ud y
 \le C\varepsilon^{-3/2-l}\ip{x}^8 .
\]
On both segments joining the pre- and post-collisional velocities,
$|x|^2\le |v_i|^2+|v_j|^2$ by convexity and conservation of energy.
Applying the bound with $l=0$ to each translate and with $l=1$ to
the integral of its derivative along the segment yields
\[
 \int_{\rd}\ip{v}^8|\Delta M_s(v)|^2\,\ud v
 \le\frac{C(1+|v_i|^2+|v_j|^2)^4}{N^2\varepsilon^{3/2}}
           \min\left\{1,\frac{|c_{ij}|^2}{\varepsilon}\right\}.
\]
By \eqref{atc}, \eqref{num} and \eqref{cond: ineq: beta},
\begin{align*}
 &\int_0^\infty\!\int_0^{2\pi}
   \min\left\{1,\frac{|c_{ij}|^2}{\varepsilon}\right\}\,\ud\varphi\,\ud z\\
 &\quad=2\pi |v_i-v_j|^\gamma\int_0^\pi
   \min\left\{1,\frac{|v_i-v_j|^2\sin^2(\theta/2)}{\varepsilon}\right\}
    \beta(\theta)\,\ud\theta\\
 &\quad\le C|v_i-v_j|^{\gamma+\nu}\varepsilon^{-\nu/2}
             \int_0^\infty\min\{1,x^2\}x^{-1-\nu}\,\ud x
 \le C|v_i-v_j|^{\gamma+\nu}\varepsilon^{-\nu/2}.
\end{align*}
Since $[M(v)]_t=\sum_{0<s\le t}|\Delta M_s(v)|^2$, the compensator
in \eqref{mea: oij} and \eqref{wt:wmom} give
\begin{align*}
 &\E\int_{\rd}\ip{v}^8\sum_{0<s\le t}|\Delta M_s(v)|^2\,\ud v\\
 &\quad\le\frac{C}{N^3\varepsilon^{(3+\nu)/2}}\sum_{i<j}\int_0^t
 \E\big[(1+|V_s^i|^2+|V_s^j|^2)^4|V_s^i-V_s^j|^{\gamma+\nu}\big]\,\ud s\\
 &\quad\le\frac{Ct}{N\varepsilon^{(3+\nu)/2}} .
\end{align*}

\step{It\^o's formula}
For almost every $v$, the integral representation of $f_t(v)$ gives
\[
 \ud(f_t-\mu^\varepsilon_{\bV_t})
 =\big[Q(f_t,f_t)-Q(\mu^\varepsilon_{\bV_t},\mu^\varepsilon_{\bV_t})
                -Z_t^N\big]\ud t-\ud M_t .
\]
Since $0\le\Phi_s\le1$, the quadratic variation estimate implies
\[
 \E\int_0^T|\Phi_s(v,\bV_{s-})|^2\,\ud[M(v)]_s
 \le\E\sum_{0<s\le T}|\Delta M_s(v)|^2<\infty
 \quad\text{for a.e. }v.
\]
The stochastic integral with integrand $\Phi_s(v,\bV_{s-})$ against
$M_s(v)$ therefore has mean zero. Applying It\^o's formula to
$A_{\delta(v)}(f_t(v)-\mu^\varepsilon_{\bV_t}(v))$ gives the remainder
\begin{align*}
 J_t={}&\sum_{0<s\le t}\int_{\rd}\ip{v}^2|\Delta M_s(v)|^2\\
 &\quad\times\int_0^1(1-\lambda)
 A''_{\delta(v)}\big(f_s(v)-\mu^\varepsilon_{\bV_{s-}}(v)
                      -\lambda\Delta M_s(v)\big)\,\ud\lambda\,\ud v .
\end{align*}
By  the bound on $A''_{\delta(v)}$,
\[
 0\le\E[J_t]\le\frac{3}{4\delta}\E\int_{\rd}\ip{v}^8
    \sum_{0<s\le t}|\Delta M_s(v)|^2\,\ud v
 \le\frac{Ct}{N\delta\varepsilon^{(3+\nu)/2}} .
\]
Taking expectations in It\^o's formula at fixed $v$ and integrating
against $\ip{v}^2\,\ud v$ now gives \eqref{ineq: ito Adelta}.
\end{proof}

\begin{lem}[Weighted estimate of the collision term]\label{lem:positive-drift}
For almost every $t\ge0$ and every $g\ge0$ with $\widetilde M_g<\infty$,
\begin{align*}
 &\int_{\rd}\ip{v}^2 A'_{\delta(v)}(f_t(v)-g(v))
     [Q(f_t,f_t)-Q(g,g)](v)\,\ud v\\
 &\quad\le C(1+\widetilde M_{f_t})\|f_t-g\|_{L^1_2}
                    +C\delta\|g\|_{L^1_2}.
\end{align*}
In particular,
\begin{align}
 &\E\int_{\rd}\ip{v}^2\Phi_t(v,\bV_t)
 \big[Q(f_t,f_t)(v)-Q(\mu^\varepsilon_{\bV_t},\mu^\varepsilon_{\bV_t})(v)\big]\,\ud v
 \nonumber\\
 &\qquad\le C(1+\widetilde M_{f_t})
 \E\big[\|f_t-\mu^\varepsilon_{\bV_t}\|_{L^1_2}\big]+C\delta .\label{wt:drift}
\end{align}
\end{lem}

\begin{proof}
Fix $t$ such that $\widetilde M_{f_t}<\infty$ and write $f=f_t$.
By symmetry and bilinearity, we can first decompose
\begin{align*}
 Q(f,f)-Q(g,g)&=\tQ(f,f-g)+\tQ(f-g,g).
\end{align*}
For the first term, by Lemma ~\ref{lem:weighted-response}, we immediately have $\|\tQ(f,f-g)\|_{L^1_2}\le C\widetilde M_f\|f-g\|_{L^1_2}.$ 

We next estimate the second term $\tQ(f-g,g)$. For $0\le u\le1$, we define \(k(v)=f(v)-g(v)-u\delta(v)\)
. Since
$k(v)\indiq_{\{k(v')>0\}}\le k(v)\indiq_{\{k(v)>0\}}$ and $g\ge0$,
\begin{align*}
 &\int_{\rd}\ip{v}^2\indiq_{\{k(v)>0\}}\tQ_\theta(k,g)(v)\,\ud v\\
 &\quad\le\iint_{\R^6}k(v)\indiq_{\{k(v)>0\}}g(v_*)|v-v_*|^\gamma
      \int_0^{2\pi}(\ip{v'}^2-\ip{v}^2)\,\ud\varphi\,\ud v_*\,\ud v\\
 &\quad=\pi(1-\cos\theta)\iint_{\R^6} k(v)\indiq_{\{k(v)>0\}}g(v_*)|v-v_*|^\gamma
                    (|v_*|^2-|v|^2)\,\ud v_*\,\ud v ,
\end{align*}
where the last equality follows from \eqref{z}. Since $0\le k(v)\indiq_{\{k(v)>0\}}\le\min(f,|f-g|)$,
\[
 k(v)\indiq_{\{k(v)>0\}}g(v_*)\le |f(v)-g(v)|f(v_*)+f(v)|f(v_*)-g(v_*)|.
\]
Interchanging $v,v_*$ in the second term after taking absolute values
and using $\big||v_*|^2-|v|^2\big|\le |v-v_*|(\ip{v}+\ip{v_*})$ yields
\begin{align*}
 &\int_{\rd}\ip{v}^2\indiq_{\{k(v)>0\}}\tQ_\theta(k,g)(v)\,\ud v\\
 &\quad\le C\theta^2\int_{\rd}|f(v)-g(v)|
      \int_{\rd}f(v_*)|v-v_*|^{\gamma+1}(\ip{v}+\ip{v_*})\,\ud v_*\,\ud v
 \le C\theta^2\|f-g\|_{L^1_2}.
\end{align*}
Indeed, by Lemma~\ref{lem:bounds} and \eqref{eq: inv3},
\begin{align*}
 &\int_{\rd}f(v_*)|v-v_*|^{\gamma+1}(\ip{v}+\ip{v_*})\,\ud v_*\\
 &\quad\le C\ip{v}\int_{|v-v_*|<1}|v-v_*|^{-2}f(v_*)\,\ud v_*
       +C\int_{\rd}(\ip{v}^2+\ip{v_*}^2)f(v_*)\,\ud v_*
 \le C\ip{v}^2.
\end{align*}
Since $\ip{v}^4\delta(v)=\delta\ip{v}^{-2}\in H^2(\rd)$ and
$\ip{v}^2\delta(v)\in L^1\cap L^\infty$, we have $\widetilde M_k<\infty$.
By Lemma~\ref{lem:weighted-response},
\[
 \|\tQ(\delta(\cdot),g)\|_{L^1_2}
 =\delta\|\tQ(\ip{\cdot}^{-6},g)\|_{L^1_2}\le C\delta\|g\|_{L^1_2}.
\]
Integrating in $\theta$ against $\widetilde\beta(\theta)\,\ud\theta$
and using $f-g=k+u\delta(\cdot)$, we conclude that
\[
 \int_{\rd}\ip{v}^2\indiq_{\{k(v)>0\}}\tQ(f-g,g)(v)\,\ud v
 \le C\|f-g\|_{L^1_2}+C\delta\|g\|_{L^1_2}.
\]
Multiplying by $6u(1-u)$ and integrating over $0\le u\le1$, we obtain
\begin{align*}
 &\int_{\rd}\ip{v}^2 A'_{\delta(v)}(f(v)-g(v))
                       [Q(f,f)-Q(g,g)](v)\,\ud v\\
 &\quad\le\|\tQ(f,f-g)\|_{L^1_2}+C\|f-g\|_{L^1_2}+C\delta\|g\|_{L^1_2}\\
 &\quad\le C(1+\widetilde M_f)\|f-g\|_{L^1_2}+C\delta\|g\|_{L^1_2}.
\end{align*}
Here we used
$\int_0^1 6u(1-u)\indiq_{\{k(v)>0\}}\,\ud u=A'_{\delta(v)}(f(v)-g(v))$.
Taking $g=\mu^\varepsilon_{\bV_t}$, a finite Gaussian mixture, and
using $\E[\|g\|_{L^1_2}]=4+3\varepsilon\le7$ gives \eqref{wt:drift}
after taking expectations.
\end{proof}

\section{Collision cancellation}\label{comm}

The integral in \eqref{ineq: ito Adelta} involving $Z_s^N$ is signed.
We keep its test function inside the expectation. This makes the
support restriction used below available even for $\gamma$ close
to $-3$.

\begin{lem}\label{lem: ZtN}
Let $0<\varepsilon,\delta\le1$ and $N\varepsilon^{3/2}\ge1$. Recall that
\begin{align*}
 Z_t^N(v)&=\cL_N\mu^\varepsilon_{\bV_t}(v)
         -Q(\mu^\varepsilon_{\bV_t},\mu^\varepsilon_{\bV_t})(v),\\
 \Phi_t(v,\bv)&=A'_{\delta(v)}(f_t(v)-\mu^\varepsilon_{\bv}(v)),
 \qquad \delta(v)=\delta\ip{v}^{-6}.
\end{align*}
Then for all $0\le t\le T$,
\begin{equation}\label{eq:signed-commutator}
 \left|\int_0^t\E\Big[\int_{\R^3}\ip{v}^2\Phi_s(v,\bV_s)Z_s^N(v)
                          \,\ud v\Big]\ud s\right|
 \le C e^{CT}\left(\sqrt\varepsilon+\frac{1}{N\delta\varepsilon^{(3+\nu)/2}}\right).
\end{equation}
\end{lem}

\begin{proof}
\noindent{\bf Step 1.}
For $i\ne j$, we simply denote
\[
 S_{ij}(v,v_*;\bv)
 =\tfrac12\Big[
 \psi_\varepsilon(v-v_i)\psi_\varepsilon(v_*-v_j)
 +\psi_\varepsilon(v-v_j)\psi_\varepsilon(v_*-v_i)
 \Big].
\]
We first notice that
\begin{align*}
 |v'-v_i|^2+|v_*'-v_j|^2
 ={}&|v|^2+|v_*|^2+|v_i|^2+|v_j|^2\\
 &-(v+v_*)\cdot(v_i+v_j)
 -|v-v_*|(v_i-v_j)\cdot\sigma .
\end{align*}
Since the angular dependence is only through the scalar product
of the two relative directions, we have
\begin{align*}
 \cB^{ij}\Big[
 \psi_\varepsilon(v-v_i)\psi_\varepsilon(v_*-v_j)\Big]
 =
 \cB^{v,v_*}\Big[
 \psi_\varepsilon(v-v_i)\psi_\varepsilon(v_*-v_j)\Big].
\end{align*}
Indeed, for any smooth function $G$ and $\ell,\ell'\in\Sp^2$,
\begin{align*}
 \Delta_{\Sp^2_\ell}G(\ell\cdot\ell')
 &=(1-(\ell\cdot\ell')^2)G''(\ell\cdot\ell')
       -2(\ell\cdot\ell')G'(\ell\cdot\ell')\\
 &=\Delta_{\Sp^2_{\ell'}}G(\ell\cdot\ell').
\end{align*}
Hence the corresponding heat semigroups coincide, and the assertion
follows from \eqref{eq:angular-generator}.
Moreover, for fixed $\bv$ and $\varepsilon>0$, Gaussian differentiation
and the heat equation give, in either angular variable,
\[
 |(P_h-\mathrm{Id})S_{ij}|
 \le C_{\bv,\varepsilon}(1\wedge h)
             e^{-c_\varepsilon(|v|^2+|v_*|^2)}.
\]
Since $\gamma>-3$ and, by \eqref{ass:omega},
\[
 \int_0^\infty(1\wedge h)\omega(h)\,\ud h
 =\int_0^1\Omega(s)\,\ud s<\infty,
\]
all the following exchanges of integration are justified.

Observing that the terms with $i=j$ vanish by angular invariance,
we can compute
\begin{align*}
 Q(\mu^\varepsilon_{\bv},\mu^\varepsilon_{\bv})(v)
 &=\frac1{N^2}\sum_{i\ne j}
   \int_{\rd}|v-v_*|^\gamma
       \cB^{v,v_*}S_{ij}(v,v_*;\bv)\,\ud v_*\\
 &=\frac1{N^2}\sum_{i\ne j}
   \int_{\rd}|v-v_*|^\gamma
       \cB^{ij}S_{ij}(v,v_*;\bv)\,\ud v_*.
\end{align*}
On the other hand, since
\[
 \int_{\rd}S_{ij}(v,v_*;\bv)\,\ud v_*
 =\tfrac12\Big[\psi_\varepsilon(v-v_i)
                  +\psi_\varepsilon(v-v_j)\Big],
\]
it follows from \eqref{eq:generator} that
\[
 \cL_N\mu^\varepsilon_{\bv}(v)
 =\frac1{N^2}\sum_{i\ne j}
   \int_{\rd}|v_i-v_j|^\gamma
       \cB^{ij}S_{ij}(v,v_*;\bv)\,\ud v_*.
\]
Consequently,
\begin{equation}\label{Zid}
 Z_t^N(v)
 =-\frac1{N^2}\sum_{i\ne j}\zeta_{ij}(v,\bV_t),
 \qquad
 \zeta_{ij}(v,\bv)=(\cB^{ij}K_{ij})(v,\bv),
\end{equation}
where
\[
 K_{ij}(v,\bv)
 =\int_{\rd}
 \big(|v-v_*|^\gamma-|v_i-v_j|^\gamma\big)
 S_{ij}(v,v_*;\bv)\,\ud v_*.
\]

We next establish a pointwise estimate for $K_{ij}$.
For any $a,b>0$, we have
\[
 |a^\gamma-b^\gamma|
 \le C_\gamma(a^\gamma+b^\gamma)
             \min\left\{1,\frac{|a-b|}{b}\right\}.
\]
Moreover, for any $q\ge0$, Gaussian scaling and $\gamma>-3$ give
\begin{equation}\label{ineq: gaussian singular}
 \int_{\rd}|z-y|^\gamma
       \ip{y/\sqrt\varepsilon}^{q}\psi_\varepsilon(y)\,\ud y
 \le C_q(|z|+\sqrt\varepsilon)^\gamma.
\end{equation}
Thus
\begin{align*}
 &\int_{\rd}\Big||v-v_*|^\gamma-|v_i-v_j|^\gamma\Big|
                    \psi_\varepsilon(v_*-v_j)\,\ud v_*\\
 &\quad\le C\int_{\rd}
       \big(|v-v_*|^\gamma+|v_i-v_j|^\gamma\big)
       \min\left\{1,\frac{|v-v_i|+|v_*-v_j|}{|v_i-v_j|}\right\}
       \psi_\varepsilon(v_*-v_j)\,\ud v_*\\
 &\quad\le C\big((|v-v_j|+\sqrt\varepsilon)^\gamma
                         +|v_i-v_j|^\gamma\big)
       \min\left\{1,\frac{|v-v_i|+\sqrt\varepsilon}{|v_i-v_j|}\right\}\\
 &\quad\le C|v_i-v_j|^\gamma
       \min\left\{1,\frac{\sqrt\varepsilon}{|v_i-v_j|}\right\}
       \ip{(v-v_i)/\sqrt\varepsilon}^{1-\gamma},
\end{align*}
where in the last inequality we used
\[
 \frac{|v_i-v_j|}{|v-v_j|+\sqrt\varepsilon}
 \le 1+\frac{|v-v_i|}{\sqrt\varepsilon}.
\]
Since $1-\gamma<4$, multiplying by $\psi_\varepsilon(v-v_i)$
and interchanging $i,j$ yield
\begin{equation}\label{ineq: bound Kij}
 \begin{aligned}
 &\int_{\rd}\Big||v-v_*|^\gamma-|v_i-v_j|^\gamma\Big|
                    S_{ij}(v,v_*;\bv)\,\ud v_*\\
 &\quad\le C|v_i-v_j|^\gamma
       \min\left\{1,\frac{\sqrt\varepsilon}{|v_i-v_j|}\right\}
       \sum_{l\in\{i,j\}}\psi_\varepsilon(v-v_l)
                  \ip{(v-v_l)/\sqrt\varepsilon}^{4}.
 \end{aligned}
\end{equation}
In particular,
\[
 \int_{\rd}|K_{ij}(v,\bv)|\,\ud v
 \le C|v_i-v_j|^\gamma
       \min\left\{1,\frac{\sqrt\varepsilon}{|v_i-v_j|}\right\}.
\]

\medskip
\noindent{\bf Step 2.}
For $i\ne j$, we define
\[
 \Phi_s^{ij}(v,\bv)
 =A'_{\delta(v)}\left(f_s(v)-
       \frac1N\sum_{k\notin\{i,j\}}\psi_\varepsilon(v-v_k)\right).
\]
By \eqref{Zid}, we have
\begin{align*}
 &-\int_0^t\E\int_{\rd}\ip{v}^2
              \Phi_s(v,\bV_s)Z_s^N(v)\,\ud v\,\ud s\\
 &\quad=\underbrace{\frac1{N^2}\sum_{i\ne j}
       \int_0^t\E\int_{\rd}\ip{v}^2
       \Phi_s^{ij}(v,\bV_s)\zeta_{ij}(v,\bV_s)
                          \,\ud v\,\ud s}_{(m1)}\\
 &\qquad+\underbrace{\frac1{N^2}\sum_{i\ne j}
       \int_0^t\E\int_{\rd}\ip{v}^2
       (\Phi_s-\Phi_s^{ij})(v,\bV_s)\zeta_{ij}(v,\bV_s)
                          \,\ud v\,\ud s}_{(m2)}.
\end{align*}

We first estimate $(m1)$. Observe that
\begin{align*}
 S_{ij}(v,v_*;\bv)
 ={}&e^{-|v_i-v_j|^2/(4\varepsilon)}
 \psi_\varepsilon\left(v-\frac{v_i+v_j}{2}\right)
 \psi_\varepsilon\left(v_*-\frac{v_i+v_j}{2}\right)\\
 &\times\cosh\left(
       \frac{(v-v_*)\cdot(v_i-v_j)}{2\varepsilon}\right).
\end{align*}
Since $\cB^{ij}$ vanishes on functions independent of $\ell_{ij}$,
we have
\[
 \cB^{ij}K_{ij}=\cB^{ij}\widetilde K_{ij},
\]
where
\begin{align*}
 \widetilde K_{ij}(v,\bv)
 ={}&K_{ij}(v,\bv)
 -e^{-|v_i-v_j|^2/(4\varepsilon)}
       \psi_\varepsilon\left(v-\frac{v_i+v_j}{2}\right)\\
 &\times\int_{\rd}
       \big(|v-v_*|^\gamma-|v_i-v_j|^\gamma\big)
       \psi_\varepsilon\left(v_*-\frac{v_i+v_j}{2}\right)\,\ud v_* .
\end{align*}
Using $ 0\le 1-\frac1{\cosh x}\le C\min\{1,x^2\},$ we obtain
\begin{align*}
 |\widetilde K_{ij}(v,\bv)|
 \le{}&C\int_{\rd}
       \Big||v-v_*|^\gamma-|v_i-v_j|^\gamma\Big|\\
 &\times\min\left\{1,
       \frac{|v-v_*|^2|v_i-v_j|^2}{\varepsilon^2}\right\}
       S_{ij}(v,v_*;\bv)\,\ud v_* .
\end{align*}
For $|v_i-v_j|\le\sqrt\varepsilon$, we have
\[
 \frac{|v-v_*|^2}{\varepsilon}
 \le C\left(1+\frac{|v-v_i|^2}{\varepsilon}
               +\frac{|v_*-v_j|^2}{\varepsilon}\right),
 \qquad
 \varepsilon^{\gamma/2}\le |v_i-v_j|^\gamma.
\]
Hence, by \eqref{ineq: gaussian singular},
\begin{align*}
 |\widetilde K_{ij}(v,\bv)|
 \le C|v_i-v_j|^\gamma\frac{|v_i-v_j|^2}{\varepsilon}
       \sum_{l\in\{i,j\}}\psi_\varepsilon(v-v_l)
                        \ip{(v-v_l)/\sqrt\varepsilon}^{2}.
\end{align*}
Combining this with \eqref{ineq: bound Kij}, we deduce that
\begin{equation}\label{wt:pointwise}
 \begin{aligned}
 |\widetilde K_{ij}(v,\bv)|
 \le{}&C|v_i-v_j|^\gamma
       \min\left\{\frac{|v_i-v_j|^2}{\varepsilon},
                         \frac{\sqrt\varepsilon}{|v_i-v_j|}\right\}\\
 &\times\sum_{l\in\{i,j\}}\psi_\varepsilon(v-v_l)
                   \ip{(v-v_l)/\sqrt\varepsilon}^{4}.
 \end{aligned}
\end{equation}

Since $\cB^{ij}$ is self-adjoint and
$\Phi_s^{ij}$ is independent of $v_i,v_j$, we have
\begin{align*}
 \E\Big[\Phi_s^{ij}(v,\bV_s)\zeta_{ij}(v,\bV_s)\Big]
 &=\int_{\R^{3N}}\Phi_s^{ij}(v,\bv)
       (\cB^{ij}\widetilde K_{ij})(v,\bv)
                          F_s^N(\bv)\,\ud\bv\\
 &=\int_{\R^{3N}}\Phi_s^{ij}(v,\bv)
       \widetilde K_{ij}(v,\bv)
                          (\cB^{ij}F_s^N)(\bv)\,\ud\bv .
\end{align*}
The identity is first understood on each angular sphere for a.e.\
$(s,Z_{ij})$. Its integration in the remaining variables is justified
by the estimates below and \eqref{wt:zeta}.

Denoting
\[
 J_{ij}(s,\bv)=\int_{\rd}\ip{v}^2\Phi_s^{ij}(v,\bv)
                                      \widetilde K_{ij}(v,\bv)\,\ud v,
\]
we obtain
\begin{align*}
 (m1)=\frac1{N^2}\sum_{i\ne j}\int_0^t\int_{\R^{3N}}
 J_{ij}(s,\bv)(\cB^{ij}F_s^N)(\bv)\,\ud\bv\,\ud s .
\end{align*}
By \eqref{wt:pointwise} and $0\le\Phi_s^{ij}\le1$, we have
\begin{equation}\label{wt:J1}
 |J_{ij}(s,\bv)|
 \le C\sqrt\varepsilon(1+|v_i|^2+|v_j|^2)
                                  |v_i-v_j|^{\gamma-1}.
\end{equation}
Moreover, since $\gamma>-3$,
\begin{align*}
 &|v_i-v_j|^{2+\gamma}
 \min\left\{\frac{|v_i-v_j|^4}{\varepsilon^2},
                         \frac{\varepsilon}{|v_i-v_j|^2}\right\}\\
 &\qquad\le C\varepsilon(|v_i-v_j|+\sqrt\varepsilon)^\gamma.
\end{align*}
Using $ (|v_i-v_j|+\sqrt\varepsilon)^\gamma
 \le C|v-v_j|^\gamma
                 \ip{(v-v_i)/\sqrt\varepsilon}^{-\gamma},$
and Cauchy--Schwarz, we have
\begin{align*}
 &(|v_i-v_j|+\sqrt\varepsilon)^\gamma
 \left(\int_{\rd}\ip{v}^2\Phi_s^{ij}(v,\bv)
       \psi_\varepsilon(v-v_i)
       \ip{(v-v_i)/\sqrt\varepsilon}^{4}\,\ud v\right)^2\\
 &\quad\le C\int_{\rd}\ip{v}^4\Phi_s^{ij}(v,\bv)
          \psi_\varepsilon(v-v_i)|v-v_j|^\gamma\,\ud v
       \int_{\rd}\psi_\varepsilon(y)
                     \ip{y/\sqrt\varepsilon}^{8-\gamma}\,\ud y\\
 &\quad\le C\int_{\rd}\ip{v}^4\Phi_s^{ij}(v,\bv)
          \psi_\varepsilon(v-v_i)|v-v_j|^\gamma\,\ud v .
\end{align*}
Consequently, by \eqref{wt:pointwise},
\begin{equation}\label{wt:J2}
 \begin{aligned}
 &|v_i-v_j|^{2-\gamma}|J_{ij}(s,\bv)|^2\\
 &\quad\le C\varepsilon\int_{\rd}\ip{v}^4\Phi_s^{ij}(v,\bv)
       \Big[\psi_\varepsilon(v-v_i)|v-v_j|^\gamma
           +\psi_\varepsilon(v-v_j)|v-v_i|^\gamma\Big]\,\ud v .
 \end{aligned}
\end{equation}

We now use the fact that $A'_{\delta(v)}$ vanishes on
$(-\infty,0]$. Since $N\varepsilon^{3/2}\ge1$,
\begin{align*}
 \Phi_s^{ij}(v,\bv)>0
 \quad\Longrightarrow\quad
 \mu^\varepsilon_{\bv}(v)
 &<f_s(v)+\frac1N
       \Big[\psi_\varepsilon(v-v_i)+\psi_\varepsilon(v-v_j)\Big]\\
 &\le f_s(v)+C.
\end{align*}
Thus, for each fixed $j$,
\begin{align*}
 \frac1N\sum_{\substack{1\le i\le N\\i\ne j}}
          \Phi_s^{ij}(v,\bv)\psi_\varepsilon(v-v_i)
 &\le\mu^\varepsilon_{\bv}(v)
          \indiq_{\{\mu^\varepsilon_{\bv}(v)\le f_s(v)+C\}}\le\min\{\mu^\varepsilon_{\bv}(v),f_s(v)+C\}.
\end{align*}
Hence, by symmetry and \eqref{wt:J2},
\begin{align*}
 &\frac1{N^2}\sum_{i\ne j}
          |v_i-v_j|^{2-\gamma}|J_{ij}(s,\bv)|^2\\
 &\quad\le\frac{C\varepsilon}{N}\sum_{j=1}^N
       \int_{\rd}\ip{v}^4|v-v_j|^\gamma
             \min\{\mu^\varepsilon_{\bv}(v),f_s(v)+C\}\,\ud v\\
 &\quad\le\frac{C\varepsilon}{N}\sum_{j=1}^N
       \ip{v_j}^4\int_{|v-v_j|\le1}
                    |v-v_j|^\gamma(f_s(v)+C)\,\ud v
       +C\varepsilon\int_{\rd}\ip{v}^4
                              \mu^\varepsilon_{\bv}(v)\,\ud v\\
 &\quad\le C\varepsilon(1+\|f_s\|_p)
                    \frac1N\sum_{j=1}^N\ip{v_j}^4,
\end{align*}
where we used H\"older's inequality and
\[
 p=\begin{cases}
       \infty,&\nu>1,\\
       3,&\nu\le1,
    \end{cases}
 \qquad
 \frac1p+\frac1{p'}=1,\qquad
 \gamma p'>-3.
\]
Taking expectations and integrating in time, we obtain by
Proposition~\ref{wt:mq} and \eqref{wt:coef}
\begin{equation}\label{wt:tobound}
 \begin{aligned}
 &\frac1{N^2}\sum_{i\ne j}\int_0^t
       \E\Big[|V_s^i-V_s^j|^{2-\gamma}
                        |J_{ij}(s,\bV_s)|^2\Big]\,\ud s\\
 &\qquad\le C\varepsilon\int_0^t(1+\|f_s\|_p)\,\ud s
 \le C\varepsilon(1+T).
 \end{aligned}
\end{equation}

By \eqref{wt:product}, $\cB^{ij}F_s^N
 =2\sqrt{F_s^N}\cB^{ij}\sqrt{F_s^N}
       +\ca R_\nu(\sqrt{F_s^N}).$ For the first term, Cauchy--Schwarz, \eqref{eq:omega-symbol},
\eqref{eq:L12-angular-sobolev} and \eqref{wt:tobound} give
\begin{align*}
 &\frac2{N^2}\sum_{i\ne j}\int_0^t\int_{\R^{3N}}
       |J_{ij}|\sqrt{F_s^N}
                  |\cB^{ij}\sqrt{F_s^N}|\,\ud\bv\,\ud s\\
 &\quad\le C\left(\frac1{N^2}\sum_{i\ne j}\int_0^t
       \E\Big[|V_s^i-V_s^j|^{2-\gamma}
                  |J_{ij}(s,\bV_s)|^2\Big]\,\ud s\right)^{1/2}\\
 &\qquad\quad\times
       \left(\frac1{N^2}\sum_{i\ne j}\int_0^t
                        \ca D_{ij}(F_s^N)\,\ud s\right)^{1/2}\\
 &\quad\le C\sqrt{\varepsilon(1+T)}.
\end{align*}

For the second term, we recall that
\begin{align*}
 \|\ca R_\nu(g)\|_{L^1(\Sp^2)}
 &=-2\int_{\Sp^2}g\cB^{ij}g\,\ud\ell_{ij}\\
 &\le C\|g\|_{\dot H^{1+\nu/2}(\Sp^2)}
       \min\Big\{\|g\|_{\dot H^{1+\nu/2}(\Sp^2)},
                         \|g\|_{L^2(\Sp^2)}\Big\}.
\end{align*}
Since $a\le1+a^{1-\gamma/2}$ for any $a\ge0$, it follows from
\eqref{wt:J1} that
\begin{align*}
 \frac{|J_{ij}|}{\sqrt\varepsilon}
 &\le C|v_i-v_j|^{\gamma-2}
       \Big((1+|v_i|^2+|v_j|^2)|v_i-v_j|\Big)\\
 &\le C|v_i-v_j|^{\gamma-2}
       +C|v_i-v_j|^{(\gamma-2)/2}
                    (1+|v_i|^2+|v_j|^2)^{1-\gamma/2}.
\end{align*}
Hence, by Young's inequality,
\begin{align*}
 &\int_{\Sp^2}|J_{ij}|
               \ca R_\nu(\sqrt{F_s^N})\,\ud\ell_{ij}\\
 &\quad\le C\sqrt\varepsilon |v_i-v_j|^{\gamma-2}
       \|\sqrt{F_s^N}\|_{\dot H^{1+\nu/2}(\Sp^2)}^2\\
 &\qquad+C\sqrt\varepsilon(1+|v_i|^2+|v_j|^2)^{2-\gamma}
       \|\sqrt{F_s^N}\|_{L^2(\Sp^2)}^2.
\end{align*}
Integrating in $\ud Z_{ij}\,\ud s$ and using
\eqref{eq:L12-angular-sobolev} and Proposition~\ref{wt:mq}, we obtain
\begin{align*}
 &\int_0^t\int_{\R^{3N}}|J_{ij}|
                  \ca R_\nu(\sqrt{F_s^N})\,\ud\bv\,\ud s\\
 &\quad\le C\sqrt\varepsilon\int_0^t
       \Big(\ca D_{ij}(F_s^N)
       +\E\Big[(1+|V_s^i|^2+|V_s^j|^2)^{2-\gamma}\Big]\Big)\,\ud s\\
 &\quad\le C\sqrt\varepsilon(1+T).
\end{align*}
Combining the above estimates yields
\begin{equation}\label{ineq: m1}
 |(m1)|\le C(1+T)\sqrt\varepsilon.
\end{equation}

\medskip
\noindent{\bf Step 3.}
For the term $(m2)$, we use the Gaussian product identity
\begin{align*}
 S_{ij}(v,v_*;\bv)
 ={}&\tfrac12\psi_{\varepsilon/2}
             \left(\frac{v+v_*-v_i-v_j}{2}\right)\\
 &\times\Big[\psi_{2\varepsilon}(v-v_*-v_i+v_j)
             +\psi_{2\varepsilon}(v-v_*+v_i-v_j)\Big].
\end{align*}
At fixed $y=v-v_*$, we have
\begin{align*}
 &\left\|\ip{v}^4\psi_{\varepsilon/2}
               \left(v-\frac{v_i+v_j+y}{2}\right)\right\|_{L^2(\ud v)}
 \le C\varepsilon^{-3/4}
              (1+|v_i|^2+|v_j|^2+|y|^2)^2.
\end{align*}
Only the second factor in the Gaussian product identity depends
on the direction of $v_i-v_j$. Gaussian differentiation gives
\[
 \psi_{2\varepsilon}
 +\sqrt\varepsilon|\nabla\psi_{2\varepsilon}|
 +\varepsilon|D^2\psi_{2\varepsilon}|
 \le C\psi_{4\varepsilon}.
\]
Moreover, by \eqref{ineq: gaussian singular},
\begin{align*}
 &\int_{\rd}
       \big(|y|^\gamma+|v_i-v_j|^\gamma\big)
       (1+|v_i|^2+|v_j|^2+|y|^2)^2
       \psi_{8\varepsilon}\big(y\pm(v_i-v_j)\big)\,\ud y\\
 &\qquad\le C(1+|v_i|^2+|v_j|^2)^2|v_i-v_j|^\gamma.
\end{align*}

For the angular derivatives, we keep $v_i+v_j$ and
$|v_i-v_j|$ fixed. Both the first Gaussian and the multiplier
$|v-v_*|^\gamma-|v_i-v_j|^\gamma$ are constant under rotations
of $v_i-v_j$. The spherical Laplacian is given by
\begin{align*}
 \Delta_{\Sp^2_{\ell_{ij}}}
 ={}&\Big(|v_i-v_j|^2I
       -(v_i-v_j)\otimes(v_i-v_j)\Big):D^2_{v_i-v_j}\\
 &-2(v_i-v_j)\cdot\nabla_{v_i-v_j}.
\end{align*}
For $|v_i-v_j|\ge\sqrt\varepsilon$, we use
\[
 \frac{|v_i-v_j|}{\sqrt\varepsilon}
 \le\frac{|v_i-v_j|^2}{\varepsilon}.
\]
For $|v_i-v_j|\le\sqrt\varepsilon$, the evenness of
\[
 x\longmapsto
 \psi_{2\varepsilon}(y-x)+\psi_{2\varepsilon}(y+x)
\]
and Taylor's formula give, for $|x|\le\sqrt\varepsilon$,
\begin{align*}
 &\left|\nabla_x
       \Big[\psi_{2\varepsilon}(y-x)
                  +\psi_{2\varepsilon}(y+x)\Big]\right|\\
 &\quad\le |x|\int_0^1
       \Big[|D^2\psi_{2\varepsilon}(y-\tau x)|
                 +|D^2\psi_{2\varepsilon}(y+\tau x)|\Big]\,\ud\tau\\
 &\quad\le\frac{C|x|}{\varepsilon}
       \Big[\psi_{8\varepsilon}(y-x)
                 +\psi_{8\varepsilon}(y+x)\Big].
\end{align*}
Consequently,
\begin{align*}
 &\left|\Delta_{\Sp^2_{\ell_{ij}}}
       \Big[\psi_{2\varepsilon}(y-v_i+v_j)
                 +\psi_{2\varepsilon}(y+v_i-v_j)\Big]\right|\\
 &\qquad\le C\frac{|v_i-v_j|^2}{\varepsilon}
       \Big[\psi_{8\varepsilon}(y-v_i+v_j)
                 +\psi_{8\varepsilon}(y+v_i-v_j)\Big].
\end{align*}

Thus Minkowski's inequality in the integral defining $K_{ij}$
gives, uniformly in $\ell_{ij}$,
\begin{align*}
 &\|\ip{v}^4K_{ij}\|_{L^2(\ud v)}
 +\frac{\varepsilon}{|v_i-v_j|^2}
       \|\ip{v}^4\Delta_{\Sp^2_{\ell_{ij}}}K_{ij}\|_{L^2(\ud v)}\\
 &\qquad\le C\varepsilon^{-3/4}
       (1+|v_i|^2+|v_j|^2)^2|v_i-v_j|^\gamma.
\end{align*}
Furthermore, by \eqref{wt:pointwise},
\begin{align*}
 \|\ip{v}^4\widetilde K_{ij}\|_{L^2(\ud v)}
 \le{}&C\varepsilon^{-3/4}
       (1+|v_i|^2+|v_j|^2)^2|v_i-v_j|^\gamma\\
 &\times\min\left\{1,\frac{|v_i-v_j|^2}{\varepsilon}\right\}.
\end{align*}
Since
\[
 (P_h-\mathrm{Id})K_{ij}
 =(P_h-\mathrm{Id})\widetilde K_{ij},
 \qquad
 P_h-\mathrm{Id}=\int_0^hP_s\Delta_{\Sp^2}\,\ud s,
\]
the contraction property of $P_h$ implies
\begin{align*}
 &\|\ip{v}^4(P_h-\mathrm{Id})K_{ij}\|_{L^\infty_{\ell_{ij}}L^2(\ud v)}\\
 &\quad\le C\varepsilon^{-3/4}
       (1+|v_i|^2+|v_j|^2)^2|v_i-v_j|^\gamma
       \min\left\{1,(h\wedge1)
                         \frac{|v_i-v_j|^2}{\varepsilon}\right\}.
\end{align*}
By the angular heat representation \eqref{eq:angular-generator}
and assumption \eqref{ass:omega}, we have
\begin{align*}
 \|\ip{v}^4\zeta_{ij}\|_{L^2(\ud v)}
 \le{}&C\varepsilon^{-3/4}
       (1+|v_i|^2+|v_j|^2)^2|v_i-v_j|^\gamma\\
 &\times\int_0^\infty
       \min\left\{1,(h\wedge1)
                  \frac{|v_i-v_j|^2}{\varepsilon}\right\}
                                      \omega(h)\,\ud h .
\end{align*}
Since, by \eqref{eq:omega-inc},
\begin{align*}
 &\int_0^\infty\min\left\{1,(h\wedge1)
       \frac{|v_i-v_j|^2}{\varepsilon}\right\}\omega(h)\,\ud h\\
 &\qquad=\frac{|v_i-v_j|^2}{\varepsilon}
       \int_0^{\min\{1,\varepsilon/|v_i-v_j|^2\}}
                                      \Omega(s)\,\ud s\\
 &\qquad\le C\frac{|v_i-v_j|^\nu}{\varepsilon^{\nu/2}},
\end{align*}
we obtain
\begin{equation}\label{wt:zeta}
 \|\ip{v}^4\zeta_{ij}\|_{L^2(\ud v)}
 \le C\varepsilon^{-3/4-\nu/2}
       (1+|v_i|^2+|v_j|^2)^2|v_i-v_j|^{\gamma+\nu}.
\end{equation}

Finally, recall $\|A''_{\delta(v)}\|_\infty
 \le\frac{3}{2\delta(v)}
 =\frac{3\ip{v}^6}{2\delta}$,
we have
\begin{align*}
 |\Phi_s(v,\bv)-\Phi_s^{ij}(v,\bv)|
 \le\frac{C\ip{v}^6}{N\delta}
       \Big[\psi_\varepsilon(v-v_i)+\psi_\varepsilon(v-v_j)\Big].
\end{align*}
By Cauchy--Schwarz and \eqref{wt:zeta},
\begin{align*}
 &\int_{\rd}\ip{v}^2
       |\Phi_s(v,\bv)-\Phi_s^{ij}(v,\bv)|
       |\zeta_{ij}(v,\bv)|\,\ud v\\
 &\quad\le\frac{C}{N\delta}
       \|\ip{v}^4\zeta_{ij}\|_{L^2(\ud v)}
       \sum_{l\in\{i,j\}}\|\ip{v}^4
                     \psi_\varepsilon(v-v_l)\|_{L^2(\ud v)}\\
 &\quad\le\frac{C}{N\delta\varepsilon^{(3+\nu)/2}}
       (1+|v_i|^2+|v_j|^2)^4|v_i-v_j|^{\gamma+\nu}.
\end{align*}
Taking expectations and applying \eqref{wt:wmom}, we deduce that
\begin{align}\label{ineq: m2}
 |(m2)|
 &\le\frac{C}{N\delta\varepsilon^{(3+\nu)/2}}
       \frac1{N^2}\sum_{i\ne j}\int_0^t
       \E\Big[(1+|V_s^i|^2+|V_s^j|^2)^4
                    |V_s^i-V_s^j|^{\gamma+\nu}\Big]\,\ud s
       \nonumber\\
 &\le\frac{CT}{N\delta\varepsilon^{(3+\nu)/2}}.
\end{align}
Combining \eqref{ineq: m1} and \eqref{ineq: m2}, we conclude that
\begin{align*}
 &\left|\int_0^t\E\int_{\rd}\ip{v}^2
        \Phi_s(v,\bV_s)Z_s^N(v)\,\ud v\,\ud s\right|\\
 &\qquad\le |(m1)|+|(m2)|\\
 &\qquad\le C(1+T)\left(\sqrt\varepsilon+
             \frac1{N\delta\varepsilon^{(3+\nu)/2}}\right),
\end{align*}
which proves \eqref{eq:signed-commutator}.
\end{proof}

\subsection{Proof of Theorem \ref{thm:local-weighted-kac} }\label{sec:rateproof}
By the triangle inequality, we have 
\begin{align*}
    \cW_2^2 (\mu_{\bV_t}, f_t)\le 2\cW_2^2 (\mu_{\bV_t}, \mu^\varepsilon_{\bV_t})+2\cW_2^2 ( \mu^\varepsilon_{\bV_t},f_t)\le 6\varepsilon+2\cW_2^2 ( \mu^\varepsilon_{\bV_t},f_t).
\end{align*}
Next, we are going to show $W_2^2(\mu^\varepsilon_{\bV_t},f_t)\le 2\int_{\R^3}(1+|v|^2)|f_t(v)-\mu^\varepsilon_{\bV_t}(v)| \ud v $.

We first notice that $\int_{\R^3}(f_t-\mu^\varepsilon_{\bV_t})_+\ud v=\int_{\R^3}(f_t-\mu^\varepsilon_{\bV_t})_-\ud v$ since $f$ and $\mu^\varepsilon_{\bV_t}$ are both probability densities.

If \(\int_{\R^3}(f_t-\mu^\varepsilon_{\bV_t})_+\ud v=0\), then \(\mu^\varepsilon_{\bV_t}=f_t\) and the estimate is immediate.

For \(\int_{\R^3}(f_t-\mu^\varepsilon_{\bV_t})_+\ud v >0\), couple the common density \(\min(\mu^\varepsilon_{\bV_t},f_t)\) to itself and couple the remaining masses by the product measure
\[
\pi(dv,dw)
=\min\{\mu^\varepsilon_{\bV_t}(v),f_t(v)\}\,dv\,\delta_v(dw)
+\frac{(f_t-\mu^\varepsilon_{\bV_t})_+(v)(f_t-\mu^\varepsilon_{\bV_t})_-(w)}{\int_{\R^3}(f_t-\mu^\varepsilon_{\bV_t})_+\ud v}\,dv\,dw .
\]
Its first marginal is \(\min(\mu^\varepsilon_{\bV_t},f_t)+(f_t-\mu^\varepsilon_{\bV_t})_+=f_t\), and its second is \(\min(\mu^\varepsilon_{\bV_t},f_t)+(f_t-\mu^\varepsilon_{\bV_t})_-=\mu^\varepsilon_{\bV_t} \). The diagonal part has zero cost. Since \(\mathcal W_2^2\) is the infimum over all couplings,
\begin{align*}
    \mathcal W_2^2(\mu^\varepsilon_{\bV_t},f_t)
\le& \frac{1}{\int_{\R^3}(f_t-\mu^\varepsilon_{\bV_t})_+\ud v}\iint |v-w|^2(f_t-\mu^\varepsilon_{\bV_t})_+(v)(f_t-\mu^\varepsilon_{\bV_t})_-(w)\,dv\,dw\nonumber\\
\le& 2\int_{\R^3}(1+|v|^2)|f_t(v)-\mu^\varepsilon_{\bV_t}(v)| \ud v= 2\|f_t-\mu^\varepsilon_{\bV_t}\|_{L^1_2}
\end{align*}

It suffices to prove
 \begin{equation}\label{wt:target}
 \sup_{0\le t\le T}\E\big[\|f_t-\mu^\varepsilon_{\bV_t}\|_{L^1_2}\big]
 \le C e^{CT}\left(\sqrt\varepsilon+\delta
        +\frac1{\sqrt N\,\varepsilon^{3/4}}
        +\frac1{N\delta\,\varepsilon^{(3+\nu)/2}}\right),
\end{equation}

for every $T\ge0$,
$N\ge2$ and $0<\varepsilon,\delta\le1$ with $N\varepsilon^{3/2}\ge1$. Once it holds by taking
\[
 \varepsilon=N^{-2/(5+\nu)},\qquad \delta=\sqrt\varepsilon=N^{-1/(5+\nu)}.
\]
Then $N\varepsilon^{3/2}\ge1$ and $\frac1{N\delta\,\varepsilon^{(3+\nu)/2}}=\sqrt\varepsilon,
 \frac1{\sqrt N\,\varepsilon^{3/4}}=\varepsilon^{1/2+\nu/4}\le\sqrt\varepsilon$ and we finish the proof.

	We first estimate the initial term,
by Cauchy--Schwarz,
\[
 \int_{\R^3}\ip{v}^2|\nabla f_0(v)|\,\ud v
 \le\left(\int_{\R^3}\ip{v}^4f_0(v)\,\ud v\right)^{1/2}
 I_1(f_0)^{1/2}.
\]
Since $f_0(v)-(f_0*\psi_\varepsilon)(v)
=\int_{\mathbb R^3}
  \big(f_0(v)-f_0(v-z)\big)\psi_\varepsilon(z)\,dz
=\int_{\mathbb R^3}\int_0^1
 z\cdot\nabla f_0(v-\theta z)
 \psi_\varepsilon(z)\,d\theta\,dz.$
  and notice
$\ip{v+z}^2\le2\ip{v}^2\ip{z}^2$, we have 
\begin{align*}
 \|f_0-f_0*\psi_\varepsilon\|_{L^1_2}
 &\le C\int_{\R^3}|z|\ip{z}^2\psi_\varepsilon(z)\,\ud z
        \int_{\R^3}\ip{v}^2|\nabla f_0(v)|\,\ud v
 \le C\sqrt\varepsilon .
\end{align*}
Since $V_0^1,\ldots,V_0^N$ are i.i.d.\ with law $f_0$,
$\E[\mu^\varepsilon_{\bV_0}]=f_0*\psi_\varepsilon$ and
\[
 \E[|\mu^\varepsilon_{\bV_0}(v)-(f_0*\psi_\varepsilon)(v)|^2]
 \le\frac1N(f_0*\psi_\varepsilon^2)(v)
 \le\frac{C}{N\varepsilon^{3/2}}e^{-c|v|^2}
\]
by the Gaussian upper bound and $\varepsilon\le1$. Consequently,
\begin{equation}\label{wt:kac-initial}
 \E\big[\|f_0-\mu^\varepsilon_{\bV_0}\|_{L^1_2}\big]
 \le C\left(\sqrt\varepsilon+\frac1{\sqrt N\,\varepsilon^{3/4}}\right).
\end{equation}

At time zero we use $A_{\delta(v)}(x)\le x_+\le |x|$ and
\eqref{wt:kac-initial}. Combining \eqref{wt:positive}, \eqref{ineq: ito Adelta},
\eqref{ineq: Jt}, \eqref{wt:drift} and Lemma~\ref{lem: ZtN}, we obtain
for $0\le t\le T$,
\begin{align*}
 &\E\big[\|f_t-\mu^\varepsilon_{\bV_t}\|_{L^1_2}\big]\\
 &\quad\le C e^{CT}\left(\sqrt\varepsilon+\delta
        +\frac1{\sqrt N\,\varepsilon^{3/4}}
        +\frac1{N\delta\,\varepsilon^{(3+\nu)/2}}\right)\\
 &\qquad+C\int_0^t(1+\widetilde M_{f_s})
        \E\big[\|f_s-\mu^\varepsilon_{\bV_s}\|_{L^1_2}\big]\,\ud s .
\end{align*}

Only the additive error carries a factor $C e^{CT}$. By \eqref{wt:coef},
the factor from Gronwall's lemma satisfies
\[
 \exp\left(C\int_0^T(1+\widetilde M_{f_s})\,\ud s\right)
 \le \exp\big(C(1+T)\big).
\]
Absorbing the product into $C e^{CT}$ proves \eqref{wt:target}.

\section{Uniform-in-time propagation of chaos}\label{sec:uniform}

We follow the comparison with equilibrium used by Feng and Wang
\cite[Section~6]{FW26} for the Landau equation. Here
$M(v)=(2\pi)^{-3/2}e^{-|v|^2/2}$.
We use the cost $\sum_{i=1}^N|v_i-w_i|^2$ for $\bW_2^2$ on $\R^{3N}$
and write $\log^\pm x=\max\{\pm\log x,0\}$ for $x>0$.
All constants below are independent of $N$ and $t$.

\subsection{Comparison with the Maxwellian}

By \eqref{inputsEq}, exchangeability, Cauchy--Schwarz and Sobolev's
inequality,
\begin{equation}\label{u:l3}
 I_1(F_t^{N:1})\le\frac1N I_N(F_t^N)\le I_1(f_0),\qquad
 \|F_t^{N:1}\|_3+\|f_t\|_3\le C .
\end{equation}

\begin{lem}[Comparison with the Maxwellian]\label{u:bridge}
For $t\ge0$,
\begin{align}
 \left|\frac1N\cH(F_t^N\mid M^{\otimes N})-\cH(f_t\mid M)\right|
 &\le C\left[\E[\cW_2^2(\mu_{\bV_t},f_t)]^{1/2}
                  +N^{-1/4}\right],\label{u:moll}\\
 \E[\cW_2^2(\mu_{\bV_t},f_t)]
 &\le 8\left[\frac1N\cH(F_t^N\mid M^{\otimes N})
                  +\cH(f_t\mid M)\right]+CN^{-1/2}.\label{u:back}
\end{align}
\end{lem}
\begin{proof}
Let $\bW\sim f_t^{\otimes N}$. Since both $F_t^N$ and
$f_t^{\otimes N}$ are exchangeable, by the isometry of
Berman and \"Onnheim \cite[Lemma~2.3, (2-7)]{BO18} and the  triangle inequality with
$\delta_{f_t}$ on $(\ca P_2(\R^3),\cW_2)$ give
\begin{equation}\label{u:match}
 \left|\frac{\bW_2(F_t^N,f_t^{\otimes N})}{\sqrt N}
       -\E[\cW_2^2(\mu_{\bV_t},f_t)]^{1/2}\right|
 \le\E[\cW_2^2(\mu_{\bW},f_t)]^{1/2}
 \le CN^{-1/4},
\end{equation}
where we used \cite[Theorem~1]{FG} and Lemma~\ref{lem:bounds} with $q>4$.
Since $\int(F_t^N-f_t^{\otimes N})\log M^{\otimes N}\,\ud\bv=0$,
the HWI inequality \cite[Proposition~3.8, (3.15)]{HM14} in both
orders and \eqref{inputsEq} give
\begin{equation}\label{u:hwi}
 \left|\frac1N\cH(F_t^N\mid M^{\otimes N})-\cH(f_t\mid M)\right|
 \le\sqrt{\frac{I_1(f_0)}N}\,\bW_2(F_t^N,f_t^{\otimes N}).
\end{equation}
Conversely, by the triangle inequality through $M^{\otimes N}$ and
Talagrand's inequality \cite[Theorem~1.6(b)]{GLRT},
\[
 \bW_2^2(F_t^N,f_t^{\otimes N})
 \le 4\cH(F_t^N\mid M^{\otimes N})+4N\cH(f_t\mid M).
\]
Combining these two bounds with \eqref{u:match} proves the lemma.
\end{proof}

\subsection{The Boltzmann solution at positive times}

\begin{lem}[Regularity of the Boltzmann solution]\label{u:balance}
The solution $f$ is classical and strictly positive for $t>0$. Moreover,  for all $0\le s\le t$,
\begin{equation}\label{u:strong}
 f_t-f_s=\int_s^t\tQ(f_u,f_u)\,\ud u
 \qquad\text{in }L^1_2,
\end{equation}

\end{lem}

\begin{proof}

By \eqref{eq:kernel}, \eqref{eq:omega-inc} and
\cite[Proposition~9.3]{IMBERT24}, we have $\Lambda_b>3>\frac{\gamma^2}{4}.$
Since symmetrization of $b$ leaves both $Q(f,f)$ and
the inequality \cite[(1.4)]{IMBERT24} unchanged, and
$\|\ip{\cdot}^qf_0\|_\infty<\infty$ for every $q>0$ by
\eqref{eq:data}, the first assertion follows from
\cite[Theorems~1.2, 1.6 and~2.1]{IMBERT24}
with angular exponent $\nu/2$, together with the uniqueness
result of \cite[Corollary~1.5(i)]{MR2398952}.

Indeed, by \eqref{eq:fold}, we may replace $\beta(\theta)$
in \eqref{eq:boltzmann} by
\[
 \frac{\theta^{-1-\nu}[\beta(\theta)+\beta(\pi-\theta)]}
      {\theta^{-1-\nu}+(\pi-\theta)^{-1-\nu}}
 \asymp\theta^{-1-\nu},\qquad 0<\theta<\pi,
\]
without changing the equation. Thus assumptions (A1)--(A4)
of \cite{MR2398952} follow from
\cite[Lemma~1.1(i),(iii)]{MR2398952}.
Moreover, by \eqref{wt:coef} and interpolation, both solutions
belong to $L^1([0,T],L^p)$ for some $p>3/(3+\gamma)$.

By \eqref{eq: inv3}, \eqref{wt:coef} and
Lemma~\ref{lem:weighted-response},
\[
 \int_0^T\|\tQ(f_u,f_u)\|_{L^1_2}\,\ud u
 \le C\int_0^T\widetilde M_{f_u}\,\ud u
 \le C(1+T).
\]
Hence \eqref{u:strong} follows from \eqref{eq:boltzmann}.

\end{proof}

\begin{lem}[Gaussian lower bound]\label{u:lower}
For every $\tau>0$ there is $C_\tau<\infty$ such that
\begin{equation}\label{u:low}
 f_t(v)\ge e^{-C_\tau\ip{v}^2}\qquad(t\ge\tau,\ v\in\rd).
\end{equation}
Under \eqref{u:initial-low}, this estimate holds for all $t\ge0$
with a single constant, for a.e.\ $v$.
\end{lem}
\begin{proof}
Fix $0<\tau\le1$ and $t\ge\tau$. Since
$-1<\gamma+\nu<1/2$, Lemma~\ref{lem:bounds} gives
\[
 \sup_{s\ge0,\,|v|\le32}\int_{\rd}|v-w|^{\gamma+\nu}f_s(w)\,\ud w
 \le C\sup_{s\ge0,\,v\in\rd}\int_{\rd}
 (1+|w|^2+|v-w|^{-2})f_s(w)\,\ud w\le C .
\]
By Lemma~\ref{u:balance} and \eqref{eq: inv3}, we may apply
Silvestre \cite[Theorems~1.4 and 6.1]{Silvestre16} on
$[t-\tau/2,t-\tau/4]$ with radius $16$. Thus
$\inf_{|v|\le1}f_{t-\tau/4}(v)\ge c_\tau>0$.
This bound holds at every spatial point by homogeneity. Moreover,
\[
 \max\{2,\gamma+\nu\}=2,\qquad
 3>\frac{3}{3+\gamma+\nu},\qquad \sup_{s\ge0}\|f_s\|_3<\infty .
\]
Hence (1.2) and Definition~1.1 of \cite{HST20} hold with angular
exponent $\nu/2$. Applying Henderson, Snelson and Tarfulea
\cite[Theorem~1.2]{HST20} on $[t-\tau/4,t]$ yields
\[
 f_t(v)\ge c_\tau e^{-C_\tau|v|^2},\qquad t\ge\tau .
\]
Both intervals have length $\tau/4$ and all the bounds used at their
left endpoints are independent of $t$.

Assume now \eqref{u:initial-low}. On $[0,1]$ we write
\[
 \phi_t(v)=e^{-A(t)\ip{v}^2},\qquad A(t)=A(0)e^{Kt},\qquad
 A(0)\ge\max\{a_0^{-1},-\log a_0\}.
\]
Thus $\phi_0\le f_0$. With $h=\tan(\theta/2)\Gamma(v-v_*,\varphi)$,
Jensen's inequality and $\operatorname{av}_\varphi h=0$ give
\[
 \operatorname{av}_\varphi\phi_t(v+h)
 \ge \phi_t(v)e^{-A(t)r^2\tan^2(\theta/2)} .
\]
By the change of variables in Lemma~\ref{lem:weighted-response},
$\cos^{-3-\gamma}(\theta/2)\ge1$ and Lemma~\ref{lem:bounds},
\[
 \tQ_\theta(\phi_t,f_t)(v)
 \ge -CA(t)\theta^2\phi_t(v)\int r^{\gamma+2}f_t(v_*)\,\ud v_*
 \ge -CA(t)\theta^2\ip{v}^2\phi_t(v) .
\]
Since $\int_0^{\pi/2}\theta^2\widetilde\beta(\theta)\,\ud\theta<\infty$,
we can choose $K$ so that $\partial_t\phi_t\le\tQ(\phi_t,f_t)$.

For $g_t=\phi_t-f_t$, the weak formula at fixed $\theta$ gives
$\int_{\{g_t>0\}}\tQ_\theta(g_t,f_t)\,\ud v\le0$, since
\[
 g_t(v)\big[\indiq_{\{g_t(v')>0\}}-\indiq_{\{g_t(v)>0\}}\big]\le0 .
\]
Indeed $\iint r^\gamma|g_t(v)| f_t(v_*)\,\ud v\,\ud v_*
\le C(\|g_t\|_1+\|g_t\|_p)$ for $p>3/(3+\gamma)$ as in
Section~\ref{sec:weighted}. By \eqref{wt:coef} and
Lemma~\ref{lem:weighted-response} the angular average is integrable
in $\theta$ and $t$. Applying the chain rule to \eqref{u:strong} gives
\[
 \|(g_t)_+\|_1\le\|(g_0)_+\|_1+
 \int_0^t\int_{\{g_s>0\}}\tQ(g_s,f_s)\,\ud v\,\ud s\le0.
\]
Thus $f_t\ge e^{-A(0)e^K\ip{v}^2}$ on $[0,1]$, which completes
the proof with $\tau=1$.
\end{proof}

\subsection{Convergence to equilibrium and the uniform estimate}

For a density $G$ on $\R^6$ we write
\[
 D_B(G)=\frac14\iiint B(r,\ell\cdot\sigma)
 \mathcal J(G(v,v_*),G(v',v_*'))\,\ud\sigma\,\ud v_*\,\ud v ,
\]
where $\mathcal J(x,y)=(x-y)(\log x-\log y)$ for $x,y>0$,
$\mathcal J(0,0)=0$ and $\mathcal J(x,y)=+\infty$ when exactly one
argument vanishes.
For $D_{1+r^2}$ and similar expressions the angular measure is
$\ud\sigma$.

\begin{lem}[Convergence to the Maxwellian]\label{u:relax}
For $\kappa=2/(4-\gamma)$ we have
\begin{equation}\label{u:decay}
 \cH(f_t\mid M)\le C e^{-ct^\kappa},\qquad t\ge0 .
\end{equation}
\end{lem}
\begin{proof}
On each interval $[s,t]\subset[1,\infty)$, by \cite[Theorem 2.1]{IMBERT24}
and~\eqref{u:low} give $|\log f_u(v)|\le C_{s,t}\ip{v}^2$.
Hence \eqref{u:strong} and the chain rule yield
\begin{equation}\label{u:H}
 \cH(f_t\mid M)-\cH(f_s\mid M)
 =\int_s^t\int_{\rd}\tQ(f_u,f_u)\log f_u\,\ud v\,\ud u
 =-\int_s^t D_B(f_u^{\otimes2})\,\ud u .
\end{equation}

By \eqref{eq: inv3}, the mass, momentum and energy are $1,0,3$
and $\cH(f_t\mid M)\le\cH(f_0\mid M)<\infty$.
Villani's inequality \cite[Theorem~2.1]{Villani03} in the form
of Carlen, Carvalho and Lu \cite[Lemma~7.3 and (7.10)]{CCL09}
therefore gives, uniformly for $t\ge1$,
\begin{equation}\label{u:villani}
 c\,\cH(f_t\mid M)\le D_{1+r^2}(f_t^{\otimes2}),
\end{equation}
where $D_{1+r^2}$ is $D_B$ with $B=1+|v-v_*|^2$ and we simply write $r=|v-v_*|.$
Fix $t\ge1$. On $\{f_t(v)f_t(v_*)\ge f_t(v')f_t(v_*')\}$,
Lemma~\ref{u:lower} and conservation of energy give
\begin{align*}
 &\mathcal J\big(f_t(v)f_t(v_*),f_t(v')f_t(v_*')\big)\\
 &\quad\le f_t(v)f_t(v_*)\big[\log^+f_t(v)+\log^+f_t(v_*)
                    +\log^-f_t(v')+\log^-f_t(v_*')\big]\\
 &\quad\le C f_t(v)f_t(v_*)\big[\log^+f_t(v)+\log^+f_t(v_*)
                    +\ip{v}^2+\ip{v_*}^2\big].
\end{align*}
On the complementary set we interchange $\ell$ and $\sigma$.
For $a=\alpha/8$ with $\alpha$ as in Proposition~\ref{wt:mq}, we obtain from
\eqref{u:l3} and Cauchy--Schwarz
\begin{align*}
 D_{(1+r^2)e^{ar^2}}(f_t^{\otimes2})
 &\le C\left(\iint (1+r^2)^2 e^{2ar^2} f_t(v)f_t(v_*)
                       \,\ud v\,\ud v_*\right)^{1/2}\\
 &\quad{}\times\left(\int f_t(v)
               \big[\log^+f_t(v)+\ip{v}^2\big]^2\,\ud v\right)^{1/2}
 \le C ,
\end{align*}
since $r^2\le2(|v|^2+|v_*|^2)$ and $(\log^+ x)^2\le Cx^2$.
We notice that  $\inf_{0<\theta\le\pi}b(\cos\theta)>0$.
Splitting at $r=R\ge1$ as in \cite[(A.4)--(A.5)]{GH26}, we find
\begin{equation}\label{u:weak}
 \begin{aligned}
 \cH(f_t\mid M)
 &\le C R^{2-\gamma}D_B(f_t^{\otimes2})
      +C e^{-aR^2}D_{(1+r^2)e^{ar^2}}(f_t^{\otimes2})\\
 &\le C R^{2-\gamma}D_B(f_t^{\otimes2})+C e^{-aR^2}.
 \end{aligned}
\end{equation}
For fixed $R$, \eqref{u:H} and \eqref{u:weak} give
\[
 \cH(f_t\mid M)\le
 e^{-c(t-1)R^{\gamma-2}}\cH(f_1\mid M)+Ce^{-aR^2}.
\]
Taking $R=t^{1/(4-\gamma)}$ for $t\ge2$ and using
\eqref{eq: inv3} for $0\le t\le2$ proves \eqref{u:decay}.
\end{proof}

\begin{proof}[Proof of Theorem~\ref{thm:uniform-kac}]
\firststep{Step 1. Uniform estimate for the empirical measure}
We first show that for $0\le s\le t$,
\begin{equation}\label{u:HN}
 \cH(F_t^N\mid M^{\otimes N})\le\cH(F_s^N\mid M^{\otimes N}).
\end{equation}

By \eqref{eq: master}, \eqref{wt:absB}, Cauchy--Schwarz
and Lemma~\ref{lem:bounds},
\begin{align*}
 \|\partial_t F_t^N\|_1
 &\le\frac1N\sum_{i<j}
 \int |v_i-v_j|^\gamma|\cB^{ij}F_t^N|\,\ud\bv\\
 &\le\frac CN\sum_{i<j}\ca D_{ij}(F_t^N)^{1/2}.
\end{align*}
Hence, by \eqref{eq:L12-angular-sobolev},
$F^N\in W^{1,1}([0,T],L^1(\R^{3N}))$ for every $T>0$.

We consider convex function $\Phi=x\log x-x+1$. 
By the chain rule and \eqref{eq: master}, for a.e.\ $t>0$,
\begin{align*}
 &\frac{\ud}{\ud t}
 \int M^{\otimes N}\Phi\left(
       \frac{F_t^N}{M^{\otimes N}}\right)\ud\bv\\
 &\quad=\frac1N\sum_{i<j}\int |v_i-v_j|^\gamma
 \Phi'\left(\frac{F_t^N}{M^{\otimes N}}\right)
 \cB^{ij}F_t^N\,\ud\bv.
\end{align*}
Since $M^{\otimes N}(\bv^{ij,\sigma})=M^{\otimes N}(\bv)$,
by the self-adjointness of $\cB^{ij}$,
\begin{align*}
 &\frac{\ud}{\ud t}
 \int M^{\otimes N}\Phi\left(
       \frac{F_t^N}{M^{\otimes N}}\right)\ud\bv\\
 &=-\frac1{2N}\sum_{i<j}
 \int_{\R^{3N}}\int_{\Sp^2}
 B(|v_i-v_j|,\ell_{ij}\cdot\sigma)\\
 &\qquad\times
 [F_t^N(\bv^{ij,\sigma})-F_t^N(\bv)]\\
 &\qquad\times\left[
 \Phi'\left(\frac{F_t^N(\bv^{ij,\sigma})}
 {M^{\otimes N}(\bv)}\right)
 -\Phi'\left(\frac{F_t^N(\bv)}
 {M^{\otimes N}(\bv)}\right)\right]
 \ud\sigma\,\ud\bv
 \le0.
\end{align*}

Integrating over $[s,t]$  proves \eqref{u:HN}.

Following \cite[proof of Theorem~1.5]{FW26}, we apply
Theorem~\ref{thm:local-weighted-kac} up to time
\[
 S_N=1+\frac{\log N}{2A(5+\nu)},
\]
where $A\ge1$ is the constant in \eqref{eq:weighted-rate}. We obtain
\begin{equation}\label{u:short}
 \sup_{0\le t\le S_N}\E[\cW_2^2(\mu_{\bV_t},f_t)]
 \le A e^{A S_N}N^{-1/(5+\nu)}
 \le C N^{-1/[2(5+\nu)]}.
\end{equation}
For $t\ge S_N$, \eqref{u:back}, \eqref{u:HN} and \eqref{u:H} give
\begin{equation}\label{u:late}
 \begin{aligned}
 \E[\cW_2^2(\mu_{\bV_t},f_t)]
 &\le 8\left[\frac1N\cH(F_{S_N}^N\mid M^{\otimes N})
                  +\cH(f_{S_N}\mid M)\right]+CN^{-1/2}\\
 &\le C e^{-c S_N^\kappa}+C N^{-1/[4(5+\nu)]}
 \end{aligned}
\end{equation}
by \eqref{u:moll}, \eqref{u:decay} and \eqref{u:short}.
Since $S_N\ge c\log N$ and $0<\kappa<1$, another application of
\eqref{u:moll} yields
\[
 \sup_{t\ge0}\left[\E[\cW_2^2(\mu_{\bV_t},f_t)]
 +\left|\frac1N\cH(F_t^N\mid M^{\otimes N})-\cH(f_t\mid M)\right|\right]
 \le Ce^{-c(\log N)^\kappa}.
\]

\step{Step 2. Relative entropy with respect to $f_t^{\otimes N}$}
By \eqref{u:l3} and \eqref{inputsEq},
$\|\nabla F_t^{N:1}\|_1+\|\nabla f_t\|_1\le 2\sqrt{I_1(f_0)}$.
Since $\E\mu_{\bV_t}=F_t^{N:1}$ and
$\|\nabla\psi_\varepsilon\|_1=C/\sqrt\varepsilon$ in \eqref{nota:psi},
the $L^1$ translation estimate gives
\begin{align*}
 \|F_t^{N:1}-f_t\|_1
 &\le C\sqrt\varepsilon+
       \E[\|\mu^\varepsilon_{\bV_t}-f_t*\psi_\varepsilon\|_1]\\
 &\le C\sqrt\varepsilon+\frac C{\sqrt\varepsilon}
        \E[\cW_2^2(\mu_{\bV_t},f_t)]^{1/2}.
\end{align*}
In the last line we integrated
$\|\psi_\varepsilon(\cdot-v)-\psi_\varepsilon(\cdot-w)\|_1
\le C|v-w|/\sqrt\varepsilon$ against an optimal coupling.
Minimizing in $\varepsilon$ and using Step~1 yields
\[
 \sup_{t\ge0}\|F_t^{N:1}-f_t\|_1\le C e^{-c(\log N)^\kappa}.
\]
For $t\ge1$, and also for $0<t<1$ under \eqref{u:initial-low},
Lemma~\ref{u:lower}, $(\log^+ x)^2\le Cx$, \eqref{u:l3} and
Proposition~\ref{wt:mq} imply
\[
 \int (F_t^{N:1}+f_t)|\log f_t|^2\,\ud v
 \le C\int(F_t^{N:1}+f_t)(f_t+\ip{v}^4)\,\ud v\le C .
\]
Thus Cauchy--Schwarz gives
\[
 \int |F_t^{N:1}-f_t|\,|\log f_t|\,\ud v
 \le C\|F_t^{N:1}-f_t\|_1^{1/2}\le Ce^{-c(\log N)^\kappa}.
\]
Finally $f_t>0$ a.e.\ by \eqref{u:low}, and
$\int(F_t^{N:1}-f_t)\log M\,\ud v=0$ by energy conservation.
Exchangeability and Step~1 yield
\begin{equation}\label{u:ref}
 \begin{aligned}
 \frac1N\cH(F_t^N\mid f_t^{\otimes N})
 &=\frac1N\cH(F_t^N\mid M^{\otimes N})-\cH(f_t\mid M)
    +\int(f_t-F_t^{N:1})\log f_t\,\ud v\\
 &\le Ce^{-c(\log N)^\kappa}.
 \end{aligned}
\end{equation}
Since $F_0^N=f_0^{\otimes N}$, this proves \eqref{u:mainrate}.
\end{proof}

\appendix

\section{Propagation of Gaussian moments}
For the spatially homogeneous Boltzmann equation with hard
potentials without angular cutoff, Fournier \cite{Fou21}
established the uniform-in-time propagation of exponential
moments, including Gaussian moments.
Here we consider soft potentials and seek estimates at the
particle level that are uniform in both $N$ and $t$.

\subsection{Main idea of the proof}

The main difficulty in proving \eqref{u:exp} comes from the correlations between the particles. Indeed, by conservation of energy $ e^{|v_i'|^2}\le e^{|v_i|^2}e^{|v_j|^2},$
so that the estimate of the Gaussian moment of one particle involves the joint Gaussian moment of two particles. More generally, for $I\subset\{1,\ldots,N\}$, $i\in I$ and $j\notin I$,
\[
 e^{|v_i'|^2+\sum_{l\in I\setminus\{i\}}|v_l|^2}
 \le e^{\sum_{l\in I\cup\{j\}}|v_l|^2}.
\]
Thus the estimate of a joint Gaussian moment of $k$ particles involves that of $k+1$ particles.

Our approach is related in spirit to the cumulant hierarchy method of Lukkarinen and Vuoksenmaa \cite{LV24}, who study the generation of chaos through the evolution of the joint cumulants of the particle energies in the stochastic Kac model. Here we work directly with the joint exponential moments and estimate simultaneously all orders of the hierarchy by introducing suitable positive weights. The main point is to choose these weights so that the contributions arising from the interactions between successive orders can be absorbed by the dissipation.

After a suitable rescaling of the velocities, we work on the invariant set
\[
 \mathcal A=\left\{\sum_{i=1}^N|v_i|^2\le\zeta N\right\},
\]
where $\zeta>0$ is sufficiently small. The contribution of $\mathcal A^c$ is controlled by conservation of energy and the Gaussian upper bound on $f_0$. On $\mathcal A$, most particles have small velocities. Collisions between a particle with large velocity and a particle with small velocity yield a negative contribution of order $\ip{v_i}^{\gamma+\nu}e^{|v_i|^2}$. This suggests introducing, for each $I\subset\{1,\ldots,N\}$,
\[
 E_I=\sum_{i\in I}|v_i|^2,\qquad D_I=\sum_{i\in I}\ip{v_i}^{\gamma+\nu},\qquad
 \Phi_I=\left(\frac{\eta}{N}\right)^{|I|}c_I e^{E_I}h_t(E_I),
\]
and controlling the positive contributions by the dissipation associated with $D_I\Phi_I$.

The choice of $c_I$ is motivated by the combinatorial structure of the hierarchy. When $\gamma+\nu\ge0$, we have $D_I\ge |I|$, and the coefficients $ c_I=\frac{|I|!}{2^{|I|-1}}$
suffice to compensate for the number of ways of adding or removing an index. Moreover, the factorial growth of $c_I$ is compensated by the factor $(\eta/N)^{|I|}$, since
\[
 \sum_{k=1}^N\binom Nk k!\left(\frac{\eta}{N}\right)^k
 \le\sum_{k=1}^N\eta^k\le\frac{\eta}{1-\eta},\qquad 0<\eta<1.
\]

When $\gamma+\nu<0$, the dissipation degenerates at large velocities, and the same choice of coefficients is no longer sufficient. We therefore introduce
\[
 \beta_0=(-\gamma-\nu)_+,\qquad w_i=(4+|v_i|^2)^{-\beta_0/2},
\]
and define
\[
 c_I=\sum_{(i_1,\ldots,i_k)}\prod_{l=1}^{k-1}(w_{i_l}^{-1}+w_{i_{l+1}}^{-1})^{-1},
 \qquad k=|I|,
\]
where the sum is taken over all orderings of $I$, with $c_\emptyset=c_{\{i\}}=1$. Equivalently, $c_I$ is obtained by summing the products of the edge weights over all oriented paths visiting each element of $I$ exactly once. When $\beta_0=0$, this reduces to the preceding choice $c_I=k!/2^{k-1}$.

For $j\notin I$, we write $Ij=I\cup\{j\}$. This construction
allows us to add an index with the bound
\[
 c_{Ij}\le 2D_Ic_I,\qquad I\ne\emptyset,\quad j\notin I,
\]
and to remove an index with large velocity at a cost controlled by
\[
 \sum_{\substack{j\in I\\|v_j|>L}}\ip{v_j}^{-\nu}D_{I\setminus\{j\}}c_{I\setminus\{j\}}
 \le CL^{\beta_0-\nu}D_Ic_I.
\]
Since $\beta_0<\nu$, the latter contribution can be absorbed by the dissipation for $L$ sufficiently large. Moreover, each index occurs in at most two factors in each product defining $c_I$, which allows us to control the collision increments of $c_I$ uniformly in $|I|$.

Another difficulty is to obtain estimates uniform in time. In particular, when $\gamma+\nu<0$, the dissipation does not directly control the Gaussian moment at large velocities. For an arbitrary $T>0$, we introduce the time-dependent weight
\[
 h_t(s)=\frac{4+s}{4+s+\rho^2(T-t)^2},\qquad 0\le t\le T.
\]
Since $\gamma+\nu>-1$, for every $I\ne\emptyset$,
\[
 0\le\frac{\partial_t h_t(E_I)}{h_t(E_I)}
 \le\frac{\rho}{\sqrt{4+E_I}}\le\rho D_I.
\]
Thus the contribution of the time derivative can be absorbed by the dissipation for $\rho$ sufficiently small. Furthermore,
\[
 h_T(s)=1,\qquad \int_0^T h_t(0)\,\ud t
 =\frac2\rho\arctan\frac{\rho T}{2}\le\frac{\pi}{\rho}.
\]

Combining these estimates, we shall prove that, with $U(t)$ and $\mathcal D(t)$ defined below (see Lemma \ref{lem: U Dt}),
\[
 U'(t)+c\mathcal D(t)\le Ch_t(0),\qquad 0\le t\le T.
\]
Since the initial velocities are independent, the Gaussian upper bound on $f_0$ and the estimate $c_I\le |I|!$ yield $U(0)\le C$ for $\eta$ sufficiently small. Consequently,
\[
 U(T)+c\int_0^T\mathcal D(t)\,\ud t
 \le U(0)+C\int_0^T h_t(0)\,\ud t\le C,
\]
where $C$ is independent of $N$ and $T$. Retaining only the terms with $|I|=1$ and using exchangeability then yields \eqref{u:exp}.

\subsection{Auxiliary lemmas}

\begin{lem}
    For any $0<\zeta\le 1, $  there exists a sufficiently small \(a>0\)  depending on $\zeta$, such that
\begin{equation}\label{gm:complement}
 \E[e^{a|V_t^1|^2}\indiq_{\{a\sum_i|V_t^i|^2>\zeta N\}}] \le 1.
\end{equation}
\end{lem}
\begin{proof}
    The proof is immediate by conservation of energy, 
    \begin{align*}
    \E[e^{a|V_t^1|^2}\indiq_{\{a\sum_i|V_t^i|^2>\zeta N\}}] \le \E[e^{a\sum_{i=1}^N|V_t^i|^2}\indiq_{\{a\sum_i|V_t^i|^2>\zeta N\}}]\\
    =\E[e^{a\sum_{i=1}^N|V_0^i|^2}\indiq_{\{a\sum_i|V_0^i|^2>\zeta N\}}]
 \le\left(e^{-\zeta}\int e^{2a|v|^2}f_0(v)\,\ud v\right)^N\le1 .
    \end{align*}
\end{proof}

\begin{lem}
  For $\emptyset\ne I\subset\{1,\ldots,N\}$  and $L\ge1$,
\begin{align}
 c w_j^2\sum_{i\in I}w_i
 &\le c_{Ij}/c_I\le2\sum_{i\in I}w_i\le2D_I,\quad j\notin I,\label{gm:insert}\\
 \sum_{\substack{j\in I\\ |v_j|>L}}\ip{v_j}^{-\nu}
 D_{I\setminus\{j\}}c_{I\setminus\{j\}}
 &\le CL^{\beta_0-\nu}D_I c_I ,\label{gm:remove}
\end{align}
where $\beta_0=(-\gamma-\nu)_+=(\nu-1)_+,$ $D_I=\sum_{i\in I}\ip{v_i}^{\gamma+\nu},$ $w_i=(4+|v_i|^2)^{-\beta_0/2}$ and $c_I=\sum_{(i_1,\ldots,i_k)}
 \prod_{l=1}^{k-1}(w_{i_l}^{-1}+w_{i_{l+1}}^{-1})^{-1},
 \ c_\emptyset=c_{\{i\}}=1 $
    
\end{lem}

\begin{proof}
To prove \eqref{gm:insert}, fix an ordering $(i_1,\ldots,i_k)$ of $I$
and write $w_{i_0}=w_{i_{k+1}}=0$ for convenience.
Inserting $j$ between $i_l$ and $i_{l+1}$, $0\le l\le k$, and we write $c_{Ij}$ as
\begin{align*}
c_{Ij}
&=\sum_{(i_1,\ldots,i_k)}\Big[
\prod_{r=1}^{k-1}
(w_{i_r}^{-1}+w_{i_{r+1}}^{-1})^{-1}\times\sum_{l=0}^{k}
\frac{(w_{i_l}+w_{i_{l+1}})w_j^2}
{(w_{i_l}+w_j)(w_{i_{l+1}}+w_j)}\Big].
\end{align*}
Since $0<w_i\le1$, we have
\[
 \frac{w_j^2}{4}(w_{i_l}+w_{i_{l+1}})
 \le
 \frac{(w_{i_l}+w_{i_{l+1}})w_j^2}
 {(w_{i_l}+w_j)(w_{i_{l+1}}+w_j)}
 \le w_{i_l}+w_{i_{l+1}}.
\]
Observing that $ \sum_{l=0}^k(w_{i_l}+w_{i_{l+1}})
 =2\sum_{i\in I}w_i$.
and that every ordering of $Ij$ is obtained exactly once, we deduce
\[
 \frac{w_j^2}{2}\sum_{i\in I}w_i
 \le\frac{c_{Ij}}{c_I}
 \le2\sum_{i\in I}w_i\le2D_I,
\]
where we used $w_i\le\ip{v_i}^{-\beta_0}
\le\ip{v_i}^{\gamma+\nu}$.   
We next prove \eqref{gm:remove}. We may assume $|I|\ge2$ since
$D_\emptyset=0$. For $R=2^n$, $n\ge0$, suppose that
\[
 m=\#\{j\in I:R\le\ip{v_j}<2R\}\ge1.
\]
We claim that for each such $j$,
\begin{equation}\label{gm:dyadic}
 D_Ic_I\ge cmR^{-\beta_0}
 D_{I\setminus\{j\}}c_{I\setminus\{j\}}.
\end{equation}
Indeed, fix an ordering of $I\setminus\{j\}$.

If $m\ge2$, there are $m-1$ distinct positions immediately
following another index of the same group. At each such position,
$w_{i_l}\asymp w_j\asymp R^{-\beta_0}$, so that
\[
 \frac{(w_{i_l}+w_{i_{l+1}})w_j^2}
 {(w_{i_l}+w_j)(w_{i_{l+1}}+w_j)}
 \ge cw_j\ge cR^{-\beta_0}.
\]
Summing over these positions and all orderings gives
\[
 c_I\ge c(m-1)R^{-\beta_0}c_{I\setminus\{j\}}
 \ge cmR^{-\beta_0}c_{I\setminus\{j\}},
\]
which implies \eqref{gm:dyadic} since
$D_I\ge D_{I\setminus\{j\}}$.

If $m=1$ and some other weight is at least $w_j$, there exists
$l$ such that $w_{i_l}\ge w_j\ge w_{i_{l+1}}$, allowing the
zero weight at the right endpoint. Hence
\[
 \frac{(w_{i_l}+w_{i_{l+1}})w_j^2}
 {(w_{i_l}+w_j)(w_{i_{l+1}}+w_j)}
 \ge\frac{w_{i_l}w_j^2}{4w_{i_l}w_j}
 =\frac{w_j}{4}\ge cR^{-\beta_0},
\]
and the same conclusion follows.

Finally, if $w_i<w_j$ for all $i\in I\setminus\{j\}$, then
$\beta_0>0$, $\gamma+\nu=-\beta_0$ and
\[
 \frac{(w_{i_l}+w_{i_{l+1}})w_j^2}
 {(w_{i_l}+w_j)(w_{i_{l+1}}+w_j)}
 \ge\frac14(w_{i_l}+w_{i_{l+1}}).
\]
Summing over all insertion positions yields
\[
 \frac{c_I}{c_{I\setminus\{j\}}}
 \ge\frac12\sum_{i\in I\setminus\{j\}}w_i
 \ge cD_{I\setminus\{j\}}.
\]
Since $D_I\ge\ip{v_j}^{-\beta_0}\ge cR^{-\beta_0}$,
this proves \eqref{gm:dyadic} also in this case.

Consequently, by \eqref{gm:dyadic},
\begin{align*}
 &\sum_{\substack{j\in I\\R\le\ip{v_j}<2R}}
 \ip{v_j}^{-\nu}D_{I\setminus\{j\}}c_{I\setminus\{j\}}\le
 \sum_{\substack{j\in I\\R\le\ip{v_j}<2R}}
 \frac{C}{m}R^{\beta_0-\nu}D_Ic_I
 =CR^{\beta_0-\nu}D_Ic_I .
\end{align*}
Summing over dyadic $R>L/2$ gives \eqref{gm:remove}, since $\sum_{\substack{R=2^n\\R>L/2}}R^{\beta_0-\nu}
 \le CL^{\beta_0-\nu}.$ and $\nu-\beta_0=\min\{\nu,1\}>0.$
\end{proof}

For $0<\rho<1/8$, $0<\eta\le1$, $0\le t\le T$, $I\subset\{1,\ldots,N\}$ we define functions
\begin{align}\label{def: h PHI}
     h_t(s)=\frac{4+s}{4+s+\rho^2(T-t)^2},\quad
 p_k=1+\frac{k+1}{2N},\quad \Phi_I=(\eta/N)^k c_I e^{E_I}h_t(E_I),
\end{align}
where $E_I=\sum_{i\in I}|v_i|^2.$

Choose a centered Maxwellian $M$ with $f_0\le CM$ and write $\pi= M^{\otimes N},$
$g=g_t=1+F_t^N/\pi$.
$g_t^{1/(2N)}
\le (1+C^N)^{1/(2N)}
\le C_*$ since $F_t^N\le C^NM^{\otimes N}$.

Let $a>0$ be sufficiently small, to be fixed below.
By the homogeneity of the collision kernel,
\[
 \widetilde{\bV}_t=\sqrt a\,\bV_{a^{\gamma/2}t}
\]
is again a Kac particle system with collision kernel $B$
and initial density
\[
 \widetilde f_0(v)=a^{-3/2}f_0(v/\sqrt a).
\]
Writing $\widetilde M(v)=a^{-3/2}M(v/\sqrt a)$, we have
$\widetilde f_0\le C\widetilde M$, so that the preceding
bound on $g_t^{1/(2N)}$ holds with the same constant $C_*$,
independently of $a$.
For simplicity, we omit the tildes in the sequel.

\begin{lem}\label{lem: U Dt}
Let $0<\zeta\le1$ and consider the set $\mathcal A=\{\sum_i|v_i|^2\le\zeta N\},\ $ then we have the following inequality    \begin{equation}\label{gm:chain}
 U'(t)\le\rho\mathcal D(t)+C\rho h_t(0)
 +\frac1N\sum_{i<j}\int_{\mathcal A}|v_i-v_j|^\gamma
 \sum_I p_k\Phi_Ig^{p_k-1}\cB^{ij}g\,\ud\pi,
\end{equation}
where $ U(t)=\int_{\mathcal A}\sum_I
       \Phi_I g_t^{p_{|I|}}\,\ud\pi,
 \
 \mathcal D(t)=\int_{\mathcal A}\sum_I
       D_I\Phi_I g_t^{p_{|I|}}\,\ud\pi$.
\end{lem}
\begin{proof}
    By definition, we also have $\partial_tg_t=\frac1N\sum_{i<j}|v_i-v_j|^\gamma\cB^{ij}g_t,$ 
the chain rule and Fubini's theorem give, 
\begin{align*}
 U'(t)
 &=\int_{\mathcal A}\sum_I
 \left[(\partial_t\Phi_I)g^{p_k}
       +p_k\Phi_Ig^{p_k-1}\partial_tg\right]\ud\pi\\
 &=\int_{\mathcal A}\sum_I(\partial_t\Phi_I)g^{p_k}\,\ud\pi\\
&\quad+\frac1N\sum_{i<j}\int_{\mathcal A}|v_i-v_j|^\gamma
 \sum_I p_k\Phi_Ig^{p_k-1}\cB^{ij}g\,\ud\pi.
\end{align*}
We notice, when $I\ne\emptyset$,
\begin{align*}
    \partial_t\Phi_I
 =\Phi_I\frac{\partial_t h_t(E_I)}{h_t(E_I)}
 =\Phi_I\frac{2\rho^2(T-t)}
 {4+E_I+\rho^2(T-t)^2}
 \le\frac{\rho\Phi_I}{\sqrt{4+E_I}}\le \rho D_I\Phi_I.
\end{align*}

Consequently,
\[
 \int_{\mathcal A}\sum_{I\ne\emptyset}
 (\partial_t\Phi_I)g^{p_k}\,\ud\pi
 \le\rho\mathcal D(t).
\]
For $I=\emptyset$, we have $\Phi_\emptyset=h_t(0)$,
$p_0=1+1/(2N)$ and
\[
 \int_{\mathcal A}g^{p_0}\,\ud\pi
 \le C_*\int g\,\ud\pi=2C_*.
\]
It follows that
\[
 \int_{\mathcal A}(\partial_t\Phi_\emptyset)g^{p_0}\,\ud\pi
 \le\frac{\rho}{2}h_t(0)
 \int_{\mathcal A}g^{p_0}\,\ud\pi
 \le C_*\rho h_t(0).
\]
Combining the above estimates yields \eqref{gm:chain}.
\end{proof}

\begin{lem}[Small relative velocities]
Recall the definitions in \eqref{def: h PHI}. For
$I\subset\{1,\ldots,N\}$, we write $k=|I|$, $Ii=I\cup\{i\}$ and
$Iij=Ii\cup\{j\}$. Then
   \begin{equation}\label{gm:small}
\begin{aligned}
 &\frac1N\sum_{i<j}
 \sum_{I\cap\{i,j\}=\emptyset}
 \int_{\mathcal A}|v_i-v_j|^\gamma\cB^{ij}g
 \Big[
 \indiq_{\{|v_i-v_j|<\rho\}}p_{k+2}\Phi_{Iij}g^{p_{k+2}-1}\\
 &\qquad+\indiq_{\{|v_i-v_j|<\rho (1+|v_i|^2+|v_j|^2)^{-6}\}}
 \big(p_k\Phi_Ig^{p_k-1}
 +p_{k+1}(\Phi_{Ii}+\Phi_{Ij})g^{p_{k+1}-1}\big)
 \Big]\,\ud\pi\\
 &\quad\le C\rho^{4+\gamma}\mathcal D(t),
\end{aligned}
\end{equation}

\end{lem}
\begin{proof}
    Fix $i<j$, we simply write $ r=|v_i-v_j|,\  W=1+|v_i|^2+|v_j|^2.$

\smallskip
{\bf Step 1: Estimates of the collision increments.}
For any function $\Phi$, we write
$\Delta\Phi=\Phi(\bv^{ij,\sigma})-\Phi(\bv)=\Phi'-\Phi$.

Assuming $|v_i|\ge|v_j|$ in the pointwise estimates,
since $|\Gamma(v_i-v_j,\varphi)|=r$ and
$\operatorname{av}_\varphi\Gamma(v_i-v_j,\varphi)=0$, we have
\begin{align*}
 \big||v_i|^2-|v_j|^2\big|
 &\le r(|v_i|+|v_j|)\le2r\ip{v_i},\\
 \big|\Delta|v_i|^2\big|
 &\le Cr\ip{v_i}\theta,\\
 \big|\operatorname{av}_\varphi\Delta|v_i|^2\big|
 &=\big||v_i|^2-|v_j|^2\big|\sin^2(\theta/2)
 \le Cr\ip{v_i}\theta^2.
\end{align*}
For $\Phi=\Phi_{Iij}$ or $\Phi=\Phi_{Ii}+\Phi_{Ij}$,
keeping all other velocities fixed, we regard $\Phi$ as a
symmetric function of $|v_i|^2$ and $|v_j|^2$. We write
\[
 P(s)=\Phi(s,W-1-s),\qquad 0\le s\le W-1.
\]
And we have
\[
 P(s)=P(W-1-s),\qquad P'\left(\frac{W-1}{2}\right)=0.
\]
Consequently,
\[
 |P'(|v_i|^2)|
 \le\frac12\big||v_i|^2-|v_j|^2\big|\sup|P''|
 \le r\ip{v_i}\sup|P''|.
\]
Taylor's formula gives
\[
 \left|\Delta P-P'(|v_i|^2)\Delta|v_i|^2\right|
 \le\frac12\big|\Delta|v_i|^2\big|^2\sup|P''|.
\]
It follows that
\begin{align}
 |\Delta P|
 &\le Cr^2\ip{v_i}^2\theta\sup|P''|,
 \label{gm:taylor1}\\
 |\operatorname{av}_\varphi\Delta P|
 &\le Cr^2\ip{v_i}^2\theta^2\sup|P''|,
 \label{gm:taylor2}
\end{align}
where the supremum is taken over the interval spanned by the
two incoming energies and all outgoing energies at angle $\theta$.

Recall that
\[
 (w_l^{-1}+w_m^{-1})^{-1}
 =\left[(4+|v_l|^2)^{\beta_0/2}
       +(4+|v_m|^2)^{\beta_0/2}\right]^{-1}.
\]
Writing $\partial_l=\partial/\partial |v_l|^2$, we have
\[
 \partial_l\log(w_l^{-1}+w_m^{-1})^{-1}
 =-\frac{\beta_0}{2(4+|v_l|^2)}
 \frac{w_l^{-1}}{w_l^{-1}+w_m^{-1}}.
\]
Since each index occurs in at most two factors in each product
defining $c_J$, differentiation yields, uniformly in $|J|$,
\begin{equation}\label{gm:der}
 |\partial_l c_J|\le\frac{Cc_J}{\ip{v_l}^2},
 \qquad
 |\partial_l\partial_m c_J|
 \le\frac{Cc_J}{\ip{v_l}^2\ip{v_m}^2}.
\end{equation}

For $r\le\ip{v_i}/4$, we have $\ip{v_i'}\asymp\ip{v_j'}\asymp\ip{v_j}\asymp\ip{v_i},
 \qquad E_{Iij}'=E_{Iij}.$

Hence, recall $\Phi$ in \eqref{def: h PHI}, by \eqref{gm:der},
\begin{align*}
 |(\partial_i-\partial_j)^2\Phi_{Iij}|
 &=\left(\frac{\eta}{N}\right)^{k+2}
 e^{E_{Iij}}h_t(E_{Iij})
 |(\partial_i-\partial_j)^2c_{Iij}|\\
 &\le C\ip{v_i}^{-4}\Phi_{Iij}.
\end{align*}
The same bound holds throughout the interval in
\eqref{gm:taylor1}--\eqref{gm:taylor2}, since changing the two
comparable weights affects at most four factors in each product.
Thus
\begin{equation}\label{gm:near-in}
 |\Delta\Phi_{Iij}|
 +\theta^{-1}|\operatorname{av}_\varphi\Delta\Phi_{Iij}|
 \le Cr^2\theta\ip{v_i}^{-2}\Phi_{Iij}.
\end{equation}

For $r<\rho W^{-6}$, we have
\[
 \big||v_i|^2-|v_j|^2\big|\le2r\ip{v_i}\le2\rho,
 \qquad
 \big|\Delta|v_i|^2\big|\le Cr\ip{v_i}\le C\rho .
\]
Moreover, direct differentiation gives
\[
 \frac{|h_t'(s)|}{h_t(s)}\le\frac1{4+s},
 \qquad
 \frac{|h_t''(s)|}{h_t(s)}\le\frac2{(4+s)^2}.
\]
By \eqref{gm:der} and the definition of $\Phi_{Ii}$ in \eqref{def: h PHI},
\[
 |\partial_i\Phi_{Ii}|+|\partial_i^2\Phi_{Ii}|
 \le C\Phi_{Ii},
 \qquad
 |\partial_j\Phi_{Ij}|+|\partial_j^2\Phi_{Ij}|
 \le C\Phi_{Ij}.
\]
Since the energies vary by at most $C\rho$, applying
\eqref{gm:taylor1} to the symmetric function $\Phi_{Ii}+\Phi_{Ij}$
yields
\begin{equation}\label{gm:near-out}
 |\Delta(\Phi_{Ii}+\Phi_{Ij})|
 \le Cr^2\theta\ip{v_i}^2(\Phi_{Ii}+\Phi_{Ij}).
\end{equation}

On the same region, for $I\ne\emptyset$, applying
\eqref{gm:insert} twice gives
\[
 \frac{c_{Ii}^2}{c_Ic_{Iij}}
 =\frac{c_{Ii}/c_I}{c_{Iij}/c_{Ii}}
 \le C\frac{\sum_{l\in I}w_l}
 {w_j^2\sum_{l\in Ii}w_l}
 \le Cw_j^{-2}.
\]
For $I=\emptyset$, the same estimate follows from
\[
 \frac{c_{\{i\}}^2}{c_\emptyset c_{\{i,j\}}}
 =\frac{w_i^{-1}+w_j^{-1}}2
 \le Cw_j^{-2},
\]
since $w_i\asymp w_j$. Consequently, by the monotonicity of $h_t$,
\begin{align*}
 \frac{\Phi_{Ii}^2}{\Phi_I\Phi_{Iij}}
 &=\frac{c_{Ii}^2}{c_Ic_{Iij}}
 e^{|v_i|^2-|v_j|^2}
 \frac{h_t(E_{Ii})^2}{h_t(E_I)h_t(E_{Iij})}\\
 &\le Cw_j^{-2}e^{2\rho}
 \frac{h_t(E_{Ii})}{h_t(E_I)}\\
 &\le Cw_j^{-2}
 \left(1+\frac{|v_i|^2}{4+E_I}\right)\\
 &\le C\ip{v_i}^{2+2\beta_0}
 \le C\ip{v_i}^4,
\end{align*}
where we used $\beta_0=(\nu-1)_+<1$. Interchanging $i,j$, we obtain
\begin{equation}\label{gm:quot}
 \frac{(\Phi_{Ii}+\Phi_{Ij})^2}{\Phi_I}
 \le C\ip{v_i}^4\Phi_{Iij},
 \qquad r<\rho W^{-6}.
\end{equation}
\smallskip
{\bf Step 2 Symmetrization and summation.}

Recall the definition of $g$ before \eqref{gm:chain},  on $\{g>g'\}$ and $1\le p\le 2$, we have
\[
 g^{p-1}-(g')^{p-1}
 =(p-1)\int_{g'}^g s^{p-2}\,\ud s
 \ge(p-1)g^{p-2}(g-g').
\]
Therefore,
\begin{align}
 &p(g-g')\big[\Phi'(g')^{p-1}-\Phi g^{p-1}\big]\notag\\
 &=p(g-g')\Delta\Phi(g')^{p-1}
 -p\Phi(g-g')\big[g^{p-1}-(g')^{p-1}\big]\notag\\
 &\le2(g-g')g^{p-1}|\Delta\Phi|
 -(p-1)\Phi g^{p-2}(g-g')^2.
 \label{gm:sym}
\end{align}

For fixed $i<j$ and $I\cap\{i,j\}=\emptyset$, we consider
the corresponding summand in \eqref{gm:small} and write
\begin{align*}
\Xi={}&\mathbf1_{\{r<\rho\}}
p_{k+2}\Phi_{Iij}g^{p_{k+2}-1}\\
&+\mathbf1_{\{r<\rho W^{-6}\}}
\Big[p_k\Phi_Ig^{p_k-1}
+p_{k+1}(\Phi_{Ii}+\Phi_{Ij})g^{p_{k+1}-1}\Big].
\end{align*}
Since \(r,W,\mathbf1_{\mathcal A}\) and the density of \(\pi\) are invariant under the exchange of \(\ell\) and \(\sigma\), we have
\[
\begin{aligned}
\frac1N\int_{\mathcal A}r^\gamma
\mathcal B^{ij}g\,\Xi\,\mathrm d\pi
&=\frac1{2N}\int_{\mathcal A}\int_{\mathbb S^2}
r^\gamma(g-g')(\Xi'-\Xi)
b(\ell\cdot\sigma)\,\mathrm d\sigma\,\mathrm d\pi\\
&=\frac1N\int_{\mathcal A}\int_{\mathbb S^2}
\mathbf1_{\{g>g'\}}r^\gamma(g-g')(\Xi'-\Xi)
b(\ell\cdot\sigma)\,\mathrm d\sigma\,\mathrm d\pi.
\end{aligned}
\]
On \(\{g>g'\}\), since \(\Delta\Phi_I=0\) when $I\cap\{i,j\}=\emptyset$, applying \(\eqref{gm:sym}\) to the three terms of \(\Xi\) gives
\[
\begin{aligned}
&(g-g')(\Xi'-\Xi)\\
&\le\mathbf1_{\{r<\rho\}}
\Big[
2(g-g')g^{p_{k+2}-1}|\Delta\Phi_{Iij}|\\
&\hspace{35mm}
-(p_{k+2}-1)\Phi_{Iij}g^{p_{k+2}-2}(g-g')^2
\Big]\\
&\quad+\mathbf1_{\{r<\rho W^{-6}\}}
\Big[
2(g-g')g^{p_{k+1}-1}
|\Delta(\Phi_{Ii}+\Phi_{Ij})|\\
&\hspace{35mm}
-(p_k-1)\Phi_Ig^{p_k-2}(g-g')^2
\Big].
\end{aligned}
\]

For $r<\rho$, applying \eqref{gm:sym} with
$\Phi=\Phi_{Iij}$ and taking $p=p_{k+2}=1+\frac{k+3}{2N}$, followed by Young's
inequality, gives
\begin{align*}
 &2(g-g')g^{p_{k+2}-1}|\Delta\Phi_{Iij}|
 -(p_{k+2}-1)\Phi_{Iij}g^{p_{k+2}-2}(g-g')^2\\
 &\qquad\le
 \frac{g^{p_{k+2}}}{p_{k+2}-1}
 \frac{|\Delta\Phi_{Iij}|^2}{\Phi_{Iij}}.
\end{align*}
For $r<\rho W^{-6}$, we apply \eqref{gm:sym} to
$\Phi_{Ii}+\Phi_{Ij}$ with $p=p_{k+1}$ and to $\Phi_I$
with $p=p_k$. Since $\Delta\Phi_I=0$, their sum is bounded by
\begin{align*}
 &2(g-g')g^{p_{k+1}-1}|\Delta(\Phi_{Ii}+\Phi_{Ij})|
 -(p_k-1)\Phi_Ig^{p_k-2}(g-g')^2\\
 &\qquad\le
 \frac{g^{2p_{k+1}-p_k}}{p_k-1}
 \frac{|\Delta(\Phi_{Ii}+\Phi_{Ij})|^2}{\Phi_I}\\
 &\qquad=
 \frac{g^{p_{k+2}}}{p_k-1}
 \frac{|\Delta(\Phi_{Ii}+\Phi_{Ij})|^2}{\Phi_I},
\end{align*}
where we used $2p_{k+1}-p_k=p_{k+2}$.

Since $\frac1{N(p_{k+2}-1)}
 =\frac2{k+3}\le\frac2{k+1}
 =\frac1{N(p_k-1)},$
the sum of the above contributions, including the factor
$r^\gamma/N$, is bounded by
\begin{align}
 &\frac{Cr^\gamma g^{p_{k+2}}}{k+1}
 \left[
 \indiq_{\{r<\rho\}}
 \frac{|\Delta\Phi_{Iij}|^2}{\Phi_{Iij}}
 +\indiq_{\{r<\rho W^{-6}\}}
 \frac{|\Delta(\Phi_{Ii}+\Phi_{Ij})|^2}{\Phi_I}
 \right]\nonumber\\
 &\quad\le
 \frac{C\theta^2g^{p_{k+2}}\Phi_{Iij}}{k+1}
 \left[
 \indiq_{\{r<\rho\}}r^{4+\gamma}\ip{v_i}^{-4}
 +\indiq_{\{r<\rho W^{-6}\}}r^{4+\gamma}\ip{v_i}^{8}
 \right]\nonumber\\
 &\quad\le
 \frac{C\rho^{4+\gamma}\theta^2}{k+1}
 \ip{v_i}^{-4}\Phi_{Iij}g^{p_{k+2}},\label{ineq: gpk theta2}
\end{align}
where the first inequality follows from
\eqref{gm:near-in}--\eqref{gm:quot} and the second from
\[
 r^{4+\gamma}\ip{v_i}^{8}
 \le\rho^{4+\gamma}W^{-6(4+\gamma)}\ip{v_i}^{8}
 \le\rho^{4+\gamma}\ip{v_i}^{8-12(4+\gamma)}
 \le\rho^{4+\gamma}\ip{v_i}^{-4}
\]
on $\{r<\rho W^{-6}\}$ and $\gamma>-3$.

Writing $J=Iij$, we have $k+1=|J|-1$ and
\[
 \frac1{|J|-1}\sum_{\{i,j\}\subset J}
 \big(\ip{v_i}^{-4}+\ip{v_j}^{-4}\big)
 =\sum_{i\in J}\ip{v_i}^{-4}
 \le D_J.
\]

Consequently, with \eqref{ineq: gpk theta2}, the left-hand side of \eqref{gm:small}   is bounded above by
\begin{align*}
 &C\rho^{4+\gamma}
 \int_{\mathcal A}\sum_{|J|\ge2}
 \frac{\Phi_Jg^{p_{|J|}}}{|J|-1}
 \sum_{\{i,j\}\subset J}
 \big(\ip{v_i}^{-4}+\ip{v_j}^{-4}\big)\,\ud\pi\\
 &\qquad\le C\rho^{4+\gamma}
 \int_{\mathcal A}\sum_J D_J\Phi_Jg^{p_{|J|}}\,\ud\pi
 =C\rho^{4+\gamma}\mathcal D(t).
\end{align*}
This proves
\eqref{gm:small}, with $C$ independent of $N,t,T$.

\end{proof}
The purpose of the next lemma is to derive the dissipation
associated with $D_I$, see \eqref{gm:external}.  The essential contribution comes from
collisions between a particle with large velocity belonging to
the subset and a particle with small velocity outside the subset.
For these collisions, the convexity of the exponential weight
and the angular singularity yield a negative contribution of
order $\ip{v_i}^{\gamma+\nu}\Phi_{Ii}$.

\begin{lem}
Recall definitions \eqref{def: h PHI}. For $i\ne j$, $ I\cap\{i,j\}=\emptyset$, assume $|v_i-v_j|\ge\rho$ and $|v_i|\ge |v_j|$, then
\begin{equation}\label{gm:internal}
 |v_i-v_j|^\gamma|\cB^{ij}\Phi_{Iij}|\le C_\rho\ip{v_i}^{\gamma+\nu}\Phi_{Iij}.
\end{equation}    
And for $|v_i-v_j|\ge\rho (1+|v_i|^2+|v_j|^2)^{-6}$, there exist $c>0$, $0<d<1$ independent of $\rho$,
\begin{equation}\label{gm:external}
 \frac{|v_i-v_j|^\gamma\cB^{ij}(\Phi_{Ii}+\Phi_{Ij})}
      {\ip{v_i}^{\gamma+\nu}\Phi_{Ii}}
 \le\begin{cases}
 -c,& |v_i|\ge4,\ |v_j|\le d,\\
 C_\rho,& |v_i|<4,\\
 C_\rho\ip{v_j}^{-\nu}e^{|v_j|^2},& |v_i|\ge4,\ |v_j|>d .
 \end{cases}
\end{equation}
\end{lem}
\begin{proof}
For $r\le\ip{v_i}/4$, \eqref{gm:internal} follows from \eqref{gm:near-in} and
$r^{\gamma+2}\ip{v_i}^{-2}\le C_\rho\ip{v_i}^{\max(\gamma,-2)}
\le C_\rho\ip{v_i}^{\gamma+\nu}$.
We next consider the case $r>\ip{v_i}/4$. 
Recalling that $\Delta|v_i|^2=-\Delta|v_j|^2
 =-(|v_i|^2-|v_j|^2)\sin^2(\theta/2)
 +\sin\theta\,v_j\cdot\Gamma(v_i-v_j,\varphi),$
we obtain
\begin{align*}
 \big|\Delta|v_i|^2\big|
 \le C\big(\ip{v_i}^2\theta^2
       +\ip{v_i}\ip{v_j}\theta\big),\ 
 \big|\operatorname{av}_\varphi\Delta|v_i|^2\big|
 \le C\ip{v_i}^2\theta^2.
\end{align*}

For $\theta\le c\ip{v_j}/\ip{v_i}$, with $c>0$ sufficiently
small, we have
\[
 \big|\Delta|v_i|^2\big|
 =\big|\Delta|v_j|^2\big|
 \le C\ip{v_i}\ip{v_j}\theta
 \le Cc\ip{v_j}^2
 \le\tfrac12\ip{v_j}^2.
\]
Consequently, for $l=i,j$ and $\tau\in[0,1]$,
\[
 \frac12\ip{v_l}^2
 \le1+|v_l|^2+\tau\Delta|v_l|^2
 \le\frac32\ip{v_l}^2.
\]
Since each index occurs in at most two factors in each product
defining $c_{Iij}$, the values of $c_{Iij}$ along the segment
between the incoming and outgoing energies are comparable to
$c_{Iij}(\bv)$. Thus, by \eqref{gm:der}, uniformly along this
segment,
\begin{align*}
 |(\partial_i-\partial_j)c_{Iij}|
 &\le C\left(\ip{v_i}^{-2}+\ip{v_j}^{-2}\right)c_{Iij}(\bv)
 \le C\ip{v_j}^{-2}c_{Iij}(\bv),\\
 |(\partial_i-\partial_j)^2c_{Iij}|
 &\le C\left(\ip{v_i}^{-2}+\ip{v_j}^{-2}\right)^2c_{Iij}(\bv)
 \le C\ip{v_j}^{-4}c_{Iij}(\bv).
\end{align*}
By Taylor's formula and $\Delta|v_j|^2=-\Delta|v_i|^2$,
\[
 \left|\Delta c_{Iij}
 -(\partial_i-\partial_j)c_{Iij}\Delta|v_i|^2\right|
 \le C\ip{v_j}^{-4}c_{Iij}\big|\Delta|v_i|^2\big|^2.
\]
Taking the azimuthal average gives
\begin{align*}
 \frac{|\operatorname{av}_\varphi\Delta c_{Iij}|}{c_{Iij}}
 &\le C\ip{v_j}^{-2}
 \big|\operatorname{av}_\varphi\Delta|v_i|^2\big|
 +C\ip{v_j}^{-4}
 \operatorname{av}_\varphi\big|\Delta|v_i|^2\big|^2\\
 &\le C\ip{v_j}^{-2}\ip{v_i}^2\theta^2
 +C\ip{v_j}^{-4}\ip{v_i}^2\ip{v_j}^2\theta^2\\
 &\le C\left(\frac{\ip{v_i}}{\ip{v_j}}\theta\right)^2.
\end{align*}

For $\theta>c\ip{v_j}/\ip{v_i}$, by symmetry of $c_{Iij}$
with respect to $v_i,v_j$, we may assume that
$|v_i'|\ge|v_j'|$. By conservation of energy,
\[
 2\ip{v_i'}^2\ge\ip{v_i'}^2+\ip{v_j'}^2
 =\ip{v_i}^2+\ip{v_j}^2\ge\ip{v_i}^2.
\]
Hence
\[
 \frac{w_i'}{w_i}
 =\left(\frac{4+|v_i|^2}{4+|v_i'|^2}\right)^{\beta_0/2}
 \le C,\qquad
 \frac{w_j'}{w_j}
 =\left(\frac{4+|v_j|^2}{4+|v_j'|^2}\right)^{\beta_0/2}
 \le C\ip{v_j}^{\beta_0}.
\]
For any two consecutive indices $l,m$, we have
\[
 \frac{\big((w_l')^{-1}+(w_m')^{-1}\big)^{-1}}
 {(w_l^{-1}+w_m^{-1})^{-1}}
 \le\max\left\{\frac{w_l'}{w_l},\frac{w_m'}{w_m}\right\}.
\]
Since $w_l'=w_l$ for $l\notin\{i,j\}$ and each index occurs
in at most two factors in each product, we deduce that
\[
 \frac{c_{Iij}'}{c_{Iij}}
 \le\max\left\{1,\frac{w_i'}{w_i}\right\}^2
     \max\left\{1,\frac{w_j'}{w_j}\right\}^2
 \le C\ip{v_j}^{2\beta_0}.
\]
Consequently,
\[
 \frac{|\operatorname{av}_\varphi\Delta c_{Iij}|}{c_{Iij}}
 \le C
 \begin{cases}
 \displaystyle\left(\frac{\ip{v_i}}{\ip{v_j}}\theta\right)^2,
 &\displaystyle\theta\le c\frac{\ip{v_j}}{\ip{v_i}},\\[2mm]
 \ip{v_j}^{2\beta_0},
 &\displaystyle\theta>c\frac{\ip{v_j}}{\ip{v_i}}.
 \end{cases}
\]

Finally, since $E_{Iij}'=E_{Iij}$, we have $\frac{\Delta\Phi_{Iij}}{\Phi_{Iij}}
 =\frac{\Delta c_{Iij}}{c_{Iij}},$ and hence

\begin{align*}
 \frac{|\cB^{ij}\Phi_{Iij}|}{\Phi_{Iij}}
 &\le\int_0^{\pi/2}
 \frac{|\operatorname{av}_\varphi\Delta c_{Iij}|}{c_{Iij}}
 \beta_{\rm sym}(\theta)\,\ud\theta\\
 &\le C\left(\frac{\ip{v_i}}{\ip{v_j}}\right)^2
 \int_0^{c\ip{v_j}/\ip{v_i}}\theta^{1-\nu}\,\ud\theta\\
 &\quad+C\ip{v_j}^{2\beta_0}
 \int_{c\ip{v_j}/\ip{v_i}}^{\pi/2}
 \theta^{-1-\nu}\,\ud\theta\\
 &\le C\left(\frac{\ip{v_i}}{\ip{v_j}}\right)^\nu
 \big(1+\ip{v_j}^{2\beta_0}\big)\\
 &\le C\ip{v_i}^\nu,
\end{align*}
where we used $2\beta_0\le\nu$. Since $r\asymp\ip{v_i}$,
we conclude \eqref{gm:internal}.

We next prove \eqref{gm:external}. Recall that
$|v_i|\ge|v_j|$ and $r\ge\rho W^{-6}$.
For $l=i,j$, we write
\[
 \Phi_{Il}=H_I(|v_l|^2).
\]
Indeed, for $l=i,j$, we write $H_I(s)=\sum_{\tau}P_\tau(s),$
where the sum is taken over all orderings
$\tau=(i_1,\ldots,i_{k+1})$ of $Il$ and
\[
 P_\tau(s)=\left(\frac{\eta}{N}\right)^{k+1}
 e^{E_I+s}h_t(E_I+s)
 \left.\prod_{m=1}^{k}
 (w_{i_m}^{-1}+w_{i_{m+1}}^{-1})^{-1}
 \right|_{|v_l|^2=s}.
\]
For each ordering $\tau$, we denote by $J_\tau$ the set of
indices in $I$ adjacent to $l$ in $\tau$. Since $l$ occurs
exactly once in $\tau$, we have $|J_\tau|\le2$, and the
factors in the above product depending on $s$ are precisely
\[
  \big[(4+s)^{\beta_0/2}+w_m^{-1}\big]^{-1},
  \qquad m\in J_\tau.
\]

We first show that, for all $s\ge0$,
\begin{equation}\label{gm:H-der}
 \frac34H_I(s)\le H_I'(s)\le\frac54H_I(s),
 \qquad
 \frac12H_I(s)\le H_I''(s)\le CH_I(s),
\end{equation}
and, for $0\le u\le s$,
\begin{equation}\label{gm:H-shift}
 H_I(s-u)\le e^{-3u/4}H_I(s),
 \qquad
 H_I(s+u)\le2e^uH_I(s).
\end{equation}

Writing $q_m(s)=(4+s)^{\beta_0/2}+w_m^{-1}$, we have
\begin{align*}
 0\le(\log q_m)'(s)
 &=\frac{\beta_0}{2(4+s)}
 \frac{(4+s)^{\beta_0/2}}
 {(4+s)^{\beta_0/2}+w_m^{-1}}
 \le\frac1{2(4+s)},\\
 0\le-(\log q_m)''(s)
 &=\left(\frac{q_m'(s)}{q_m(s)}\right)^2
 +\frac{1-\beta_0/2}{4+s}\frac{q_m'(s)}{q_m(s)}
 \le\frac{C}{(4+s)^2}.
\end{align*}
Moreover,
\begin{align*}
 0\le(\log h_t)'(s)
 &=\frac1{4+s}-\frac1{4+s+\rho^2(T-t)^2}
 \le\frac1{4+s},\\
 0\le-(\log h_t)''(s)
 &=\frac1{(4+s)^2}
 -\frac1{(4+s+\rho^2(T-t)^2)^2}
 \le\frac1{(4+s)^2}.
\end{align*}
Consequently,
\begin{align*}
 \frac34
 &\le1-\frac1{4+s}
 \le(\log P_\tau)'(s)\\
 &=1+(\log h_t)'(E_I+s)
 -\sum_{m\in J_\tau}(\log q_m)'(s)\\
 &\le1+\frac1{4+s}\le\frac54,
\end{align*}
and
\[
 -\frac1{(4+s)^2}
 \le(\log P_\tau)''(s)
 \le\frac{C}{(4+s)^2}.
\]
It follows that
\[
 \frac12=\frac9{16}-\frac1{16}
 \le\frac{P_\tau''(s)}{P_\tau(s)}
 =(\log P_\tau)''(s)+\big((\log P_\tau)'(s)\big)^2
 \le C.
\]
Summing over all orderings proves \eqref{gm:H-der}.

Furthermore, by \eqref{gm:H-der},
\[
 \frac{H_I(s-u)}{H_I(s)}
 =\exp\left(-\int_{s-u}^s
 \frac{H_I'(z)}{H_I(z)}\,\ud z\right)
 \le e^{-3u/4}.
\]
Since $q_m$ is nondecreasing, for $0\le u\le s$,
\begin{align*}
 \frac{P_\tau(s+u)}{P_\tau(s)}
 &=e^u\frac{h_t(E_I+s+u)}{h_t(E_I+s)}
 \prod_{m\in J_\tau}\frac{q_m(s)}{q_m(s+u)}\\
 &\le e^u\left(1+\frac{u}{4+E_I+s}\right)
 \le2e^u.
\end{align*}
Summing over all orderings yields \eqref{gm:H-shift}.

\smallskip
\noindent\textit{Azimuthal averaging.}
 For $l=i,j$, we write $m_l=\operatorname{av}_\varphi|v_l'|^2.$ By the collision rule,
\begin{align*}
 m_i&=|v_i|^2\cos^2(\theta/2)
      +|v_j|^2\sin^2(\theta/2),\\
 m_j&=|v_i|^2\sin^2(\theta/2)
      +|v_j|^2\cos^2(\theta/2),
\end{align*}

By the convexity of $H_I$,
\begin{align*}
 H_I(m_i)
 &\le\cos^2(\theta/2)\Phi_{Ii}
     +\sin^2(\theta/2)\Phi_{Ij},\\
 H_I(m_j)
 &\le\sin^2(\theta/2)\Phi_{Ii}
     +\cos^2(\theta/2)\Phi_{Ij}.
\end{align*}
In particular,
\begin{equation}\label{gm:H-convex}
 H_I(m_i)+H_I(m_j)-\Phi_{Ii}-\Phi_{Ij}\le0.
\end{equation}

We next estimate the error due to the azimuthal fluctuations.
For $l=i,j$, Taylor's formula gives
\begin{align*}
 &H_I(|v_l'|^2)-H_I(m_l)
 -H_I'(m_l)(|v_l'|^2-m_l)\\
 &=(|v_l'|^2-m_l)^2
 \int_0^1(1-\tau)
 H_I''\big(m_l+\tau(|v_l'|^2-m_l)\big)\,\ud\tau .
\end{align*}
Since $\operatorname{av}_\varphi(|v_l'|^2-m_l)=0,
 \
 \max\{m_l,|v_l'|^2\}\le |v_i|^2+|v_j|^2,$
it follows from \eqref{gm:H-der} and \eqref{gm:H-shift} that
\begin{align*}
 0&\le\operatorname{av}_\varphi H_I(|v_l'|^2)-H_I(m_l)\\
 &\le Cr^2|v_j|^2\sin^2\theta\,
 H_I(|v_i|^2+|v_j|^2)\\
 &\le Cr^2|v_j|^2\theta^2 e^{|v_j|^2}\Phi_{Ii}.
\end{align*}
On the other hand,
\[
 \operatorname{av}_\varphi H_I(|v_l'|^2)
 \le H_I(|v_i|^2+|v_j|^2)
 \le2e^{|v_j|^2}\Phi_{Ii}.
\]
Combining the two estimates yields
\begin{equation}\label{gm:H-error}
 \begin{aligned}
 0&\le\sum_{l=i,j}
 \big[\operatorname{av}_\varphi H_I(|v_l'|^2)-H_I(m_l)\big]
 \le C\Phi_{Ii}e^{|v_j|^2}
 (1\wedge r^2|v_j|^2\theta^2).
 \end{aligned}
\end{equation}
By \eqref{eq:fold}, for all $A\ge0$,
\begin{equation}\label{gm:H-angular}
 \int_0^{\pi/2}(1\wedge A^2\theta^2)
 \beta_{\rm sym}(\theta)\,\ud\theta
 \le C\int_0^\infty(1\wedge A^2\theta^2)
 \theta^{-1-\nu}\,\ud\theta
 \le CA^\nu.
\end{equation}

\smallskip
\noindent\textit{Case 1. $|v_i|\ge4$ and $|v_j|\le d\le1$.}
For $1\le |v_i|^2\sin^2(\theta/2)\le2$, we have
\begin{align*}
 m_i
 &=|v_i|^2-(|v_i|^2-|v_j|^2)\sin^2(\theta/2)
 \le |v_i|^2-1+\frac{|v_j|^2}{|v_i|^2}
 \le |v_i|^2-\frac12,\\
 m_j
 &=|v_j|^2+(|v_i|^2-|v_j|^2)\sin^2(\theta/2)
 \le1+2=3.
\end{align*}
Thus, by \eqref{gm:H-shift},
\begin{align*}
 H_I(m_i)+H_I(m_j)
 &\le H_I(|v_i|^2-1/2)+H_I(3)\\
 &\le\left(e^{-3/8}
 +e^{-3(|v_i|^2-3)/4}\right)\Phi_{Ii}\\
 &\le(e^{-3/8}+e^{-39/4})\Phi_{Ii}.
\end{align*}
Since $e^{-3/8}+e^{-39/4}<1$, we obtain $ H_I(m_i)+H_I(m_j)-\Phi_{Ii}-\Phi_{Ij}
 \le-c\Phi_{Ii}.$

Moreover, by \eqref{eq:fold},
\begin{align*}
 &\int_{2\arcsin(1/|v_i|)}^{2\arcsin(\sqrt2/|v_i|)}
 \beta_{\rm sym}(\theta)\,\ud\theta\ge c
\int_{2\arcsin(1/|v_i|)}^{2\arcsin(\sqrt2/|v_i|)}
 \theta^{-1-\nu}\,\ud\theta
 \ge c\ip{v_i}^\nu.
\end{align*}
Together with \eqref{gm:H-convex}, this gives
\begin{align*}
 &\int_0^{\pi/2}
 \big[H_I(m_i)+H_I(m_j)-\Phi_{Ii}-\Phi_{Ij}\big]
 \beta_{\rm sym}(\theta)\,\ud\theta\le-c\ip{v_i}^\nu\Phi_{Ii}.
\end{align*}
On the other hand, by \eqref{gm:H-error}
and \eqref{gm:H-angular},
\begin{align*}
 &\int_0^{\pi/2}\sum_{l=i,j}
 \big[\operatorname{av}_\varphi H_I(|v_l'|^2)-H_I(m_l)\big]
 \beta_{\rm sym}(\theta)\,\ud\theta\\
 &\qquad\le C\Phi_{Ii}e^{|v_j|^2}
 \int_0^{\pi/2}(1\wedge r^2|v_j|^2\theta^2)
 \beta_{\rm sym}(\theta)\,\ud\theta\\
 &\qquad\le C\Phi_{Ii}e^{|v_j|^2}r^\nu|v_j|^\nu
 \le Cd^\nu\ip{v_i}^\nu\Phi_{Ii}.
\end{align*}
Consequently, since $r\asymp\ip{v_i}$,
\begin{align*}
 r^\gamma\cB^{ij}(\Phi_{Ii}+\Phi_{Ij})
 &\le r^\gamma(-c+Cd^\nu)\ip{v_i}^\nu\Phi_{Ii}\le-c\ip{v_i}^{\gamma+\nu}\Phi_{Ii},
\end{align*}
provided that $d>0$ is sufficiently small, independently of
$\rho,N,t,T$.

\smallskip
\noindent\textit{Case 2. $|v_i|<4$.}
Since $|v_j|\le|v_i|<4$, we have $ W\le33,\
 \rho\,33^{-6}\le\rho W^{-6}\le r\le8.$

By \eqref{gm:H-convex}--\eqref{gm:H-angular},
\begin{align*}
 r^\gamma\cB^{ij}(\Phi_{Ii}+\Phi_{Ij})
 &\le Cr^\gamma\Phi_{Ii}e^{|v_j|^2}
 \int_0^{\pi/2}(1\wedge r^2|v_j|^2\theta^2)
 \beta_{\rm sym}(\theta)\,\ud\theta\\
 &\le Cr^{\gamma+\nu}|v_j|^\nu
 e^{|v_j|^2}\Phi_{Ii}\\
 &\le C_\rho\ip{v_i}^{\gamma+\nu}\Phi_{Ii}.
\end{align*}

\smallskip
\noindent\textit{Case 3. $|v_i|\ge4$ and $|v_j|>d$.}
For $2r\sin\theta\le|v_j|$, we have, for $l=i,j$,
\[
 |v_l'|^2
 \le m_l+r|v_j|\sin\theta
 \le |v_i|^2+\frac12|v_j|^2.
\]
Hence, by \eqref{gm:H-shift},
\[
 H_I(|v_l'|^2)
 \le H_I(|v_i|^2+|v_j|^2/2)
 \le2e^{|v_j|^2/2}\Phi_{Ii}.
\]
Repeating the proof of \eqref{gm:H-error}, we obtain
\begin{align*}
 &\sum_{l=i,j}
 \big[\operatorname{av}_\varphi H_I(|v_l'|^2)-H_I(m_l)\big]\\
 &\qquad\le C\Phi_{Ii}e^{|v_j|^2/2}
 (1\wedge r^2|v_j|^2\theta^2).
\end{align*}
For $2r\sin\theta>|v_j|$, we use
\[
 \sum_{l=i,j}
 \big[\operatorname{av}_\varphi H_I(|v_l'|^2)-H_I(m_l)\big]
 \le Ce^{|v_j|^2}\Phi_{Ii},
\]
and $ \int_0^{\pi/2}\indiq_{\{2r\sin\theta>|v_j|\}}
 \beta_{\rm sym}(\theta)\,\ud\theta
 \le C\left(\frac r{|v_j|}\right)^\nu
 \indiq_{\{2r>|v_j|\}}.$

It follows from \eqref{gm:H-convex} and
\eqref{gm:H-angular} that
\begin{align*}
 &\frac{r^\gamma\cB^{ij}(\Phi_{Ii}+\Phi_{Ij})}{\Phi_{Ii}}\\
 &\le Cr^\gamma e^{|v_j|^2/2}
 \int_0^{\pi/2}(1\wedge r^2|v_j|^2\theta^2)
 \beta_{\rm sym}(\theta)\,\ud\theta\\
 &\quad+Cr^\gamma e^{|v_j|^2}
 \int_0^{\pi/2}\indiq_{\{2r\sin\theta>|v_j|\}}
 \beta_{\rm sym}(\theta)\,\ud\theta\\
 &\le Cr^{\gamma+\nu}\left(
 |v_j|^\nu e^{|v_j|^2/2}
 +\indiq_{\{2r>|v_j|\}}|v_j|^{-\nu}e^{|v_j|^2}
 \right).
\end{align*}

On $\{2r>|v_j|\}$, we have $|v_i|\le r+|v_j|<3r,
 r\le2|v_i|,$
and hence, since $|v_i|\ge4$ and $|v_j|>d$,
\[
 r^{\gamma+\nu}|v_j|^{-\nu}
 \le C_d\ip{v_i}^{\gamma+\nu}\ip{v_j}^{-\nu}.
\]
It remains to estimate the first term.
If $r\ge\ip{v_i}/4$, then $ \frac14\le\frac r{\ip{v_i}}\le2.$

If $r<\ip{v_i}/4$, then $\frac34\ip{v_i}\le\ip{v_j}\le\ip{v_i},
 \qquad W\le2\ip{v_i}^2,$
and $\frac r{\ip{v_i}}
 \ge\frac{\rho W^{-6}}{\ip{v_i}}
 \ge2^{-6}\rho\ip{v_i}^{-13}.$

Recalling that $\beta_0=(-\gamma-\nu)_+$, in both cases
\[
 \left(\frac r{\ip{v_i}}\right)^{\gamma+\nu}
 \le C_\rho\ip{v_j}^{13\beta_0}.
\]
Consequently,
\begin{align*}
 \frac{r^{\gamma+\nu}|v_j|^\nu e^{|v_j|^2/2}}
 {\ip{v_i}^{\gamma+\nu}\ip{v_j}^{-\nu}e^{|v_j|^2}}
 &=\left(\frac r{\ip{v_i}}\right)^{\gamma+\nu}
 |v_j|^\nu\ip{v_j}^\nu e^{-|v_j|^2/2}\\
 &\le C_\rho\ip{v_j}^{13\beta_0+2\nu}
 e^{-|v_j|^2/2}\\
 &\le C_\rho.
\end{align*}
Combining the above estimates yields
\[
 r^\gamma\cB^{ij}(\Phi_{Ii}+\Phi_{Ij})
 \le C_\rho\ip{v_i}^{\gamma+\nu}
 \ip{v_j}^{-\nu}e^{|v_j|^2}\Phi_{Ii},
\]
which completes the proof of \eqref{gm:external}.    
\end{proof}

\subsection{Proof of Proposition \ref{wt:mq}}
\begin{proof}

 As before, we write $r=|v_i-v_j|$ and $W=1+|v_i|^2+|v_j|^2$.
Let $\chi$ denote the indicator of $\{r\ge\rho\}$ for $\Phi_{Iij}$
and of $\{r\ge\rho W^{-6}\}$ for $\Phi_I$ and $\Phi_{Ii}+\Phi_{Ij}$.
By the self-adjointness of $\cB^{ij}$ and the convexity inequality
$p g^{p-1}(g'-g)\le(g')^p-g^p$, we obtain
\begin{align}\label{gm:convex}
     \int_{\mathcal A}\chi r^\gamma p\Phi g^{p-1}\cB^{ij}g\,\ud\pi\le \int_{\mathcal A}\chi r^\gamma\Phi
\mathcal B^{ij}(g^p)\,\mathrm d\pi
 \le\int_{\mathcal A}\chi r^\gamma g^p\cB^{ij}\Phi\,\ud\pi .
\end{align}

Combining \eqref{gm:chain}, \eqref{gm:small} and
\eqref{gm:convex}, and recalling that $\cB^{ij}\Phi_I=0$
whenever $I\cap\{i,j\}=\emptyset$, we obtain
\begin{align*}
 U'(t)
 &\le C\rho\mathcal D(t)+C\rho h_t(0)\\
 &\quad+\frac1N\sum_{i<j}
 \sum_{I\cap\{i,j\}=\emptyset}
 \int_{\mathcal A}
 \indiq_{\{r\ge\rho\}}r^\gamma
 g^{p_{k+2}}\cB^{ij}\Phi_{Iij}\,\ud\pi\\
 &\quad+\frac1N\sum_{i<j}
 \sum_{I\cap\{i,j\}=\emptyset}
 \int_{\mathcal A}
 \indiq_{\{r\ge\rho W^{-6}\}}r^\gamma
 g^{p_{k+1}}\cB^{ij}(\Phi_{Ii}+\Phi_{Ij})\,\ud\pi,
\end{align*}
where we used $\rho^{4+\gamma}\le\rho$.
We apply \eqref{gm:internal} to the first sum and
\eqref{gm:external} to the second one.

For the first sum, writing $J=Iij$ and applying \eqref{gm:internal}, we obtain
\begin{align*}
 &\frac1N\sum_{i<j}\sum_{I\cap\{i,j\}=\emptyset}
 \indiq_{\{r\ge\rho\}}r^\gamma g^{p_{k+2}}\cB^{ij}\Phi_{Iij}\\
 &\le\frac{C_\rho}{N}\sum_{|J|\ge2}\Phi_Jg^{p_{|J|}}
 \sum_{\{i,j\}\subset J}\big(\ip{v_i}^{\gamma+\nu}+\ip{v_j}^{\gamma+\nu}\big)\\
 &=\frac{C_\rho}{N}\sum_{|J|\ge2}(|J|-1)D_J\Phi_Jg^{p_{|J|}}
 \le C_\rho\sum_J\frac{|J|}{N}D_J\Phi_Jg^{p_{|J|}}.
\end{align*}

For the second sum, we order the incoming velocities so that $|v_i|\ge|v_j|$, breaking ties by the labels, and write $J=Ii$. Recall that, on $\mathcal A$,
\begin{equation}\label{gm:count}
 \#\{j:|v_j|>d\}\le\frac1{d^2}\sum_{j=1}^N|v_j|^2\le\frac{\zeta N}{d^2}.
\end{equation}
We distinguish the following four cases, where $L>4$ will be chosen later.

\smallskip
\noindent\textit{Case 1. $|v_i|\ge4$ and $|v_j|\le d$.}
Since $r\ge4-d\ge\rho W^{-6}$ and $\#\{j\notin J:|v_j|\le d\}\ge N-|J|-\zeta N/d^2$, the first estimate in \eqref{gm:external} gives a contribution bounded above by
\begin{align*}
 &-\frac cN\sum_J\Phi_Jg^{p_{|J|}}
 \sum_{\substack{i\in J\\|v_i|\ge4}}\ip{v_i}^{\gamma+\nu}
 \sum_{\substack{j\notin J\\|v_j|\le d}}1\\
 &\le-c\sum_J\Phi_Jg^{p_{|J|}}
 \left(1-\frac{|J|}{N}-\frac{\zeta}{d^2}\right)
 \sum_{\substack{i\in J\\|v_i|\ge4}}\ip{v_i}^{\gamma+\nu}\\
 &\le\sum_J\Phi_Jg^{p_{|J|}}
 \left[-cD_J+C\left(\frac{|J|}{N}+\zeta\right)D_J
 +C\sum_{\substack{i\in J\\|v_i|<4}}1\right],
\end{align*}
where we used
\[
 \sum_{\substack{i\in J\\|v_i|\ge4}}\ip{v_i}^{\gamma+\nu}
 =D_J-\sum_{\substack{i\in J\\|v_i|<4}}\ip{v_i}^{\gamma+\nu}
 \ge D_J-C\sum_{\substack{i\in J\\|v_i|<4}}1.
\]

\smallskip
\noindent\textit{Case 2. $|v_i|<4$.}
By the second estimate in \eqref{gm:external}, the contribution is bounded above by
\[
 \frac{C_\rho}{N}\sum_J\Phi_Jg^{p_{|J|}}
 \sum_{\substack{i\in J\\|v_i|<4}}\ip{v_i}^{\gamma+\nu}
 \sum_{j\notin J}1
 \le C_\rho\sum_J\Phi_Jg^{p_{|J|}}\sum_{\substack{i\in J\\|v_i|<4}}1.
\]

\smallskip
\noindent\textit{Case 3. $|v_i|\ge4$ and $d<|v_j|\le L$.}
Since $\ip{v_j}^{-\nu}e^{|v_j|^2}\le e^{L^2}$, by \eqref{gm:external} and \eqref{gm:count}, the contribution is bounded above by
\[
 \frac{C_{\rho,L}}{N}\sum_J\Phi_Jg^{p_{|J|}}
 \sum_{\substack{i\in J\\|v_i|\ge4}}\ip{v_i}^{\gamma+\nu}
 \sum_{\substack{j\notin J\\d<|v_j|\le L}}1
 \le C_{\rho,L}\zeta\sum_J D_J\Phi_Jg^{p_{|J|}}.
\]

\smallskip
\noindent\textit{Case 4. $|v_i|\ge4$ and $|v_j|>L$.}
By the last estimate in \eqref{gm:external}, the contribution is bounded above by
\[
 \frac{C_\rho}{N}\sum_J D_J\Phi_Jg^{p_{|J|}}
 \sum_{\substack{j\notin J\\|v_j|>L}}\ip{v_j}^{-\nu}e^{|v_j|^2}.
\]
We now enlarge $J$ to $Jj=J\cup\{j\}$. Since $E_{Jj}=E_J+|v_j|^2$, $g\ge1$ and $h_t$ is nondecreasing,
\begin{align*}
 \frac1N e^{|v_j|^2}\Phi_Jg^{p_{|J|}}
 &=\frac1\eta\frac{c_J}{c_{Jj}}\frac{h_t(E_J)}{h_t(E_{Jj})}
 g^{-1/(2N)}\Phi_{Jj}g^{p_{|J|+1}}\\
 &\le\frac1\eta\frac{c_J}{c_{Jj}}\Phi_{Jj}g^{p_{|J|+1}}.
\end{align*}
Changing the order of summation and applying \eqref{gm:remove}, we obtain
\begin{align*}
 &\frac{C_\rho}{N}\sum_J D_J\Phi_Jg^{p_{|J|}}
 \sum_{\substack{j\notin J\\|v_j|>L}}\ip{v_j}^{-\nu}e^{|v_j|^2}\\
 &\le\frac{C_\rho}{\eta}\sum_J\sum_{\substack{j\notin J\\|v_j|>L}}
 \ip{v_j}^{-\nu}D_J\frac{c_J}{c_{Jj}}\Phi_{Jj}g^{p_{|J|+1}}\\
 &=\frac{C_\rho}{\eta}\sum_{I\ne\emptyset}\frac{\Phi_Ig^{p_{|I|}}}{c_I}
 \sum_{\substack{j\in I\\|v_j|>L}}\ip{v_j}^{-\nu}D_{I\setminus\{j\}}c_{I\setminus\{j\}}\\
 &\le\frac{C_\rho L^{\beta_0-\nu}}{\eta}\sum_I D_I\Phi_Ig^{p_{|I|}}.
\end{align*}

Combining the above estimates and integrating over $\mathcal A$, we obtain
\begin{align*}
 U'(t)&\le\left(-c+C\rho+C_{\rho,L}\zeta
 +\frac{C_\rho L^{\beta_0-\nu}}{\eta}\right)\mathcal D(t)+C\rho h_t(0)\\
 &\quad+C_\rho\int_{\mathcal A}\sum_J
 \left(\frac{|J|}{N}D_J+\sum_{\substack{i\in J\\|v_i|<4}}1\right)
 \Phi_Jg^{p_{|J|}}\,\ud\pi.
\end{align*}
Since $\gamma+\nu<2$ and $\zeta\le1$, on $\mathcal A$ we have
\[
 D_J\le\sum_{i\in J}(1+|v_i|^2)\le(1+\zeta)N\le2N,
 \qquad \sum_{\substack{i\in J\\|v_i|\ge4}}1\le\frac{\zeta N}{16}.
\]
Consequently,
\[
 \frac{|J|}{N}D_J
 =\frac{D_J}{N}\left(\sum_{\substack{i\in J\\|v_i|<4}}1
 +\sum_{\substack{i\in J\\|v_i|\ge4}}1\right)
 \le2\sum_{\substack{i\in J\\|v_i|<4}}1+\frac{\zeta}{16}D_J.
\]

For each $i\in J$ with $|v_i|<4$, we write $I=J\setminus\{i\}$ and $k=|I|$. By \eqref{gm:insert} and the definition of $h_t$,
\[
 \frac{c_{Ii}}{c_I}\le2D_I+\indiq_{\{I=\emptyset\}},
 \qquad \frac{h_t(E_{Ii})}{h_t(E_I)}
 \le1+\frac{|v_i|^2}{4+E_I}\le5.
\]
Recalling that $g^{1/(2N)}\le C_*$, we deduce that
\begin{align*}
 \Phi_{Ii}g^{p_{k+1}}
 &=\frac{\eta}{N}\frac{c_{Ii}}{c_I}e^{|v_i|^2}
 \frac{h_t(E_{Ii})}{h_t(E_I)}g^{1/(2N)}\Phi_Ig^{p_k}\\
 &\le\frac{C\eta}{N}\big(D_I+\indiq_{\{I=\emptyset\}}\big)\Phi_Ig^{p_k}.
\end{align*}
Changing the order of summation once again gives
\begin{align*}
 \sum_J\sum_{\substack{i\in J\\|v_i|<4}}\Phi_Jg^{p_{|J|}}
 &=\sum_I\sum_{\substack{i\notin I\\|v_i|<4}}\Phi_{Ii}g^{p_{k+1}}\\
 &\le\frac{C\eta}{N}\sum_I
 \big(D_I+\indiq_{\{I=\emptyset\}}\big)\Phi_Ig^{p_k}\sum_{i\notin I}1\\
 &\le C\eta\sum_I D_I\Phi_Ig^{p_k}+C\eta h_t(0)g^{p_0}.
\end{align*}
Since $\int g^{p_0}\,\ud\pi\le2C_*$, it follows that
\[
 \int_{\mathcal A}\sum_J\sum_{\substack{i\in J\\|v_i|<4}}
 \Phi_Jg^{p_{|J|}}\,\ud\pi
 \le C\eta\big(\mathcal D(t)+h_t(0)\big).
\]
Combining the preceding estimates yields
\begin{equation}\label{gm:final-differential}
 U'(t)\le\left(-c+C\rho+C_\rho\eta
 +\frac{C_\rho L^{\beta_0-\nu}}{\eta}+C_{\rho,L}\zeta\right)
 \mathcal D(t)+C_\rho h_t(0).
\end{equation}
Here $C_\rho$ is independent of $L$, and all constants are independent of $a,N,t,T$.

It remains to estimate $U(0)$. Recall that $g_0\,\ud\pi$ is the sum of the images of $f_0^{\otimes N}$ and $M^{\otimes N}$ under the scaling $\bv\mapsto\sqrt a\,\bv$. Thus, uniformly in $0<a\le a_0$,
\[
 \int_{\R^{3N}}e^{E_I}g_0\,\ud\pi
 =\left(\int_{\rd}e^{a|v|^2}f_0(v)\,\ud v\right)^k
 +\left(\int_{\rd}e^{a|v|^2}M(v)\,\ud v\right)^k\le2C^k.
\]
Since $g_0^{p_k}\le C_*^{k+1}g_0$, $c_I\le k!$ and $h_0(E_I)\le1$, we obtain
\begin{align*}
 U(0)&\le\sum_{k=0}^N\left(\frac{\eta}{N}\right)^k k!C_*^{k+1}
 \sum_{|I|=k}\int_{\R^{3N}}e^{E_I}g_0\,\ud\pi\\
 &\le C\sum_{k=0}^N\binom Nk k!\left(\frac{C\eta}{N}\right)^k
 \le C\sum_{k=0}^N(C\eta)^k\le2C,
\end{align*}
provided that $C\eta\le1/2$.

Since $\beta_0-\nu<0$, we choose successively $\rho$ small, $\eta$ small, $L$ large and $\zeta$ small such that
\[
 C\eta\le\frac12,\qquad
 C\rho+C_\rho\eta+\frac{C_\rho L^{\beta_0-\nu}}{\eta}
 +C_{\rho,L}\zeta\le\frac c2.
\]
Finally, we choose $a\in(0,a_0]$ sufficiently small so that \eqref{gm:complement} holds. All these choices are independent of $N$ and $T$.

Integrating \eqref{gm:final-differential} over $[0,T]$, we obtain
\begin{align*}
 U(T)+\frac c2\int_0^T\mathcal D(t)\,\ud t
 &\le U(0)+C\int_0^T h_t(0)\,\ud t\\
 &\le C+C\int_0^T\frac4{4+\rho^2(T-t)^2}\,\ud t\\
 &=C+\frac{2C}{\rho}\arctan\frac{\rho T}{2}\le C.
\end{align*}
Since $h_T(s)=1$ and $c_{\{i\}}=1$, retaining only the terms with $|I|=1$ and using exchangeability gives
\begin{align*}
 U(T)&\ge\frac{\eta}{N}\sum_{i=1}^N
 \int_{\mathcal A}e^{|v_i|^2}g_T^{p_1}\,\ud\pi\\
 &\ge\eta\int_{\mathcal A}e^{|v_1|^2}(g_T-1)\,\ud\pi\\
 &=\eta\,\E\left[e^{a|V_{a^{\gamma/2}T}^1|^2}
 \indiq_{\{a\sum_i|V_{a^{\gamma/2}T}^i|^2\le\zeta N\}}\right].
\end{align*}
Returning to the original variables with $T=a^{-\gamma/2}t$ and using \eqref{gm:complement}, we conclude that
\[
 \sup_{N\ge2}\sup_{t\ge0}\E [e^{a\ip{V_t^1}^2}]
 \le e^a\left(\frac{C}{\eta}+1\right)<\infty.
\]
This proves \eqref{u:exp} with $\alpha=a$.
\end{proof}

\section*{Acknowledgements}
The author would like to thank Xuanrui Feng and Zhenfu Wang for
fruitful discussions during the author's stay at BICMR.
In particular, these discussions inspired the idea of
regularizing the empirical measure. The author also thanks
Nicolas Fournier for helpful discussions on uniqueness in law
for the particle system, and Liping Xu for introducing the
author to Kac's program during the joint work on hard
potentials~\cite{lxz}.

\section*{AI disclosure}
During the preparation of this manuscript, the author used
ChatGPT and Codex (OpenAI) to assist in developing and refining
mathematical arguments, identifying potential gaps in proofs,
locating relevant references, and improving the exposition.
The author takes full responsibility for the mathematical
content and accuracy of the manuscript.

\end{document}